\documentclass[12pt]{amsart}

\usepackage{amsmath,amsthm,amssymb,lipsum}
\usepackage[utf8]{inputenc}
\usepackage{fullpage}
\usepackage{fancyhdr}
\usepackage{mathtools}
\usepackage{mathdots}
\usepackage{dsfont}
\usepackage{tikz-cd}
\usepackage{hyperref}
\usepackage{stmaryrd}
\usepackage{xcolor}
\usepackage{tikzducks}
\usepackage{graphicx}
\usepackage{calc}
\usepackage{microtype}
\usepackage{enumerate}
\usepackage{yfonts}
\usepackage{enumitem}
\usepackage{needspace}

\usepackage{adjustbox}

\newsavebox{\kasparovdiagram}
\newlength{\kasparovavailable}
\newlength{\kasparovheight}

\usepackage{lcg}
\reinitrand[counter=sec,first=1,last=60]

\usetikzlibrary{calc,shapes.callouts,shapes.arrows}

\newtheorem{theorem}{Theorem}[section]

\newtheorem{proposition}[theorem]{Proposition}

\newtheorem{corollary}[theorem]{Corollary}

\newtheorem{lemma}[theorem]{Lemma}

\theoremstyle{definition}

\theoremstyle{definition}
\newtheorem{definition}[theorem]{Definition}

\theoremstyle{definition}
\newtheorem{remark}[theorem]{Remark}

\theoremstyle{definition}
\newtheorem{example}[theorem]{Example}

\theoremstyle{remark}

\theoremstyle{plain}
\newtheorem{maintheorem}{Theorem}

\NewDocumentCommand{\nparagraph}{m}{%
    \refstepcounter{theorem}%
    \par\medskip
    \noindent\textbf{\thetheorem\quad #1 }\ignorespaces
}

\hypersetup{
    colorlinks = false,
    citecolor=orange,
    filecolor=green,
    linkcolor=red,
    urlcolor=red
}

\newcommand{\bC}{{\mathbb{C}}}

\newcommand{\bN}{{\mathbb{N}}}

\newcommand{\bQ}{{\mathbb{Q}}}
\newcommand{\bR}{{\mathbb{R}}}

\newcommand{\bZ}{{\mathbb{Z}}}

\newcommand{\Ba}{{\mathbf{a}}}

\newcommand{\Bd}{{\mathbf{d}}}
\newcommand{\Be}{{\mathbf{e}}}
\newcommand{\Bf}{{\mathbf{f}}}

\newcommand{\Bh}{{\mathbf{h}}}

\newcommand{\Bu}{{\mathbf{u}}}
\newcommand{\Bv}{{\mathbf{v}}}
\newcommand{\Bw}{{\mathbf{w}}}
\newcommand{\Bx}{{\mathbf{x}}}

  \newcommand{\C}{{\mathcal{C}}}
  
  \newcommand{\E}{{\mathcal{E}}}
  \newcommand{\F}{{\mathcal{F}}}

  \newcommand{\I}{{\mathcal{I}}}
  
  \newcommand{\K}{{\mathcal{K}}}

\renewcommand{\P}{{\mathcal{P}}}

  \newcommand{\V}{{\mathcal{V}}}

\newcommand{\fh}{{\mathfrak{h}}}

\newcommand{\fu}{{\mathfrak{u}}}
\newcommand{\fv}{{\mathfrak{v}}}

\newcommand{\sC}{{\mathsf{C}}}
\newcommand{\sD}{{\mathsf{D}}}
\newcommand{\sE}{{\mathsf{E}}}
\newcommand{\sF}{{\mathsf{F}}}
\newcommand{\sG}{{\mathsf{G}}}

\newcommand{\FORAL}{\text{ for all }}

\newcommand{\IF}{\text{ if }}

\newcommand{\qand}{\quad\text{and}\quad}

\newcommand{\qwhere}{\quad \text{where}\quad}

\newcommand{\Hom}{\operatorname{Hom}}

\newcommand{\spn}{\operatorname{span}}

\newcommand{\Range}{\operatorname{Ran}}

\newcommand{\id}{\operatorname{id}}

\newcommand{\cl}{\overline}

\newcommand{\Ob}{\operatorname{Ob}}

\newcommand{\Csep}{\mathsf{C^\ast}_{\mathsf{sep}}}

\newcommand{\upchi}{{\raise.35ex\hbox{$\chi$}}}

\newcommand{\wh}{\widehat}
\newcommand{\wt}{\widetilde}

\newcounter{exerci}[section]
\renewcommand{\theexerci}{\arabic{exerci}.}

\newcommand{\sbq}{\subseteq}

\newcommand{\es}{\emptyset}

\newcommand{\sm}{\setminus}

\newcommand{\e}{\epsilon}
\newcommand{\ap}{\alpha}
\newcommand{\la}{\lambda}

\newcommand{\si}{\sigma}

\newcommand{\ga}{\gamma}

\newcommand{\be}{\beta}
\newcommand{\de}{\delta}

\newcommand{\te}{\theta}
\newcommand{\Te}{\Theta}

\newcommand\restr[2]{{
  \left.\kern-\nulldelimiterspace 
  #1 
  \vphantom{\big|} 
  \right|_{#2} 
  }}

\DeclarePairedDelimiter{\inp}\langle\rangle

\tikzcdset{every label/.append style = {font = \small}}

\title{The Descriptive Set Theory of C*-Algebraic Functors and the Kasparov Product}

\author{Austin Shiner}

\thanks{This work was supported by the Engineering and Physical Sciences Research Council (EP/X026647/1).}

\thanks{For the purpose of Open Access, the author has applied a CC BY public copyright licence to any Author Accepted Manuscript (AAM) version arising from this submission.}

\begin{document}

\begin{abstract}
We introduce a notion of a standard Borel parametrization of a category. We construct a standard Borel parametrization of the category of separable C*-algebras through the use of quotients of a universal C*-algebra. We prove that certain functors on the category of separable C*-algebras are Borel, including the maximal tensor product and the functor $q$ introduced by Cuntz. Lastly, we construct a standard Borel parametrization of the Kasparov category, and in particular, prove that the Kasparov product is Borel in the quasihomomorphism picture. This provides a new proof that the class of separable C*-algebras satisfying the UCT is analytic.
\end{abstract}

\maketitle

\section*{Introduction}

One of the most natural questions in almost any branch of mathematics is whether two objects in a given category are isomorphic. A standard way of approaching this question is to assign to each object an invariant taking values in a more tractable category. Thus, to classify a category $\sC$ up to isomorphism, one seeks a category $\sD$ and a functor $F \colon \sC \to \sD$ such that, for all $A,B \in \Ob(\sC)$,
\[
    A \cong B \quad \Longleftrightarrow \quad F(A) \cong F(B).
\]
This perspective is particularly important in the theory of C*-algebras, where a central theme has been the classification of separable nuclear C*-algebras by K-theoretic and tracial data. Such a classification, however, is useful only insofar as the invariant is more accessible than the original isomorphism problem. Descriptive set theory provides a framework for making this comparison precise, by allowing one to measure and compare the complexity of properties, constructions, and classification relations. For instance, in \cite{farah-2014-turbulence-orbit-equivalence-classification} and \cite{farah-2013-descriptive-set-theory-calgebra}, it is shown that, with respect to suitable parametrizations of the class of separable C*-algebras, a variety of well-studied properties of C*-algebras such as nuclearity and exactness, as well as constructions such as the K-theory functors, are Borel at the level of objects. 

\medskip

Much of the descriptive set theory of C*-algebras has thus far focused on the algebras themselves. By contrast, modern classification theory is fundamentally functorial: one seeks not only to classify objects, but also to understand morphisms between them. This perspective is already present in Elliott’s classification of AF algebras, where the classification of $\ast$-homomorphisms by ordered $K_0$-data is used as an essential ingredient in the classification of the algebras themselves \cite{elliott-1976-classification-inductive-limits-sequences}. R{\o}rdam further developed this framework in the purely infinite setting \cite{rordam-1995-classification-certain-infinite-simple}, and its importance has only increased in subsequent classification theory. In many recent results, hypotheses traditionally imposed on the algebras themselves are replaced or supplemented by corresponding hypotheses on the maps. See, for instance, \cite{gabe-2024-classification-O_infty-stable-algebras,carrion-2023-classifying-star-homomorphisms-unital-simple}.

\medskip

Motivated by this shift, we focus on studying {\it Borel parametrizations of categories}. This notion was first introduced in \cite{gardella-2016-conjugacy-cocycle-conjugacy-automorphisms} for the purpose of  studying the complexity of automorphism of $\mathcal{O}_2$. The object-level parametrizations used in \cite{kechris-1998-descriptive-classification-classes-calgebras, farah-2014-turbulence-orbit-equivalence-classification} provide standard Borel spaces of parameters for C*-algebras. A Borel parametrization of a category extends this by parametrizing both objects and morphisms compatibly, so that one can study the Borel complexity of functors. Beyond studying functors, the other reason we introduce this notion is to study the category $\mathsf{KK}$ and its associated functor. As we shall discuss below, the parametrization of morphisms is particularly well suited to analyze the complexity of the Kasparov product.

\medskip

More broadly, determining the descriptive complexity of the operations and invariants in operator algebras can have concrete classification-theoretic consequences, as complexity analysis provides a formal mechanism for proving non-classification results.
 Indeed, suppose that $\mathsf{C}$ is a category with a Borel structure and that isomorphism on $\Ob(\mathsf{C})$ is analytic but not Borel. Then no Borel invariant can classify objects of $\mathsf{C}$ up to isomorphism. This perspective has been used extensively in operator algebras, as isomorphism of separable C*-algebras is not Borel \cite{sabok-2016-completeness-isomorphism-problem-separable, camerlo-2001-completeness-isomorphism-relation-countable, elliott-2013-isomorphism-relation-separable-$c$algebras}; nor is isomorphism of separable von Neumann factors \cite{sasyk-2009-classification-problem-neumann-factors, sasyk-2010-turbulence-araki-woods-factors}. 
 One example of non-isomorphism results is \cite[Theorem 4]{speelman-2012-class-ii1-factors-many} where they show, through descriptive set-theoretic means, that there exists a $\mathrm{II}_1$ factor $M$ containing uncountably many group measure space Cartan subalgebras, none of which are conjugate by a stable automorphism of $M$. In the setting of C*-dynamics, \cite[Theorem B]{gardella-2018-actions-rigid-groups-uhfalgebras} uses descriptive set theory to show the existence of a countable group acting on a UHF algebra of infinite type with uncountably many non-cocycle conjugate strongly outer actions.



\medskip

Another example of the application of descriptive set theory to the study of operator algebras is the following. In 1981, Rosenberg and Schochet announced the universal coefficient theorem (UCT) for inductive limits of type I C*-algebras \cite[Theorem 4.2]{rosenberg-1981-classification-extensions-calgebras}. Whether every separable nuclear C*-algebra satisfies the UCT remains one of the central open problems in the theory. For the purpose of this paper, we use the following characterization as our definition: a separable C*-algebra $A$ satisfies the UCT if and only if it is $KK$-equivalent to a commutative C*-algebra. Recent work of  Pi, Szachniewicz, and Tartarotti shows that $KK$-equivalence is analytic \cite[Theorem E]{pi-2026-gametheoretic-unital-classification-theorem}; consequently, the class of separable unital C*-algebras satisfying the UCT is analytic. They then used this result to prove a game-theoretic refinement \cite[Theorem A]{pi-2026-gametheoretic-unital-classification-theorem} of the unital classification theorem.

\subsection*{Main Results}

Our first result is the following. Farah, Toms, and T\"ornquist asked whether the maximal tensor product is Borel at the level of objects \cite[Problem 9.5(i)]{farah-2014-turbulence-orbit-equivalence-classification}. We answer this affirmatively. In fact, we prove the stronger statement that the maximal tensor product is Borel not only on objects, but also on morphisms.

\begin{samepage}
\begin{maintheorem}[See Corollary \ref{Corollary Max Tensor Free Product Borel}]\label{Main Theorem 1}
    The following bifunctors are Borel:
    \begin{enumerate}[label=(\arabic*)]
        \item The maximal tensor product.
        \item The full free product.
    \end{enumerate}
\end{maintheorem}
\end{samepage}

Kania \cite{kania-2026-quotient-codings-descriptive-complexity} also independently showed that the maximal tensor product is Borel on objects. Our next main result concerns Kasparov's $KK$-functor.  In 1981, Kasparov introduced the category $\mathsf{KK}$ and the associated bivariant groups as a generalization of both $K$-theory and $K$-homology. The objects of $\mathsf{KK}$  are separable C*-algebras, and the morphisms from $A$ to $B$ consist of elements of the abelian group $KK(A,B)$, with composition given by the Kasparov product. There is a canonical functor
\begin{equation*}
KK: \Csep \longrightarrow \mathsf{KK}
\end{equation*}
which sends a separable C*-algebra to itself and a $\ast$-homomorphism to its class in $KK$. The $KK$-functor plays a central role in classification theory. For Kirchberg algebras, $KK$-theory is {\it the} classifying invariant \cite{phillips-2000-classification-theorem-nuclear-purely, kirchberg-1995-exact-calgebras-tensor-products}. It also appears throughout the classification theory of stably finite classifiable C*-algebras \cite{lin-2001-classification-simple-tracially-af, gong-2020-classification-finite-simple-amenable-a, gong-2020-classification-finite-simple-amenable, carrion-2023-classifying-star-homomorphisms-unital-simple}, and even in model-theoretic applications, such as the proof that $C_r^\ast(\mathbb{F}_2)$ is not elementarily equivalent to $C_r^\ast(\mathbb{F}_3)$ \cite{kunnawalkamelayavalli-2025-negative-resolution-calgebraic-tarski}. Beyond classification, $KK$-theory is closely connected to index theory \cite{kasparov-1988-equivariant-kk-theory-novikov} and the Baum--Connes conjecture \cite{higson-1998-baumconnes-conjecture}.

\medskip

While there are several equivalent descriptions of $KK$, the one we choose to use here is the {\it quasihomomorphism} picture, introduced by Cuntz \cite{cuntz-1987-new-look-kktheory}. We discuss the reason for this choice below.

\begin{maintheorem}[See Theorem \ref{Theorem KK Param Good}]\label{Main Theorem 2}
    There is a weak additive Borel parametrization of the category $\mathsf{KK}$, and the $KK$-functor $\Csep \to \mathsf{KK}$ is Borel. In particular, the Kasparov product is Borel at the level of representatives in the quasihomomorphism picture of $KK$.
\end{maintheorem}

The weak additive Borel parametrization of $\mathsf{KK}$ is constructed in paragraph \ref{Paragraph Param KK}.
Lastly, we give an application to the UCT. As mentioned above, Pi, Szachniewicz, and Tartarotti prove in \cite[Theorem E]{pi-2026-gametheoretic-unital-classification-theorem} that the class of separable unital C*-algebras satisfying the UCT is analytic. By investigating their argument, this result also extends to the non-unital setting. As an application of the Borelness of the Kasparov product (on representatives), we give a proof of the same result using operator algebraic methods.

\begin{maintheorem}[See Corollary \ref{theorem KK-equiv analytic} and Corollary \ref{Corollary UCT Analytic}]\label{Main Theorem 3}
    $KK$-equivalence is an analytic equivalence relation. In particular, the class of separable C*-algebras which satisfy the UCT is analytic.
\end{maintheorem}

This contrasts with the proof of Pi, Szachniewicz, and Tartarotti, which is based on Higson's universal characterization of $KK$ \cite{higson-1987-characterization-kk-theory}. More precisely, Higson characterizes $KK$-equivalence in terms of invariance under all functors satisfying certain axioms. Pi, Szachniewicz, and Tartarotti then introduce a first-order language $L_{KK}$ and a theory $T_{KK}$ whose models are precisely the functors satisfying Higson's conditions. By putting a suitable Borel structure on this language and analyzing the complexity of Higson's axioms, they show that the relevant class of algebras is analytic. The approach in this paper is instead much more concrete. Once Theorem \ref{Main Theorem 2} is established, it follows that $KK$-equivalence is an analytic equivalence relation. Indeed, two C*-algebras $A$ and $B$ are $KK$-equivalent precisely when there exist elements of $KK(A,B)$ and $KK(B,A)$ which are mutual inverses of each other with respect to the Kasparov product.
In our parametrization, this can be expressed by existential quantification over representatives, together with the Borel Kasparov product and the analytic relation of homotopy. 
\subsection*{Methods}

We now discuss the methods used in this paper. The key idea that allows us to prove the results above is the introduction of various quotient parametrizations of both C*-algebras and *-homomorphisms, which allows for a very natural analysis of the complexity of functors. These quotient parametrizations differ substantially from the standard parametrizations used in \cite{farah-2013-descriptive-set-theory-calgebra,farah-2014-turbulence-orbit-equivalence-classification} and \cite{kechris-1998-descriptive-classification-classes-calgebras}; however, we show that in many cases these parametrizations agree with the standard parametrizations; see Theorem \ref{Theorem I(U) equivalent parametrization main}. Let us describe one particular quotient parametrization, first of objects. Fix a separable C*-algebra $U$ which admits a quotient isomorphic to any separable C*-algebra. We equip the ideal lattice $\I(U)$ with its Effros Borel structure; this makes $\I(U)$ into a standard Borel space. The space $\I(U)$ then parametrizes the objects of $\Csep$ by sending an ideal $I \in \I(U)$ to the quotient $U/I$. In particular, for every separable C*-algebra $A$, there is some $I \in \I(U)$ such that $U/I \cong A$. We show that, in the appropriate Borel sense, this parametrization is equivalent to those used in \cite{farah-2014-turbulence-orbit-equivalence-classification, kechris-1998-descriptive-classification-classes-calgebras}. We additionally introduce a more general framework which allows natural parametrizations of certain subclasses of $C^\ast$-algebras, and is flexible enough to behave well with functorial constructions. This framework roughly consists of a standard Borel space $X$, and a Borel map $X \to \I(D)$ where $D$ is some fixed separable C*-algebra. One then naturally obtains a parametrization of quotients of $D$ by ideals selected by the map $X \to \I(D)$.

\medskip

This quotient parametrization of objects
was independently discovered by Kania in \cite{kania-2026-quotient-codings-descriptive-complexity}, whose results were released earlier this year. Kania uses this quotient parametrization to obtain Borel-complexity bounds for several regularity properties of C*-algebras, as well as to obtain Borel parametrizations of K-theory and tensor product maps. In particular, he independently proved that the maximal tensor product is Borel on objects. 
However, Kania focuses exclusively on the complexity of functors at the object level, while the focus of this work is on the complexity of functors at both the object and the morphism level.

\medskip

Now that we have described a quotient parametrization of separable C*-algebras, let us now describe how to parametrize $\ast$-homomorphisms. As above, let $U$ be a separable C*-algebra which admits a quotient isomorphic to every separable C*-algebra. After fixing a dense sequence $\Bu = (u_n)_{n=0}^\infty$ in $U$, we construct a standard Borel space 
which parametrizes $\ast$-homomorphisms between quotients of $U$, and hence between arbitrary separable C*-algebras up to choice of presentation. Informally, this space consists of triples $(I,J,\Bd)$, where $I,J \in \I(U)$ and $\Bd=(d_n)_{n=0}^\infty \in U^\bN$, such that the assignment
\[
    u_n + I \longmapsto d_n + J, \qquad (n \ge 0)
\]
uniquely determines a $\ast$-homomorphism $U/I \longrightarrow U/J$.
Thus the ideals $I$ and $J$ encode the domain and codomain, while the sequence $\Bd$ encodes the values of the map on a fixed dense set. 
This gives a concrete framework for computing the descriptive complexity of C*-algebraic functors, including those appearing in Theorem \ref{Main Theorem 1}. The same parametrization also provides a natural setting in which to study the Borel complexity of properties of $\ast$-homomorphisms.

\subsection*{Why the quasihomomorphism picture of \texorpdfstring{$KK$}{KK}?}

There are several equivalent descriptions of $KK$-theory. Kasparov originally defined the bivariant groups using cycles now known as Kasparov cycles \cite{kasparov-1981-operator-functor-extensions-algebras, kasparov-1984-operator-ktheory-its-applications}, while Higson later gave a universal-property characterization of the resulting functor \cite{higson-1987-characterization-kk-theory}. Another common description of $KK$ - one in which many modern C*-classification results are formulated  - is the Cuntz pair picture. In this picture, $KK(A,B)$ consists of homotopy classes of pairs of $\ast$-homomorphisms
\begin{equation*}
\phi,\psi: A \to \mathcal{M(B \otimes \mathcal{K}})
\end{equation*}
such that $\phi(a) - \psi(a) \in B \otimes \mathcal{K}$ for all $a \in A$. 
Next, as mentioned above, the description we choose to use in this paper is called the {\it quasihomomorphism picture} introduced by Cuntz \cite{cuntz-1983-generalized-homomorphisms-calgebras-kktheory, cuntz-1987-new-look-kktheory}. Cuntz introduced the notion of a quasihomomorphism, which is a generalized notion of a $\ast$-homomorphism. Cuntz showed that, for each C*-algebra $A$, there is a functorially constructed C*-algebra $qA$ such that quasihomomorphisms out of $A$ can be represented by ordinary $\ast$-homomorphisms from $qA$.
 Cuntz then showed that $KK(A,B)$ can be naturally identified with the set of homotopy classes of $\ast$-homomorphisms
\begin{equation*}
qA \longrightarrow B \otimes \mathcal{K}.
\end{equation*}
Lastly, one can modify Cuntz's quasihomomorphism picture to obtain a symmetrized version. It is shown in \cite[Corollary 5.1.13]{jensen-1991-elements-kktheory} that $KK(A,B)$ is naturally isomorphic to the set of homotopy classes of $\ast$-homomorphisms
\begin{equation*}
qA \otimes \mathcal{K} \longrightarrow qB \otimes \mathcal{K}.
\end{equation*}
In this description, the Kasparov product is  given by the composition of $\ast$-homomorphisms.

\medskip

Each of the five descriptions of $KK$ considered above has its own advantages and limitations. The Kasparov-cycle picture is particularly effective for computations. For example, it is the framework used by Fima and Germain in their computation of the $KK$-theory of amalgamated free products \cite{fima-2020-kktheory-amalgamated-free-products}. It is also flexible enough to accommodate several important variants of $KK$-theory, including $G$-equivariant \cite{kasparov-1988-equivariant-kk-theory-novikov}, ideal-related \cite{kirchberg-2000-nichtkommutative-michaelauswahlprinzip-und-klassifikation}, and nuclear versions \cite{skandalis-1988-notion-nuclearite-ktheorie-dapres}; see also the discussion in \cite{cuntz-2024-generalized-homomorphisms-kk-extra}. Its principal drawback is that the Kasparov product is highly intricate to construct in this picture and relies on Kasparov's technical theorem. See \cite[Section 18.4]{blackadar-1998-ktheory-operator-algebras} for a formal construction.

\medskip

The universal-property description is particularly concise and conceptually useful. It is the framework adopted by Pi, Szachniewicz, and Tartarotti in their proof that the UCT class is analytic \cite{pi-2026-gametheoretic-unital-classification-theorem}. Its principal limitation is that it is too abstract for most concrete computations.

\medskip

The Cuntz-pair picture is especially well suited to classification theory, and many modern classification and uniqueness results are formulated in this language. These include the stable $KK$-uniqueness theorem \cite{dadarlat-2001-asymptotic-unitary-equivalence-kktheory, dadarlat-2002-classification-nuclear-algebras, lin-2002-stable-approximate-unitary-equivalence}, Szab\'o's $KK$-uniqueness theorem \cite[Theorem A]{szabo-2026-uniqueness-theorem-kasparov-theory}, and several of the main results used in the proof of the unital classification theorem \cite{carrion-2023-classifying-star-homomorphisms-unital-simple}. A key advantage of this picture is that it allows one to impose and analyze properties such as absorption and fullness on the $\ast$-homomorphisms $A \to \mathcal{M}(B \otimes \mathcal{K})$ defining a Cuntz pair. These notions are closely connected with extension theory, notably through results such as the Elliott--Kucerovsky theorem \cite{elliott-2001-abstract-voiculescubrowndouglasfillmore-absorption-theorem}. As in the Kasparov-cycle picture, equivariant versions have also been developed, including $G$-equivariant $KK$-theory \cite{thomsen-1998-universal-property-equivariant-kktheory}. Its principal drawback is that the Kasparov product remains difficult to describe explicitly.

\medskip

We next consider the symmetrized quasihomomorphism picture. Its principal advantage is that the Kasparov product is represented simply by composition of $\ast$-homomorphisms. In particular, for fixed separable C*-algebras $A$, $B$, and $C$, it is shown in \cite[after Proposition 5.20]{lupini-2020-definable-khomology-separable-calgebras} that the Kasparov product
\begin{equation*}
KK(A,B) \times KK(B,C) \longrightarrow KK(A,C)
\end{equation*}
is Borel in this picture, since composition of $\ast$-homomorphisms is Borel. This does not address the situation in which $A$, $B$, and $C$ vary, but an analogue of Theorem \ref{Main Theorem 2} in the symmetrized picture would follow once the tensor product, the functor $q$, and composition are shown to be Borel in the relevant parametrizations. The fundamental drawback as observed by Cuntz and Gabe \cite{cuntz-2024-generalized-homomorphisms-kk-extra}, is that it is less well suited to applications, particularly those arising in classification theory. Indeed, in many applications the naturally occuring $KK$-elements are not expressed as maps $qA \otimes {\ensuremath {\mathcal{K}}} \to qB \otimes {\ensuremath {\mathcal{K}}}$, but rather as quasihomomorphisms, Cuntz pairs, or Kasparov modules.

\medskip

Lastly, we turn to our description of choice: the quasihomomorphism picture. Its main advantage is that it retains the flexibility needed for applications in classification theory while presenting the Kasparov product in a form that remains sufficiently concrete for a descriptive-set-theoretic analysis, particularly within the quotient parametrizations developed in this paper. Once again, as Cuntz and Gabe point out \cite{cuntz-2024-generalized-homomorphisms-kk-extra}, in applications to classification it is often important that one can represent a $KK$-element by a quasihomomorphism. In fact, there is a close connection with the Cuntz-pair picture and all of its applications: a Cuntz pair from $A$ to $B$ {\it is} a quasihomomorphism from $A$ to $B \otimes {\ensuremath {\mathcal{K}}}$, and hence canonically induces a $\ast$-homomorphism $qA \to B \otimes {\ensuremath {\mathcal{K}}}$. This map is an isomorphism between the two pictures of $KK$-theory \cite[Theorem 5.2.4]{jensen-1991-elements-kktheory}. Furthermore, as with the Kasparov-module picture, $G$-equivariant, ideal-related, and nuclear versions of $KK$-theory have been studied in the quasihomomorphism picture \cite{cuntz-2024-generalized-homomorphisms-kk-extra}.

\medskip

The Kasparov product is also sufficiently concrete in the quasihomomorphism picture to admit a descriptive-set-theoretic analysis. Its construction depends crucially on a certain $\ast$-homomorphism $\varphi_A$, and the key operation defining the product is precomposition of a representative with $\varphi_A$. The quotient parametrizations developed in this paper are particularly well suited to such operations: precomposition with a $\ast$-homomorphism is Borel whenever the relevant homomorphisms are compatible with the quotient parametrizations. Luckily, it was shown in \cite{cuntz-2024-generalized-homomorphisms-kk-extra}, using the notion of equivariant $\ast$-homomorphisms with respect to the action of a topological space on a C*-algebra, that the maps $\varphi_A$ can be chosen to satisfy the necessary compatibility condition. The Borelness of the Kasparov product then follows from the Borelness of composition of $\ast$-homomorphisms, together with the Borelness of the functor $q$ and of the maximal tensor product.

\medskip

\enlargethispage{\baselineskip}
\enlargethispage{\baselineskip}

We end the introduction with an outline of the paper. In Section \ref{Section Parametrizations of C*-Algebras: Objects}, we introduce the quotient parametrization of separable C*-algebras and compare it with the standard parametrizations used in \cite{kechris-1998-descriptive-classification-classes-calgebras, farah-2014-turbulence-orbit-equivalence-classification}. Section \ref{Section Parametrizations of C*-Algebras: Morphisms} develops the corresponding morphism-level framework: we define our notion of a Borel parametrization of  a category, develop a parametrization of the category of separable C*-algebras that makes use of the object level quotient parametrization, and compare to the notion of parametrization in \cite{gardella-2016-conjugacy-cocycle-conjugacy-automorphisms}. In Section \ref{Section Borel Functors}, we prove that the maximal tensor product, the full free product, and Cuntz's $q$-functor are Borel functors. Section \ref{Section KK-Theory and a Construction of the Kasparov Product} recalls the quasihomomorphism picture of $KK$ and the construction of the Kasparov product in this picture. 
In Section \ref{Section The Kasparov Product is Borel} we introduce the necessary background of actions of topological spaces on C*-algebras, show how to use the results in \cite{cuntz-2024-generalized-homomorphisms-kk-extra} to obtain a quotient-compatible construction of the maps $\varphi_A$, and show that the Kasparov product is Borel.
Finally, in Section \ref{Section Parametrizing the Category KK}, we use these results to construct a Borel parametrization of the category $\mathsf{KK}$, including its additive structure.\\


\subsection*{Acknowledgements}

The author thanks Jennifer Pi and Stuart White for their many helpful comments, careful proofreading, and guidance. The author is also grateful to Tomasz Kania for his numerous helpful comments and, in particular, for drawing attention to the results in \cite{cuntz-2024-generalized-homomorphisms-kk-extra}, which led to substantial revisions and simplifications of the manuscript.
\subsection*{AI Statement and Timeline}

This project began at the start of 2026 as a predominantly human undertaking, with ChatGPT 5.6 initially used only for literature searches. The central ideas of using quotient parametrizations and parametrizations of morphisms to establish the Borelness of the maximal tensor product, full free product, and Kasparov product were developed entirely by the author.

In April, the author was made aware of a preprint by Kania \cite{kania-2026-quotient-codings-descriptive-complexity}, who had independently used a similar quotient parametrization to establish that the maximal tensor product is Borel on objects. The author has nevertheless retained this result in the present manuscript, since the arguments developed here also establish Borelness on morphisms.

An initial manuscript was completed in July. In preparing it, ChatGPT 5.6 was used to assist with proofs of certain technical Borelness results, such as Proposition \ref{Proposition Change of Basis}.  The author substantially revised and rewrote the proof of this proposition. The proofs of the main results, including Theorem \ref{Theorem Max Tensor Free Product Borel}, were developed entirely by the author, with ChatGPT used only to identify and correct errors. 
The statements of all results were likewise formulated by the author. ChatGPT was not used to generate any of the key mathematical ideas in the paper. ChatGPT 5.6 was used for proofreading, improving the prose, and suggesting corrections to errors throughout the manuscript.

The initial manuscript included a section devoted to an explicit and technical construction of an ideal-compatible version of the map $\varphi_A$, introduced in Section \ref{Section KK-Theory and a Construction of the Kasparov Product}, following Cuntz's original construction in \cite{cuntz-1987-new-look-kktheory}. It also employed a slightly different notion of a Borel parametrization of a category.

Following circulation of the manuscript in July, Kania provided numerous helpful comments that led to substantial revisions. In particular, he pointed out that the existence of the ideal-compatible map $\varphi_A$ had already been established in \cite{cuntz-2024-generalized-homomorphisms-kk-extra}. Around the same time, Jennifer Pi brought to the author's attention that Borel parametrizations of morphisms had previously been introduced in \cite{gardella-2016-conjugacy-cocycle-conjugacy-automorphisms}. These observations prompted an almost complete rewrite of the manuscript over the following months.

During this rewriting process, ChatGPT was again used for literature searches, proofreading, and identifying and correcting errors. In addition, ChatGPT 6 was used as a brainstorming aid in arriving at the correct formulation of the technical Lemma \ref{Lemma KK Morphism Transfer} and developing its proof. Apart from this lemma and the technical assistance described above, all mathematical results and their proofs were developed by the author, with ChatGPT otherwise used only for identifying and correcting errors.



\newpage

\section{Parametrizations of C*-algebras: objects}\label{Section Parametrizations of C*-Algebras: Objects}

In this section, we present a new parametrization of the class of separable C*-algebras and show that it is equivalent to many of the standard parametrizations introduced in \cite[Section 2]{farah-2014-turbulence-orbit-equivalence-classification}.
In the aforementioned paper, the authors introduce a definition of a parametrization of the objects of a category. 

\begin{definition}\label{Def Object Parametrization}
    Let $\sC$ be a category. 
    \begin{enumerate}[label=(\arabic*)]
        \item A {\it standard Borel parametrization of $\Ob(\sC)$} is a pair $(X,f)$, where $X$ is a standard Borel space, and $f: X \to \Ob(\sC)$ is a function such that every object of $\sC$ is isomorphic, in $\sC$, to $f(\xi)$ for some $\xi \in X$.
        \item Given a parametrization $(X,f)$ of $\operatorname{Ob}(\mathsf C)$, this induces an equivalence relation $\cong ^{(X,f)}$ on $X$ defined by
        $$ x \cong^{(X,f)} y \iff f(x)\text{ is isomorphic to }f(y).$$
        \item A parametrization $(X,f)$ of $\operatorname{Ob}(\mathsf C)$ is called {\it good} if $\cong^{(X,f)}$ is analytic as a subset of $X \times X$.
        \item Given two parametrizations $(X,f),(Y,g)$ of $\C$, a {\it Borel homomorphism} of $(X,f)$ to $(Y,g)$ is a Borel function $\rho: X \to Y$ such that $g(\rho(\xi))$ is isomorphic to $f(\xi)$ for all $\xi \in X$. 
        \item A {\it Borel isomorphism} from $(X,f)$ to $(Y,g)$ is a Borel bijective homomorphism. We say $(X,f)$ and $(Y,g)$ are {\it equivalent} if there exists an isomorphism from $(X,f)$ to $(Y,g)$.
    \end{enumerate}
    By the Borel-Schr\" oder-Bernstein theorem, (5) is equivalent to 
    \begin{enumerate}
        \item [(5')] There exist Borel monomorphisms of $(X,f)$ to $(Y,g)$ and of $(Y,g)$ to $(X,f)$.
    \end{enumerate}
\end{definition}

We emphasize that $(X,f)$ parametrizes $\Ob(\sC)$, not the category $\sC$ itself.
We next recall one of the standard Borel parametrizations of the objects of $\mathsf{C}^\ast_{\mathsf{sep}}$ introduced in \cite[Section 2]{farah-2014-turbulence-orbit-equivalence-classification}.\\

\nparagraph{The parametrization $\Xi$.}\label{Parametrization Xi} Let $\P = \{p_n: n \ge 0\}$ be an enumeration of all $\bQ[i]$-$\ast$-polynomials in countably many variables with zero constant term.
 Note that $\bR^\bN$ with the product topology is a Polish space. Let $\Xi \sbq \bR^\bN$ be the set of all $\de = (\de_n)_{n=0}^\infty \in \bR^\bN$ such that there exists a separable C*-algebra $A$, and a generating sequence $y = (y_n)_{n=0}^\infty \in A$, such that $\de_n = \|p_n(y)\|$ for all $n \ge 0$. Then $\Xi$ is a closed subset of $\bR^\bN$ and is therefore a standard Borel space.
To see how $\Xi$ parametrizes the objects of $\mathsf{C}^\ast_{\mathsf{sep}}$, first consider the free non-unital countable unnormed $\bQ[i]$-$\ast$-algebra $\V$. Concretely, $\V$ can be identified with $\P$, but we write $\V$ instead to emphasize its algebraic structure. Given $\de \in \Xi$, set $I_\de = \{p_n \in \P: \de_n =0\}$, and let $A_\de$ be the norm completion of $\V/I_\de$ with respect to the norm $\|p_n + I_\de\| = \de_n$. As shown in \cite[Proposition 3.1]{farah-2014-turbulence-orbit-equivalence-classification}, $\Xi$ along with the map $\de \mapsto A_\de$ is a good parametrization of the objects of $\mathsf{C}^\ast_{\mathsf{sep}}$. \\

Recall the Effros-Borel structure on a Polish space.

\begin{definition}
    Let $X$ be a Polish space. Let $\F(X)$ denote the set of closed subsets of $X$. We equip $\F(X)$ with the $\si$-algebra $\E(X)$ generated by the following sets:
    $$\{F \in \F(X): F \cap U \ne \es\} \qwhere U \sbq X \text{ is open.}$$
    The pair $(\F(X), \E(X))$ is called the {\it Effros-Borel space} of $X$.
\end{definition}

It is a standard fact that the Effros-Borel space of a Polish space is standard Borel, see eg Theorem 3.3.10 in \cite{srivastava-1998-course-borel-sets}. 
Next, given a C*-algebra $A$ let $\I(A)$ denote the space of ideals of $A$ equipped with induced $\si$-algebra structure coming from $\E$. This is called the {\it Effros-Borel structure} on $\I(A)$.\\

One standard fact that we will continually use is the following. We refer the interested reader to Appendix A for the proof.
\begin{lemma}\label{lemma distance Borel}
    Let $X$ be a separable complete metric space. Then the map
    \begin{equation*}
        X \times (\F(X)\setminus \{\emptyset\}) \to \bR \quad\text{given by}\quad (x,F) \mapsto d(x,F) 
    \end{equation*}
    is Borel.
\end{lemma}
Note that Lemma \ref{lemma distance Borel} implies that if $D$ is a separable C*-algebra, then the map
\begin{equation*}
    D \times \I(D) \to \bR \quad\text{given by}\quad (a,I) \mapsto \|a+ I\|_{D/I}
\end{equation*}
is Borel. Another standard result is the following, and we similarly defer the proof to Appendix A.

\begin{proposition}\label{Proposition I(A) is Borel}
    Let $A$ be a separable C*-algebra. Then $\I(A)$ is a Borel subset of $\F(A)$.
\end{proposition}

Next, we introduce a general, abstract framework that lets us parametrize certain classes of quotients of a fixed C*-algebra.

\begin{definition}
An {\it $X$-indexing} of $\I(D)$ is a Borel map $\Phi_D: X \to \I(D)$. We call the pair $(D,\Phi_D)$ an {\it $X$-indexed} C*-algebra.
We call an $X$-indexing $\Phi_D$ {\it strict} if it is a bijection.\\

    \nparagraph{The parametrization $(X,C^\ast_{\Phi_D})$.}
    Given a separable C*-algebra $D$ and an $X$-indexing $\Phi_D$ of $\I(D)$, we define the category $\sC^\ast(\Phi_D)$ to be the full subcategory of $\mathsf{C}^\ast_{\mathrm{sep}}$ whose objects are C*-algebras isomorphic to $D/\Phi_D(\xi)$ for some $\xi \in X$. The map 
    $$C_{\Phi_D}^\ast: X \to \Ob(\sC^\ast(\Phi_D))
    \quad\text{given by}\quad C^\ast_{\Phi_D}(\xi) \coloneqq D/\Phi_D(\xi)$$
    is a standard Borel parametrization of the objects of $\sC^\ast(\Phi_D)$, called the {\it induced parametrization}, or the {\it parametrization induced by $\Phi_D$}. We will see that this parametrization of objects is {\it good} in Section \ref{Section Parametrizations of C*-Algebras: Morphisms}.
\end{definition}

\begin{example}\label{Examples Encodings}
    \begin{enumerate}[label=(\arabic*)]
        \item Let $X = \{\ast\}$ be a one-point set. Then an $X$-indexed C*-algebra $(D,\Phi_D)$ is just a choice of ideal $I_0 \in \I(D)$, and the induced parametrization parametrizes all C*-algebras isomorphic to $D/I_0$.
        \item Let $D$ be any separable C*-algebra. Then there is a natural strict $\I(D)$-indexing of $\I(D)$ given by the identity map $\id_{\I(D)}: \I(D) \to \I(D)$. We call this the {\it canonical indexing} of $\I(D)$. We call the parametrization induced by the canonical indexing the {\it canonical parametrization} on $\I(D)$. This parametrizes exactly the class of C*-algebras that are isomorphic to $D/I$ for some ideal $I \sbq D$.
        \item Let $U$ be a separable C*-algebra which surjects onto every separable C*-algebra. We call such $U$ {\it surjectively universal}\footnote{An example of a surjectively universal C*-algebra is the non-unital universal C*-algebra generated by countably many contractions.}. 
        Then any strict $X$-indexing on $U$ (for instance, the canonical one) parametrizes the objects of $\Csep$.
        As we shall see in Theorem \ref{Theorem I(U) equivalent parametrization main}, this parametrization of objects is equivalent to the parametrization $\Xi$.
        \item Any strict $X$-indexing on $C^\ast(F_\infty)$ induces a parametrization of all unital, separable C*-algebras.
        \item Let $U$ be a surjectively universal C*-algebra and let $\Phi_U$ be a strict $X$-indexing of $\I(U)$. Define an $X$-indexing on $U\otimes \K$ by
        $$\Phi_{U \otimes \K}: X \to \I(U \otimes \K) \quad\text{given by} \quad \xi \mapsto \Phi_U(\xi) \otimes \K.$$
        As we shall see in Section \ref{Section Borel Functors}, this map is Borel.
        Since 
        \begin{equation*}
            (U \otimes \K)/(\Phi_U(\xi) \otimes \K) \cong (U/\Phi_U(\xi)) \otimes \K,
        \end{equation*}
        the induced parametrization parametrizes all C*-algebras of the form $A \otimes \K$ for some separable C*-algebra $A$. This example, and many like it in the coming sections, illustrates why $X$-indexed parametrizations are very natural. 
    \end{enumerate}
\end{example}


It is useful to note that the quotient parametrizations of ${\mathsf{C}}^\ast_{\mathrm{sep}}$ of \ref{Examples Encodings} (3) are equivalent to the parametrization $\Xi$ of \ref{Parametrization Xi}, so that the results of \cite{farah-2014-turbulence-orbit-equivalence-classification,farah-2013-descriptive-set-theory-calgebra} can equally be applied in this framework. This was first established by Kania \cite[Remarks 7.1 and 7.4]{kania-2026-quotient-codings-descriptive-complexity} in the unital setting, who additionally proved that the equivalence can be implemented by a map continuous in the Wijsman topology. Our proof, discovered independently, gives explicit Borel maps to demonstrate this, and can be found in Appendix \ref{Appendix A}.

\begin{theorem}\label{Theorem I(U) Equivalent Parametrization 1}
Let $U$ be the non-unital universal C*-algebra generated by countably many contractions. The canonical parametrization on $\I(U)$ of the objects of $\Csep = \sC^\ast(\id_{\I(U)})$ is equivalent to the parametrization $\Xi$.
\end{theorem}


 \begin{lemma}\label{Lemma Surjection Pullback}
    Let $D$ and $E$ be separable C*-algebras, and suppose $\phi: D \to E$ is a $\ast$-homomorphism. Then the map
    $$P_\phi: \I(E) \to \I(D) \quad\text{given by} \quad P_\phi(I) = \phi^{-1}(I)$$
    is Borel. Furthermore, if $\phi$ is surjective, then $P_\phi$ is injective and the map
    $$\phi^\sharp: \operatorname{Bor}(X, \I(E)) \to \operatorname{Bor}(X,\I(D))\quad \text{given by}\quad \phi^\sharp(\Phi) = P_\phi \circ \Phi$$
    is injective and satisfies
    $$D/(\phi^\sharp \Phi)(\xi) \cong E/\Phi(\xi) \quad \FORAL \xi \in X.$$
    where $\operatorname{Bor}(X,Y)$ denotes the set of Borel maps from $X$ to $Y$.
\end{lemma}
\begin{proof}
    Let $a \in D$ and $r>0$. Let
    $$\I_{B(a,r)} = \{I \in \I(D): I \cap B(a,r) \ne \es\}.$$
    Then we must show that
    $$P_\phi^{-1}(I_{B(a,r)}) = \{J\in \I(E): \phi^{-1}(J) \cap B(a,r) \ne \es\}$$
    is Borel. Note that 
    $$\phi^{-1}(J) \cap B(a,r) \ne \es\quad\text{if and only if} \quad \|a + \phi^{-1}(J)\|_{D/\phi^{-1}(J)} = d(a,\phi^{-1}(J)) < r.$$
    The induced map
    $$\wt \phi_J: D/\phi^{-1}(J) \to E/J\quad\text{given by}\quad d + \phi^{-1}(J) \mapsto \phi(d) + J$$
    is injective, and hence isometric. Thus $\|a + \phi^{-1}(J)\|_{D/\phi^{-1}(J)} = \|\phi(a) + J\|_{E/J}$ and so 
    $$P_\phi^{-1}(I_{B(a,r)}) = \{J\in \I(E): \|\phi(a) + J\| < r\}$$
    it follows from Lemma \ref{lemma distance Borel} that this is a Borel set and hence $P_\phi$ is a Borel function. 
    
    If $\phi$ is surjective and $\phi^{-1}(J_0) = \phi^{-1}(J_1)$, then surjectivity of $\phi$ implies $J_0 = J_1$ and hence $P_\phi$ is injective.\\
    
    Next, since $\phi$ is surjective, for any $\Phi: X \to \I(E)$ Borel and $\xi \in X$, we also have
    $$D/(\phi^\sharp \Phi)(\xi) =D/\phi^{-1}(\Phi(\xi)) \cong E/\Phi(\xi).$$
    And as already shown $P_\phi$ is injective, hence so is $\phi^\sharp$. 
\end{proof}


\begin{theorem}\label{Theorem I(U) equivalent parametrization main}
    Let $\Phi_D$ be a strict $X$-indexing of $\I(D)$, and let $\Phi_E$ be a strict $Y$-indexing of $\I(E)$. Suppose $D,E$ surject onto each other. Then $\sC^\ast(\Phi_D) = \sC^\ast(\Phi_E)$ and the induced parametrizations $(X,C^\ast_{\Phi_D})$ and $(Y,C^\ast_{\Phi_E})$ are equivalent parametrizations of this category.
    
    In particular, if $U$ is any surjectively universal strict $X$-indexed C*-algebra, then the induced parametrization of $\Ob(\Csep)$ is equivalent to $\Xi$.
\end{theorem}
\begin{proof}

Since $\Phi_D$ is strict, $\Ob(\sC^\ast(\Phi_D))$ is exactly the class of C*-algebras $A$ such that $A \cong D/J$ for some $J \in \I(D)$, and similarly for $E$.
    Let $\pi: D \twoheadrightarrow E$ be a surjection. Given $J \in \I(E)$, we then have $\pi^{-1}(J) \in \I(D)$ and 
    $$E/J \cong D / \pi^{-1}(J)$$
    and so $E/J \in \Ob(\sC^\ast(\Phi_D))$. Hence $\Ob(\sC^\ast(\Phi_E)) \sbq \Ob(\sC^\ast(\Phi_D))$. By symmetry, $\Ob(\sC^\ast(\Phi_D)) = \Ob(\sC^\ast(\Phi_E))$. Since both categories are full subcategories of $\Csep$, it follows that $\sC^\ast(\Phi_D) = \sC^\ast(\Phi_E)$.\\

    Next we construct a Borel monomorphism $\ap: (Y, C^\ast_{\Phi_E}) \to (X,C^\ast_{\Phi_D})$. Consider 
    $$\ap = \Phi_D^{-1} \circ \pi^\sharp(\Phi_E): Y \to X.$$
    Then $\ap$ is Borel and injective since $\pi$ is surjective. By Lemma \ref{Lemma Surjection Pullback}, for any $\eta \in Y$ we have 
    $$D/\Phi_D(\ap(\eta)) = D/(\pi^\sharp \Phi_E)(\eta) \cong E/\Phi_E(\eta)$$
    and hence $\ap$ is a monomorphism. By symmetry there also exists a monomorphism $(X,C^\ast_{\Phi_D}) \to (Y, C^\ast_{\Phi_E})$ and hence these parametrizations are equivalent.\\

    For the final assertion, let $W$ be the non-unital universal C*-algebra generated by countably many contractions, equipped with its canonical strict $\I(W)$-parametrization. Then $W$ is surjectively universal, so given any surjectively universal strict $X$-indexed $U$, we have that $U$ and $W$ surject onto each other and hence the induced parametrizations are equivalent. By Theorem \ref{Theorem I(U) Equivalent Parametrization 1}, we see that $(X,C^\ast_{\Phi_U})$ is equivalent to $\Xi$.
\end{proof}

As we shall see in Section \ref{Section Parametrizations of C*-Algebras: Morphisms}, the parametrization $(X, C^\ast_{\Phi_D})$ is a good parametrization of $\Ob(\sC^\ast(\Phi_D))$.

\section{Parametrizations of C*-algebras: morphisms}\label{Section Parametrizations of C*-Algebras: Morphisms}

In this section, we recall and expand upon the notion of a Borel parametrization of a category (first introduced in \cite{gardella-2016-conjugacy-cocycle-conjugacy-automorphisms} for the purpose of studying the complexity of cocycle conjugacy), we construct a parametrization of $\ast$-homomorphisms, and show that this gives a Borel parametrization of $\Csep$.

\begin{definition}\label{Def Borel Category}
    Let $\sC$ be a category. A {\it weak Borel parametrization of $\sC$} is a tuple $(X,Z,f,g,\circ_Z, \id_Z)$ consisting of the following:
    
    \begin{enumerate}[label=(\arabic*)]
        \item A standard Borel parametrization $f: X \to\Ob(\sC)$.
        \item A Borel subset $ Z \sbq X^2 \times Y$ where $Y$ is a standard Borel space. If $\mathfrak{u} = (\xi_0,\xi_1,\mathbf{u}) \in Z$, we call $\xi_0$ the domain parameter, and $\xi_1$ the codomain parameter of $\mathfrak{u}$.
        \item A map $g:Z \to \operatorname{Mor}(\mathsf{C})$.
        \item A Borel map
        $\circ_Z: {\mathrm{CompPair}}_Z \to Z$,
        where
        \[
        \mathrm{CompPair}_Z \coloneqq \{((\xi_0,\xi_1,\Bu),(\xi_0', \xi_1', \Bu')) \in Z^2: \xi_1 = \xi_0'\}.
        \]
        We write $(\xi_0',\xi_1', \Bu') \circ_Z (\xi_0, \xi_1,\Bu) $ instead of $\circ_Z((\xi_0,\xi_1,\Bu),(\xi_0',\xi_1',\Bu'))$. 
        \item A Borel map $\id_Z : X \to Z$.
    \end{enumerate}
     We require the following conditions:
    \begin{enumerate}[label=(\arabic*)]
        \item For any $(\xi_0,\xi_1,\zeta)\in Z$, we have
        $g(\xi_0,\xi_1,\zeta) \in \Hom_\mathsf C(f(\xi_0), f(\xi_1))$.
        \item For any $\xi_0,\xi_1 \in X$ and morphism $\phi \in \Hom_{\sC}(f(\xi_0),f(\xi_1))$ there exists $\zeta \in Y$ such that $(\xi_0,\xi_1,\zeta) \in Z$ and $g(\xi_0,\xi_1,\zeta) = \phi$.
        \item For any $({\mathfrak{u}},{\mathfrak{v}}) = ((\xi_0,\xi_1,\zeta),(\xi_1,\xi_2,\zeta')) \in \mathrm{CompPair}_Z$, we have
        $${\mathfrak{v}} \circ_Z {\mathfrak{u}}\in Z[\xi_0,\xi_2] \coloneqq \{(\xi,\xi',\ga) \in Z: \xi = \xi_0, \xi' = \xi_2\}.$$
        \item For any $(\fu, \fv) \in \mathrm{CompPair}_Z$, we have $
            g(\fv \circ_Z \fu) = g (\fv) \circ g (\fu)$.
        \item For any $\xi \in X$, we have $\id_Z(\xi) \in Z[\xi,\xi]$ and  $g(\id_Z(\xi)) = \id_{f(\xi)}$.
    \end{enumerate}
        If $\circ_Z$ is associative, we call $(X,Z,f,g,\circ_Z,\mathrm{id}_Z)$ a {\it Borel parametrization of $\mathsf{C}$}. 
        We call the weak parametrization $(X,Z, f, g, \circ_Z, \id_Z)$ {\it good} 
        \[
        \mathrm{Iso}_Z \coloneqq  \{\mathfrak{u} \in Z: g(\mathfrak{u})\text{ is an isomorphism}\}
        \]
        is analytic, and {\it strongly good} if $\mathrm{Iso}_Z$ is additionally Borel. Note that if $(X,Z,f,g,\circ_Z,\mathrm{id}_Z)$ is good, then the associated object parametrization $f: X \to \mathrm{Ob}(\mathsf{C})$ is a good parametrization of objects in the sense of Definition \ref{Def Object Parametrization}. Lastly, the notion of a good parametrization in \cite{gardella-2016-conjugacy-cocycle-conjugacy-automorphisms} corresponds to our notion of a strongly good parametrization. We adopt this notation so that a good parametriztation of a category automatically induces a good parametrization of its objects in the sense of Definition \ref{Def Object Parametrization}.
\end{definition}

\begin{definition}
Suppose that $\mathtt{Param}_i = (X_i,Z_i,f_i,g_i,\circ_i,\mathrm{id}_i), i=0,1$ are weak parametrizations of a category $\mathsf{C}$. A {\it morphism of weak parametrizations} from $\mathtt{Param}_0$ to $\mathtt{Param}_1$ is a triple $(\alpha,\beta,\eta)$ consisting of Borel maps $\alpha: X_0 \to X_1, \beta: Z_0 \to Z_1$ and a family of morphisms $\eta=(\eta_\xi)_{\xi \in X_0}$ in $\mathsf{C}$ such that:
\begin{enumerate}
    \item For every $\xi \in X_0$, the morphism $\eta_\xi: f_0(\xi) \to f_1(\alpha(\xi))$ is an isomorphism.
    \item For every $\mathfrak{u} \in Z_0[\xi,\xi']$, we have $\beta(\mathfrak{u}) \in Z_1[\alpha(\xi),\alpha(\xi')]$.
    \item For every $\mathfrak{u} \in Z_0[\xi,\xi']$, we have $g_1(\beta(\mathfrak{u})) \circ \eta_{\xi} = \eta_{\xi'} \circ g_0(\mathfrak{u})$.
\end{enumerate}
We say $\mathtt{Param}_0$ and $\mathtt{Param}_1$ are {\it equivalent} if there are morphisms in both directions. The above definitions extend those introduced in \cite{gardella-2016-conjugacy-cocycle-conjugacy-automorphisms}: given a parametrization in the sense above, the projection maps give Borel source and range maps, and, conversely, given a parametrization in the sense of \cite{gardella-2016-conjugacy-cocycle-conjugacy-automorphisms}, one can easily form a Borel space of composable pairs.
\end{definition}

\nparagraph{The parametrization $\Hom(\Phi_D,\Phi_E;\Bd)$.} Given an $X$-indexing $\Phi_D$ of $\I(D)$, we shall construct a standard Borel parametrization of $\sC^\ast(\Phi_D)$. As shown in Section \ref{Section Parametrizations of C*-Algebras: Objects}, 
the pair $(X,C^\ast_{\Phi_D})$ is a standard Borel parametrization of the objects of $\sC^\ast(\Phi_D)$. It remains to parametrize the morphisms. We prove a slightly more general statement: given an $X$-indexing $\Phi_D$ of $\I(D)$ and a $Y$-indexing $\Phi_E$ of $\I(E)$, we shall parametrize all $\ast$-homomorphisms of the form $A \to B$, where $A \cong D/\Phi_D(\xi)$ and $B \cong E/\Phi_E(\eta)$ for some $\xi \in X$ and $\eta \in Y$.

Let $\Phi_D$ be an $X$-indexing of $\I(D)$, and let $\Phi_E$ be a $Y$-indexing of $\I(E)$. Recall that $\P$ is the set of all noncommutative $\bQ[i]$-$\ast$-polynomials in countably many variables with zero constant term. Given a dense sequence $\mathbf d = (d_n)_{n \ge 0} \in D^\bN$, we define $\Hom (\Phi_D,\Phi_E; \mathbf d)$ to be the following set:
$$\bigl\{(\xi,\eta,\Bu)\in X \times Y \times E^{\mathbb N} : 
 \forall p\in \P,\ 
\|p(\mathbf u)+\Phi_E(\eta)\|_{E/\Phi_E(\eta)}
\le
\|p(\mathbf d)+\Phi_D(\xi)\|_{D/\Phi_D(\xi)}
\bigr\}$$
Since $\P$ is countable, by Lemma \ref{lemma distance Borel} we see that $\Hom (\Phi_D,\Phi_E; \mathbf d)$ is a Borel subset of the standard Borel space $X \times Y \times E^\bN$.

We next construct the map which sends an element $\fu = (\xi,\eta, \Bu) \in \Hom(\Phi_D,\Phi_E;\Bd)$ to the $\ast$-homomorphism $\Te_\fu: D/\Phi_D(\xi) \to E/\Phi_E(\eta)$ that it represents.

\begin{lemma}\label{lemma *-hom polynomial inequality}
    Let $A,B$ be C*-algebras. Let $\mathbf a = (a_n)_{n\ge 0} \in A^\bN$ be dense and let $\mathbf b = (b_n)_{n \ge 0} \in B^\bN$ be any sequence. Then the following are equivalent:
    \begin{enumerate}[label=(\arabic*)]
        \item There exists a unique $\ast$-homomorphism $\te: A \to B$ such that $\te(a_n) = b_n$ for all $n \ge 0$.
        \item For any $p \in \P$, we have $\|p(\mathbf b)\| \le \|p(\mathbf a)\|$.
    \end{enumerate} 
\end{lemma}
\begin{proof}
    $(1) \implies (2)$ follows immediately from contractivity of $\ast$-homomorphisms. For $(2) \implies (1)$, suppose $\|p(\mathbf b)\| \le \|p(\mathbf a)\|$ for all $p \in \P$. Define
    $$A_0 = \{p(\Ba): p \in \P\} \sbq A$$
    which is a dense $\bQ[i]$-$\ast$-subalgebra of $A$. Define
    $$\te_0: A_0 \to B \quad\text{given by} \quad \te_0(p(\mathbf a)) = p(\mathbf b).$$
    To see $\te_0$ is well-defined, if $p(\mathbf a) = q(\mathbf a)$, then $p-q \in \P$ and so
    $$\|(p-q)(\mathbf b)\| \le \|(p-q)(\mathbf a)\| = 0.$$
    So $p(\mathbf b) = q(\mathbf b)$, hence $\te_0$ is well-defined. Clearly $\te_0$ is a contractive $\ast$-homomorphism on $A_0$, and hence extends uniquely to a $\bC$-linear $\ast$-homomorphism $\te$ on all of $A$. Lastly, the uniqueness statement of (1) follows from the fact that any two continuous maps which agree on a dense subset must be equal everywhere.
\end{proof}

Given a dense sequence $\mathbf{d} \in D^\mathbb{N}_\mathrm{dense}$ and  ${\mathfrak{u}}=(\xi,\eta,\mathbf u) \in \Hom (\Phi_D,\Phi_E; \mathbf d)$, noting that $(d_n + \Phi_D(\xi))_{n \ge 0}$ is dense in $D/\Phi_D(\xi)$, by Lemma \ref{lemma *-hom polynomial inequality} we define 
$$\Te_{\mathfrak{u}}^{(\Phi_D,\Phi_E;\Bd)} : D/\Phi_D(\xi) \to E/\Phi_E(\eta)$$
to be the unique $\ast$-homomorphism such that 
$$\Te_{\mathfrak{u}}^{(\Phi_D,\Phi_E;\Bd)} (d_n + \Phi_D(\xi)) = u_n + \Phi_E(\eta) \quad \FORAL n \ge 0.$$
We call this the {\it $\ast$-homomorphism  induced by $\mathfrak{u}$}. 

If $\theta:D /\Phi_D(\xi) \to E/\Phi_E(\eta)$, then $\theta = \Theta_{\mathfrak{u}}$ for some $\mathfrak{u} =(\xi,\eta, \mathbf{u}) \in \operatorname{Hom}(\Phi_D,\Phi_E; \mathbf{d})$. Indeed, let $q_\eta: E \to E/\Phi_E(\eta)$, then for each $n \ge 0$ pick $u_n \in q_\eta^{-1}( \te(d_n + \Phi_D(\xi)))$ and set $\mathbf{u} = (u_n)_{n \ge 0}$. Then $\theta=\Theta_\mathfrak{u}$.

A natural question is the extent to which the parametrization depends on the dense sequence $\Bd$. As we shall shortly see, all of these parametrizations are equivalent. In fact, if we vary the dense sequence in a Borel way then the parametrizations will also vary in a Borel way, and we make this statement precise now. This result will also be used to construct the associative product on $\operatorname{Hom}(\Phi_D,\Phi_D; \mathbf{d})$.

\nparagraph{The parametrization $\Hom^T$.}
Suppose we have a standard Borel space $T$, an $X$-indexing $\Phi_D$ of $\I(D)$, and a $Y$-indexing $\Phi_E$ of $\I(E)$. Furthermore, suppose, for each $t \in T$, that we have a dense sequence $\iota(t) = (\iota_n(t))_{n \ge 0} \in D^\bN$ such that the map $t \mapsto \iota(t)$ is Borel. Then we define
$$\Hom^T(\Phi_D,\Phi_E; \iota) = \{(t,(\xi,\eta,\Bu) )\in T \times (X \times Y \times E^\bN): (\xi,\eta,\Bu) \in \Hom(\Phi_D,\Phi_E;\iota(t))\}.$$
Clearly, $\Hom^T(\Phi_D,\Phi_E;\iota)$ is a Borel subset of $T \times X \times Y \times E^\bN$, and we have a natural projection map
$$\pi^T: \Hom^T(\Phi_D,\Phi_E; \iota) \to T \quad\text{given by} \quad (t,\fu) \mapsto t.$$
We also define
\begin{equation*}[\Te_T]^{(\Phi_D,\Phi_E;\iota)}: \Hom^T(\Phi_D,\Phi_E;\iota) \to \Ob(\sC^\ast(\Phi_D,\Phi_E)^{[1]})\end{equation*}
given by
\begin{equation*}(t,\fu) \mapsto [\Te_T]^{(\Phi_D,\Phi_E;\iota)}_{(t, \fu)}  \coloneqq \Te_\fu^{(\Phi_D,\Phi_E; \iota(t))} \quad\FORAL t \in T, \ \fu \in \Hom(\Phi_D,\Phi_E; \iota(t)).\end{equation*}
If it is clear from context, we may just write $[\Theta_T]_{(t,\mathfrak{u})}$ or just $\Theta_{(t,\mathfrak{u})}$.

The proof of the following proposition is long and technical. We defer it to the appendix.

\begin{proposition}\label{Proposition Change of Basis}
    Let $\Phi_D$ be an $X$-indexing of $\I(D)$ and $\Phi_E$ a $Y$-indexing of $\I(E)$. Let $T$ be a standard Borel space and suppose there are Borel maps $\iota,\iota'\colon T \to D^\bN_{\mathrm{dense}}$. Then there exists a bijective Borel map
    $$\rho \colon \Hom^T(\Phi_D,\Phi_E;\iota) \to \Hom^T(\Phi_D,\Phi_E;\iota')$$
    such that 
    \begin{enumerate}[label=(\arabic*)]
        \item $[\Te_T]^{(\Phi_D,\Phi_E;\iota')} \circ \rho = [\Te_T]^{(\Phi_D,\Phi_E;\iota)}$, and
        \item for any $(t,(\xi,\eta,\Bu)) \in \Hom^T(\Phi_D,\Phi_E;\iota)$, there exists $\Bv \in E^\bN$ such that
        $$\rho(t,(\xi,\eta,\Bu)) = (t,(\xi,\eta,\Bv)),$$
        i.e. $\rho$ fixes the first 3 coordinates.
    \end{enumerate}
    $\rho^{-1}$ also satisfies the analogous properties.
\end{proposition}

\begin{remark}[$\Hom$ vs $\Hom^T$]\label{Remark Hom vs HomT}
    Note that we can always take $T = D_{\mathrm{dense}}^\bN$, the Borel space of dense sequences in $D$, and let $\iota: D^\bN_{\mathrm{dense}} \to D^\bN_{\mathrm{dense}}$ be the identity map. 
Then $\Hom^{D_{\mathrm{dense}}^\bN}(\Phi_D,\Phi_E;\iota)$ and $[\Te_{D_{\mathrm{dense}}^\bN}]^{(\Phi_D,\Phi_E;\iota)}$ along with the other relevant data serves as a sort of ``total parametrization'' of morphisms that removes the dependence on $\Bd$. While conceptually appealing, Proposition \ref{Proposition Change of Basis} shows that no extra information is gained at the level of the parametrized homomorphisms. Indeed, if $\Bd_0 \in D^\bN$ is any fixed, dense sequence, then we can identify $\Bd_0$ with the constant map
$\overline{\mathbf{d}}_0: D_{\mathrm{dense}}^\bN \to D_{\mathrm{dense}}^\bN$ sending $\Bd \mapsto \Bd_0$.
Then Proposition \ref{Proposition Change of Basis} gives a Borel bijection
$$\rho: \Hom^{D_{\mathrm{dense}}^\bN}(\Phi_D, \Phi_E;\iota) \to \Hom^{D^\bN_{\mathrm{dense}}}(\Phi_D,\Phi_E;\overline{\mathbf{d}}_0)$$
which fixes the first 3 coordinates (so an element representing a $\ast$-homomorphism with domain $D/\Phi_D(\xi)$ and codomain $E/\Phi_E(\eta)$ gets sent to an element also with domain $D/\Phi_D(\xi)$ and codomain $E/\Phi_E(\eta)$), and such that $[\Te_{D^\bN_{\mathrm{dense}}}]^{(\Phi_D,\Phi_E;\overline{\mathbf{d}}_0)}_{\rho(\Bd,\fu)}=[\Te_{D^\bN_{\mathrm{dense}}}]^{(\Phi_D,\Phi_E;\iota)}_{(\Bd,\fu)}$ (ie, they represent the same $\ast$-homomorphism) for all $(\Bd,\fu) \in \Hom^{D^\bN_{\mathrm{dense}}}(\Phi_D,\Phi_E;\iota)$. This will be expanded upon more in Theorem \ref{thm equivalent parametrization morphisms main} where we show that for any Borel map $\iota:T \to D^\mathbb{N}_{\mathrm{dense}}$ and any dense sequence $\mathbf{d} \in D^\mathbb{N}_{\mathrm{dense}}$, $\operatorname{Hom}^T(\Phi_D,\Phi_D; \iota)$ and $\operatorname{Hom}(\Phi_D,\Phi_D;\mathbf{d})$ induce equivalent parametrizations. Therefore, while the following sections only make use of $\operatorname{Hom}(\Phi_D,\Phi_D;\mathbf{d})$, one could equivalently formulate all future results in terms of $\operatorname{Hom}^T(\Phi_D,\Phi_D;\iota$ as well. In particular, one could use $\Hom^{D_{\mathrm{dense}}^\bN}(\Phi_D,\Phi_E;\iota)$ to completely remove dependence on $\mathbf{d}$ in all future results. The only reason we do not do this is to simplify notation - elements of $\operatorname{Hom}^T$ have four coordinates while elements of $\operatorname{Hom}$ only have three. One more reason why we introduced $\operatorname{Hom}^T$ is it serves as an important technical tool, even when proving results only about $\operatorname{Hom}$. Indeed, Proposition \ref{Proposition Change of Basis} will crucially be used to construct the associative product in Proposition \ref{proposition composition} which parametrizes composition of $\ast$-homomorphisms.
\end{remark}

\begin{corollary}\label{Corollary Change of Basis}
    Let $\Phi_D$ be an $X$-indexing of ideals and let $\Phi_E$ be a $Y$-indexing of ideals. Let $\Bd ,\Bd' \in D^\bN$ be dense sequences. Then there exists a bijective Borel map
    $$R^{\Bd \to \Bd'}: \Hom(\Phi_D,\Phi_E;\Bd) \to \Hom(\Phi_D,\Phi_E;\Bd')$$
    such that
    \begin{enumerate}[label=(\arabic*)]
        \item For any $(\xi,\eta,\Bu) \in \Hom(\Phi_D,\Phi_E; \Bd)$, there exists some $\Bv \in E^\bN$ such that
        $$R^{\Bd \to \Bd'}(\xi,\eta,\Bu) = (\xi,\eta,\Bv),$$
        i.e. $R^{\Bd \to \Bd'}$ fixes the first 2 coordinates,
        \item $(R^{\Bd \to \Bd'})^{-1} = R^{\Bd' \to \Bd}$, and
        \item $\Te^{(\Phi_D,\Phi_E;\Bd')} \circ R^{\Bd \to \Bd'} = \Te^{(\Phi_D,\Phi_E;\Bd)}$
    \end{enumerate}
\end{corollary}
\begin{proof}
Let $T=\{\ast\}$ be the one-point standard Borel space. Identify $\Bd$ with the function 
\begin{equation*}
    \{\ast\} \to D^\bN_{\mathrm{dense}} \quad\text{given by}\quad \ast \mapsto \Bd,
\end{equation*}
and similarly for $\Bd'$. Since
     $\Hom^T(\Phi_D,\Phi_E;\Bd) = \{\ast\} \times \Hom(\Phi_D,\Phi_E;\Bd)$,
we can identify the space $
    \Hom^T(\Phi_D,\Phi_E;\Bd)$ with $\Hom(\Phi_D,\Phi_E;\Bd)$
and we can also identify
    $\Hom^T(\Phi_D,\Phi_E;\Bd')$ with $ \Hom(\Phi_D,\Phi_E;\Bd')$.
Then, under these identifications, taking $\rho$ to be the map from Proposition \ref{Proposition Change of Basis}, it is straightforward to check that $
    R^{\Bd \to \Bd'} \coloneqq \rho$ and $ R^{\Bd' \to \Bd} \coloneqq \rho^{-1}$
have the desired properties.
\end{proof}

Next, given an $X$-indexing $\Phi_D$ of $\I(D)$, a $Y$-indexing $\Phi_E$ of $\I(E)$, a $Z$-indexing $\Phi_F$ of $\I(F)$, and dense sequences $\Bd \in D^\bN, \Be \in E^\bN$, define the standard Borel space 
    $$\operatorname{CompPair}(\Phi_D,\Phi_E,\Phi_F;\Bd,\Be) \coloneqq \{((\xi,\eta,\Bu),(\eta,\zeta,\Bv)) \in \Hom(\Phi_D,\Phi_E;\Bd) \times \Hom(\Phi_E, \Phi_F;\Be)\}.$$
    If the context is clear, we shall just write $\operatorname{CompPair}$. Before constructing our composition map, we first need a technical definition and lemma.

\begin{definition}
Let $\Phi_D$ be an $X$-indexing of ${\mathcal{I}}(D)$ and $\Phi_E$ a $Y$-indexing of ${\mathcal{I}}(E)$. Let $s_E: {\mathcal{F}}(E) \setminus {\emptyset} \to E$ be a Borel selector and let $\mathbf{d}\in D^\bN$ be a dense sequence. An element ${\mathfrak{u}} = ({\ensuremath{\xi}},{\ensuremath{\eta}}, {\mathbf{u}}) \in \operatorname{Hom}(\Phi_D,\Phi_E; \mathbf {d})$ is {\it normalized with respect to $s_E$} (or just normalized if $s_E$ is clear) if 
\[
u_n = s_E(u_n + \Phi_E({\ensuremath{\eta}})) \quad \text{ for all } n \ge 0.
\]
We also define the Borel function
\[
N_{(\Phi_D,\Phi_E; {\mathbf{d}})}^{s_E}: \operatorname{Hom}(\Phi_D,\Phi_E; \mathbf {d}) \to \operatorname{Hom}(\Phi_D,\Phi_E; \mathbf {d})
\]
\[(\xi,\eta,{\mathbf{u}}) \mapsto \bigl(\xi,\eta, (s_E(u_n + \Phi_E(\eta)))_{n\ge0}\bigr).
\]
\end{definition}
Note that $s_E(u_n + \Phi_E(\eta)) + \Phi_E(\eta) = u_n + \Phi_E(\eta)$, hence the codomain of $N_{(\Phi_D,\Phi_E; {\mathbf{d}})}^{s_E}$ really is $\operatorname{Hom}(\Phi_D,\Phi_E; \mathbf {d})$, and furthermore
\[
\Te_{{\mathfrak{u}}}^{(\Phi_D,\Phi_E; {\mathbf{d}})} = {\ensuremath{\Theta}}_{N_{(\Phi_D,\Phi_E; {\mathbf{d}})}^{s_E}({\mathfrak{u}})}^{(\Phi_D,\Phi_E; {\mathbf{d}})} \quad \text{ for all } {\mathfrak{u}} \in \operatorname{Hom}(\Phi_D,\Phi_E; {\mathbf{d}}).
\]
Additionally, $N_{(\Phi_D,\Phi_E; {\mathbf{d}})}^{s_E}({\mathfrak{u}})$ is always normalized, and ${\mathfrak{u}}$ is normalized if and only if ${\mathfrak{u}} = N^{s_E}_{(\Phi_D,\Phi_E; {\mathbf{d}})}({\mathfrak{u}})$.

\begin{lemma}\label{lemma normalization}
Let $\Phi_D$ be an $X$-indexing of ${\mathcal{I}}(D)$ and $\Phi_E$ a $Y$-indexing of ${\mathcal{I}}(E)$. Let $s_E: {\mathcal{F}}(E) \setminus {\emptyset} \to E$ be a Borel selector and let ${\mathbf{d}}\in D^\bN$ be a dense sequence. Let ${\mathfrak{u}}, {\mathfrak{v}} \in \operatorname{Hom}(\Phi_D,\Phi_E; {\mathbf{d}})$ be normalized with the same domain and codomain parameters. Then 
\[
{\ensuremath{\Theta}}^{(\Phi_D,\Phi_E;{\mathbf{d}})}_{\mathfrak{u}} = {\ensuremath{\Theta}}^{(\Phi_D,\Phi_E;{\mathbf{d}})}_{\mathfrak{v}} \iff {\mathfrak{u}} = {\mathfrak{v}}
\]

\end{lemma}
\begin{proof}
If ${\mathfrak{u}}$ and ${\mathfrak{v}}$ are normalized and ${\ensuremath{\Theta}}^{(\Phi_D,\Phi_E;{\mathbf{d}})}_{\mathfrak{u}} = {\ensuremath{\Theta}}^{(\Phi_D,\Phi_E;{\mathbf{d}})}_{\mathfrak{v}}$, then we have
\[
u_n + \Phi_E(\eta) = {\ensuremath{\Theta}}^{(\Phi_D,\Phi_E;{\mathbf{d}})}_{\mathfrak{u}} (d_n + \Phi_D(\xi)) = {\ensuremath{\Theta}}^{(\Phi_D,\Phi_E;{\mathbf{d}})}_{\mathfrak{v}}(d_n + \Phi_D(\xi)) = v_n + \Phi_E(\eta). 
\]
Thus we have 
\[
u_n = s_E(u_n + \Phi_E(\eta)) = s_E(v_n + \Phi_E(\eta)) = v_n.
\]
\end{proof}

    In the next proposition, we use Proposition \ref{Proposition Change of Basis} to change the distinguished dense sequence in the intermediate algebra $E$. This allows the image of the first morphism to be inserted into the dense sequence used to code the second morphism. 
    
\begin{proposition}\label{proposition composition}
    Let $\Phi_D$ be an $X$-indexing of $\I(D)$, let $\Phi_E$ be a $Y$-indexing of $\I(E)$, and let $\Phi_F$ be a $Z$-indexing of $\I(F)$. Let $\Bd ,\Bd'\in D^\bN$ and $\Be \in E^\bN$ be dense sequences. Let $s_F: {\mathcal{F}}(F) \setminus {\emptyset} \to F$ be a Borel selector.
    Then there exists a Borel map
    $$\circ_{{\mathbf{d}},{\mathbf{e}}}^{{\mathbf{d}}'}: \operatorname{CompPair}(\Phi_D,\Phi_E,\Phi_F;\Bd,\Be) \to \Hom(\Phi_D,\Phi_F;\Bd'),$$
    written $\circ(\fu,\fv) = \fv \circ \fu$, such that:
    \begin{enumerate}[label=(\arabic*)]
        \item For all $((\xi,\eta,\Bu),(\eta,\zeta,\Bv)) \in \operatorname{CompPair}$, we have 
        $$(\eta,\zeta,\Bv) \circ_{{\mathbf{d}},{\mathbf{e}}}^{{\mathbf{d}}'} (\xi,\eta,\Bu) \in \Hom(\Phi_D,\Phi_F;\Bd')[\xi,\zeta].$$
        \item For all $(\fu,\fv) \in \operatorname{CompPair}$, we have
        $$\Te^{(\Phi_D,\Phi_F;\Bd')}_{\fv \circ_{{\mathbf{d}},{\mathbf{e}}}^{{\mathbf{d}}'} \fu} = \Te_\fv^{(\Phi_E,\Phi_F;\Be)} \circ \Te_\fu^{(\Phi_D,\Phi_E;\Bd)}.$$
        \item ${\mathfrak{v}} \circ_{{\mathbf{d}},{\mathbf{e}}}^{{\mathbf{d}}'} {\mathfrak{u}}$ is normalized with respect to $s_F$.
        \item It is associative in the following sense: Let $\Phi_G$ be a $W$-indexing of $\I(G)$, let $\Bd'' \in D^\bN, \Be' \in E^\bN$ and $\Bf \in F^\bN$ be dense sequences. Then for any $\xi \in X, \eta \in Y, \zeta \in Z, \omega \in W$ and for any $
        {\mathfrak{u}} \in \operatorname{Hom}(\Phi_D,\Phi_E;\Bd)[\xi,\eta], {\mathfrak{v}} \in \Hom(\Phi_E,\Phi_F;\Be)[\eta,\zeta]$ and $ {\mathfrak{w}} \in \Hom(\Phi_F,\Phi_G;\Bf)[\zeta,\omega]$ we have 
        \[
        ({\mathfrak{w}} \circ_{{\mathbf{e}},{\mathbf{f}}}^{{\mathbf{e}}'} {\mathfrak{v}}) \circ_{{\mathbf{d}},{\mathbf{e}}'}^{{\mathbf{d}}''} {\mathfrak{u}} = {\mathfrak{w}} \circ_{{\mathbf{d}}',{\mathbf{f}}}^{{\mathbf{d}}''} ({\mathfrak{v}} \circ _{{\mathbf{d}},{\mathbf{e}}}^{{\mathbf{d}}'}{\mathfrak{u}}).
        \]
        In particular, when all indexings equal $\Phi_D$ and all dense sequences equal ${\mathbf{d}}$, this gives an associative product on $\Hom(\Phi_D,\Phi_D;\Bd)$.
    \end{enumerate}
\end{proposition}
\begin{proof}
    Let $T = \Hom(\Phi_D,\Phi_E;\Bd)$. Using Castaing's selection Theorem \ref{Thm Castaing's Selection Theorem}, fix once and for all, for each separable C*-algebra $A$, a Borel selector $s_A: \mathcal{F}(A) \setminus \{{\emptyset} \} \to A$.
    Given $\fu=(\xi,\eta,\Bu)\in T$, define 
$\widehat{\Be}(\fu)=(\widehat e_n(\fu))_{n\ge 0}\in E^\bN$
    by
    \begin{equation*}
        \widehat e_{2n}(\fu)=u_n\qand\widehat e_{2n+1}(\fu)=e_n \quad \text{ for all } n \ge0.
    \end{equation*}
    Clearly $\widehat{\Be}:T\to E^\bN_{\mathrm{dense}}$ is Borel, and $\widehat{\Be}(\fu)$ is dense for every $\fu\in T$ since its odd coordinates are the fixed dense sequence $\Be$. Let $
        \overline{\Be}:T\to E^\bN_{\mathrm{dense}}$
    be the constant map $\fu\mapsto \Be$.
    By Proposition \ref{Proposition Change of Basis}, applied to the indexings $\Phi_E,\Phi_F$ and the two Borel dense-sequence maps $\overline{\Be},\widehat{\Be}:T\to E^\bN_{\mathrm{dense}}$, there exists a bijective Borel map
    \begin{equation*}
        \rho:\Hom^T(\Phi_E,\Phi_F;\overline{\Be})\to \Hom^T(\Phi_E,\Phi_F;\widehat{\Be})
    \end{equation*}
    such that $\rho$ fixes the $T$-, $Y$-, and $Z$-coordinates, and
    \begin{equation*}
        [\Te_T]^{(\Phi_E,\Phi_F;\widehat{\Be})}\circ \rho=[\Te_T]^{(\Phi_E,\Phi_F;\overline{\Be})}.
    \end{equation*}
    Since $\overline{\Be}$ is constant, we identify
    \begin{equation*}
        \Hom^T(\Phi_E,\Phi_F;\overline{\Be})= T\times \Hom(\Phi_E,\Phi_F;\Be) = \Hom(\Phi_D,\Phi_E;\Bd) \times \Hom(\Phi_E,\Phi_F;\Be).
    \end{equation*}
    Hence
    \begin{equation*}
        \operatorname{CompPair}(\Phi_D,\Phi_E,\Phi_F;\Bd,\Be)\subseteq\Hom^T(\Phi_E,\Phi_F;\overline{\Be}),
    \end{equation*}
    and we may restrict $\rho$ to $\operatorname{CompPair}(\Phi_D,\Phi_E,\Phi_F;\Bd,\Be)$.
    Now let
    \begin{equation*}
        (\fu,\fv)=((\xi,\eta,\Bu),(\eta,\zeta,\Bv))\in\operatorname{CompPair}(\Phi_D,\Phi_E,\Phi_F;\Bd,\Be).
    \end{equation*}
    Since $\rho$ fixes the $T$-, $Y$-, and $Z$-coordinates, there exists a sequence
    \begin{equation*}
        \Bw(\fu,\fv)=(w_n(\fu,\fv))_{n\ge 0}\in F^\bN
    \end{equation*}
    such that
    \begin{equation*}
        \rho(\fu,\fv)=(\fu,(\eta,\zeta,\Bw(\fu,\fv))).
    \end{equation*}
    By the defining property of $\rho$, we have
    \begin{equation*}
        \Te_\fv^{(\Phi_E,\Phi_F;\Be)} = [\Te_T]_{(\fu,\fv)}^{(\Phi_E,\Phi_F;\cl \Be)} = [\Te_T]_{\rho(\fu,\fv)}^{(\Phi_E,\Phi_F;\wh \Be)} = \Te_{(\eta,\zeta,\Bw(\fu,\fv))}^{(\Phi_E,\Phi_F;\wh \Be(\fu))}.
    \end{equation*}
    Define $
        \widetilde w_n(\fu,\fv)\coloneqq w_{2n}(\fu,\fv), n \ge 0$, and $
        \fv\circ_0\fu:=(\xi,\zeta,\widetilde{\Bw}(\fu,\fv))$.
    Since $\rho$ is Borel and coordinate projections are Borel, the map $
        (\fu,\fv)\mapsto \widetilde{\Bw}(\fu,\fv)$
    is Borel. Hence $
        (\fu,\fv)\mapsto \fv\circ_0\fu$
    is Borel as well. Next, we claim that
    \begin{equation*}
        \fv\circ_0\fu\in \Hom(\Phi_D,\Phi_F;\Bd) \qand 
        \Te_{\fv\circ_0\fu}^{(\Phi_D,\Phi_F;\Bd)}=\Te_\fv^{(\Phi_E,\Phi_F;\Be)}\circ\Te_\fu^{(\Phi_D,\Phi_E;\Bd)}.
    \end{equation*}
    Indeed, for every $n\ge 0$, we have
    \begin{align*}
        \widetilde w_n(\fu,\fv)+\Phi_F(\zeta)
        &=w_{2n}(\fu,\fv)+\Phi_F(\zeta) \\
        &=\Te_{(\eta,\zeta,\Bw(\fu,\fv))}^{(\Phi_E,\Phi_F;\widehat{\Be}(\fu))} \bigl(\widehat e_{2n}(\fu)+\Phi_E(\eta)\bigr) \\
        &=\Te_\fv^{(\Phi_E,\Phi_F;\Be)} \bigl(\widehat e_{2n}(\fu)+\Phi_E(\eta)\bigr) \\
        &=\Te_\fv^{(\Phi_E,\Phi_F;\Be)}\bigl(u_n+\Phi_E(\eta)\bigr) \\
        &=\Te_\fv^{(\Phi_E,\Phi_F;\Be)}\left(\Te_\fu^{(\Phi_D,\Phi_E;\Bd)}(d_n+\Phi_D(\xi))\right).
    \end{align*}
    In particular, for every $p \in \P$, one has 
    \begin{align*}
        \|p(\widetilde{\Bw}(\fu,\fv))+\Phi_F(\zeta)\|_{F/\Phi_F(\zeta)}&=\left\|\Te_\fv^{(\Phi_E,\Phi_F;\Be)}\left(\Te_\fu^{(\Phi_D,\Phi_E;\Bd)}(p(\Bd)+\Phi_D(\xi))\right)\right\|_{F/\Phi_F(\zeta)} \\
        &\le\|p(\Bd)+\Phi_D(\xi)\|_{D/\Phi_D(\xi)}.
    \end{align*}
    Hence $
        \fv\circ_0\fu\in \Hom(\Phi_D,\Phi_F;\Bd)$ and $
        \Te_{\fv \circ_0 \fu}^{(\Phi_D,\Phi_F;\Bd)}=\Te_\fv^{(\Phi_E,\Phi_F;\Be)} \circ \Te_\fu^{(\Phi_D,\Phi_E;\Bd)}$.
    Let
    \begin{equation*}
        R^{\Bd\to\Bd'}:\Hom(\Phi_D,\Phi_F;\Bd)\to \Hom(\Phi_D,\Phi_F;\Bd')
    \end{equation*}
    be the change-of-basis map from Corollary \ref{Corollary Change of Basis}, applied to the pair of indexings $(\Phi_D,\Phi_F)$. Define
    \[
        \fv\circ_{{\mathbf{d}},{\mathbf{e}}}^{{\mathbf{d}}'}\fu:=N_{(\Phi_D,\Phi_F; {\mathbf{d}}')}^{s_F}\bigl(R^{\Bd\to\Bd'}(\fv\circ_0\fu)\bigr).
    \]
    Since all of $R^{\Bd\to\Bd'},N_{(\Phi_D,\Phi_F; {\mathbf{d}}')}^{s_F}$ and $(\fu,\fv)\mapsto \fv\circ_0\fu$ are Borel, the map $(\fu,\fv)\mapsto \fv\circ_{{\mathbf{d}},{\mathbf{e}}}^{{\mathbf{d}}'}\fu$
    is Borel. Since $R^{\Bd\to\Bd'}$ fixes the first two coordinates, we have
    $
        \fv\circ_{{\mathbf{d}},{\mathbf{e}}}^{{\mathbf{d}}'}\fu\in \Hom(\Phi_D,\Phi_F;\Bd')
    $.
    By the defining property of $R^{\Bd \to \Bd'}$,
    \begin{align*}
        \Te_{\fv\circ_{{\mathbf{d}},{\mathbf{e}}}^{{\mathbf{d}}'}\fu}^{(\Phi_D,\Phi_F;\Bd')}
        &= \Te_{N_{(\Phi_D,\Phi_F; {\mathbf{d}}')}^{s_F}\bigl(R^{{\mathbf{d}} \to {\mathbf{d}}'}({\mathfrak{v}}\circ_0 {\mathfrak{u}})   \bigr)}^{(\Phi_D,\Phi_F;{\mathbf{d}}')} \\
        &=\Te_{R^{\Bd\to\Bd'}(\fv\circ_0\fu)}^{(\Phi_D,\Phi_F;\Bd')} \\
        &=\Te_{\fv\circ_0\fu}^{(\Phi_D,\Phi_F;\Bd)} \\
        &=\Te_\fv^{(\Phi_E,\Phi_F;\Be)}\circ\Te_\fu^{(\Phi_D,\Phi_E;\Bd)}.
    \end{align*}
    Moreover $\fv\circ_{{\mathbf{d}},{\mathbf{e}}}^{{\mathbf{d}}'}\fu$ is normalized since the normalization map $N_{(\Phi_D,\Phi_F;{\mathbf{d}}')}^{s_F}$ is idempotent.

    Lastly, let $
        {\mathfrak{u}} \in \operatorname{Hom}(\Phi_D,\Phi_E;\Bd)[\xi,\eta], {\mathfrak{v}} \in \Hom(\Phi_E,\Phi_F;\Be)[\eta,\zeta]$ and $ {\mathfrak{w}} \in \Hom(\Phi_F,\Phi_G;\Bf)[\zeta,\omega]$. Then we have
        \begin{align*}
            \Te_{({\mathfrak{w}} \circ_{{\mathbf{e}},{\mathbf{f}}}^{{\mathbf{e}}'} {\mathfrak{v}}) \circ_{{\mathbf{d}},{\mathbf{e}}'}^{{\mathbf{d}}''} {\mathfrak{u}}}^{(\Phi_D,\Phi_G; {\mathbf{d}}'')} &= \Te_{{\mathfrak{w}} \circ_{{\mathbf{e}},{\mathbf{f}}}^{{\mathbf{e}}'} {\mathfrak{v}}}^{(\Phi_E,\Phi_G; {\mathbf{e}}')} \circ \Te_{{\mathfrak{u}}}^{(\Phi_D,\Phi_E; {\mathbf{d}})} \\
            &= \bigl(\Te_{\mathfrak{w}}^{(\Phi_F,\Phi_G; {\mathbf{f}})} \circ \Te_{\mathfrak{v}}^{(\Phi_E,\Phi_F; {\mathbf{e}})}\bigr) \circ \Te_{{\mathfrak{u}}}^{(\Phi_D,\Phi_E; {\mathbf{d}})} \\
            &= \Te_{\mathfrak{w}}^{(\Phi_F,\Phi_G; {\mathbf{f}})} \circ \bigl(\Te_{\mathfrak{v}}^{(\Phi_E,\Phi_F; {\mathbf{e}})} \circ \Te_{{\mathfrak{u}}}^{(\Phi_D,\Phi_E; {\mathbf{d}})} \bigr) \\
            &= \Te_{\mathfrak{w}}^{(\Phi_F,\Phi_G; {\mathbf{f}})} \circ \Te_{{\mathfrak{v}} \circ_{{\mathbf{d}},{\mathbf{e}}}^{{\mathbf{d}}'} {\mathfrak{u}}}^{(\Phi_D,\Phi_F; {\mathbf{d}}')} \\
            &= \Te_{{\mathfrak{w}} \circ_{{\mathbf{d}}',{\mathbf{f}}}^{{\mathbf{d}}''} ({\mathfrak{v}} \circ _{{\mathbf{d}},{\mathbf{e}}}^{{\mathbf{d}}'}{\mathfrak{u}})}^{(\Phi_D,\Phi_G; {\mathbf{d}}'')}. 
        \end{align*} 
        It then follows from Lemma \ref{lemma normalization} that 
          \[
        ({\mathfrak{w}} \circ_{{\mathbf{e}},{\mathbf{f}}}^{{\mathbf{e}}'} {\mathfrak{v}}) \circ_{{\mathbf{d}},{\mathbf{e}}'}^{{\mathbf{d}}''} {\mathfrak{u}} = {\mathfrak{w}} \circ_{{\mathbf{d}}',{\mathbf{f}}}^{{\mathbf{d}}''} ({\mathfrak{v}} \circ _{{\mathbf{d}},{\mathbf{e}}}^{{\mathbf{d}}'}{\mathfrak{u}}).
        \]
        This completes the proof.
\end{proof}

As a corollary, if $T$ is a non-empty standard Borel space, we also obtain an associative product on $\operatorname{Hom}^T$. Suppose $\Phi_D$ is an $X$-indexing of $\mathcal{I}(D)$ and $\iota: T \to D^{\mathbb{N}}_{\mathrm{dense}}$ is Borel. Define
\[
\operatorname{CompPair}_T(\Phi_D;\iota) \coloneqq \bigl\{\bigl((t,(\xi,\eta,\mathbf{u})),(s,(\eta,\zeta,\mathbf{v}))\bigr) \in \operatorname{Hom}^T(\Phi_D,\Phi_D;\iota) \times \operatorname{Hom}^T(\Phi_D,\Phi_D;\iota)\bigr\}
\]
which is Borel.

\begin{corollary}\label{Corollary Associative Product T}
Let $T$ be a non-empty standard Borel space, let $\Phi_D$ be an $X$-indexing of $\mathcal{I}(D)$, and let $\iota:T \to D^{\mathbb{N}}_{\mathrm{dense}}$ be Borel. Then there exists an associative Borel map 
\[
\circ_T: \operatorname{CompPair}_T(\Phi_D; \iota) \longrightarrow  \operatorname{Hom}^T(\Phi_D,\Phi_D;\iota)
\]
such that $[\Theta_T]_{\underline{v}} \circ [\Theta_T]_{\underline{u}} = [\Theta_T]_{\underline{v} \circ_T \underline{u}}$ for all $(\underline{u},\underline{v}) \in \operatorname{CompPair}_T(\Phi_D; \iota)$. 
\end{corollary}
 
\begin{proof}
Fix a dense sequence $\mathbf{d} \in D^{\mathbb{N}}_{\mathrm{dense}}$ and let $\overline{d}: T \to D^{\mathbb{N}}_{\mathrm{dense}}$ be the constant function $t \mapsto \mathbf{d}$. By Proposition \ref{Proposition Change of Basis}, pick a Borel bijection $\rho : \operatorname{Hom}^T(\Phi_D,\Phi_D;\iota) \to \operatorname{Hom}^T(\Phi_D,\Phi_D;\overline{d})$ which has Borel inverse, preserves the first three coordinates, and preserves the induced $\ast$-homomorphisms. If $\rho(\underline{u}) = (t_{\underline{u}},\underline{\widehat{u}})$, then $\Theta_{\underline{\widehat{u}}} = [\Theta_T]_{\underline{u}}$. Next, define
\[
\underline{v} \circ_T \underline{u} \coloneqq \rho^{-1}(t_{\underline{u}},\underline{\widehat{v}} \star \underline{\widehat{u}})
\]
where $\star = \circ_{\mathbf{d},\mathbf{d}}^\mathbf{d}$ is the associative product defined in Proposition \ref{proposition composition}. $\circ_T$ is Borel since $\rho$ and $\star$ are Borel. If $\underline{u},\underline{v},\underline{w} \in \operatorname{Hom}^T(\Phi_D,\Phi_D;\iota)$ are composable,  write $\rho(\underline{u}) = (t_{\underline{u}}, \underline{\widehat{u}}), \rho(\underline{v}) = (t_{\underline{v}}, \underline{\widehat{v}}), \rho(\underline{w}) = (t_{\underline{w}}, \underline{\widehat{w}})$. Note that 
\[
(t_{\underline{w} \circ_T \underline{v}}, \underline{\widehat{w}\circ_T \underline{v}}) = \rho(\underline{w} \circ_T \underline{v}) = \rho(\rho^{-1}(t_{\underline{v}}, \underline{\widehat{w}} \star \underline{\widehat{v}})) = (t_{\underline{v}}, \underline{\widehat{w}} \star \underline{\widehat{v}}),
\]
thus $\underline{\widehat{w}} \star \underline{\widehat{v}} = \underline{\widehat{w} \circ_T \underline{v}}$. Then, by associativity of $\star$, we have
\begin{align*}
\rho\bigl((\underline{w} \circ_T \underline{v}) \circ_T \underline{u}\bigr) &= \bigl(t_{\underline{u}}, ((\underline{\widehat{w} \circ_T \underline{v}}) \star \underline{\widehat{u}}) \bigr) \\
&= \bigl(t_{\underline{u}}, ((\underline{\widehat{w}} \star \underline{\widehat{v}}) \star \underline{\widehat{u}}) \bigr) \\
&= \bigl(t_{\underline{u}}, (\underline{\widehat{w}} \star (\underline{\widehat{v}} \star \underline{\widehat{u}})) \bigr) \\
&= \bigl(t_{\underline{u}}, (\underline{\widehat{w}} \star(\underline{\widehat{v} \circ_T \underline{u}})) \bigr) \\
&= \rho\bigl(\underline{w} \circ_T (\underline{v} \circ_T \underline{u}) \bigr)
\end{align*}
Since $\rho$ is a bijection, we conclude that $(\underline{w} \circ_T \underline{v}) \circ_T \underline{u} = \underline{w} \circ_T (\underline{v} \circ_T \underline{u})$. Since $\rho$ preserves the induced $\ast$-homomorphism, and using the properties of $\star$, we also have $[\Theta_T]_{\underline{v}} \circ [\Theta_T]_{\underline{u}} = [\Theta_T]_{\underline{v} \circ_T \underline{u}}$.
\end{proof}

To complete the construction of a Borel parametrization of $\Csep$ and related categories, it remains to parametrize identity morphisms. Given an $X$-indexing $\Phi_D$ of $\I(D)$ and a dense sequence $\Bd \in D^\bN$, define
\begin{equation*}
    \id_{(\Phi_D;\Bd)}:X \to \Hom(\Phi_D, \Phi_D;\Bd)\quad\text{given by}\quad \xi \mapsto (\xi,\xi,\Bd).
\end{equation*}
When the context is clear, we will just write $\id$. Clearly $\id_{(\Phi_D;\Bd)}$ is Borel, and for any $\xi \in X$ one has
\begin{equation*}
  \Te_{\id(\xi)}(d_n + \Phi_D(\xi)) = d_n + \Phi_D(\xi)\quad \text{ for all } n \ge 0,
\end{equation*}
hence $\Te_{\id(\xi)} = \id_{D/\Phi_D(\xi)}$. More generally, if $T$ is a non-empty standard Borel space, and $\iota: T \to D^{\mathbb{N}}_{\mathrm{dense}}$ is Borel, fix $t_0 \in T$ and define
\begin{equation*}
    \id^T_{(\Phi_D;\iota)}:X \to \Hom^T(\Phi_D, \Phi_D;\iota)\quad\text{given by}\quad \xi \mapsto (t_0,(\xi,\xi,\iota(t_0))).
\end{equation*}
This is also Borel and satisfies $[\Theta_T]_{\mathrm{id}^T_{(\Phi_D;\iota)}(\xi)} = \mathrm{id}_{D/\Phi_D(\xi)}$. Different choices of $t_0$ in the definition of $\id^T_{(\Phi_D;\iota)}$ clearly yield equivalent parametrizations.

Combining this with Proposition \ref{proposition composition} and Corollary \ref{Corollary Associative Product T} shows the following:

\begin{theorem}
    Let $\Phi_D$ be an $X$-indexing of $\I(D)$ and let $\Bd \in D^\bN$ be dense. Then 
    \begin{equation*}
        \mathtt{Param}(\Phi_D;\Bd) \coloneqq (X, \Hom(\Phi_D,\Phi_D;\Bd), C^\ast_{\Phi_D}, \Te^{(\Phi_D,\Phi_D;\Bd)}, \circ, \id_{(\Phi_D;\Bd)})
    \end{equation*}
    is a Borel parametrization of $\sC^\ast(\Phi_D)$. More generally, if $T$ is a non-empty standard Borel space, and $\iota: T \to D^{\mathbb{N}}_{\mathrm{dense}}$ is Borel, then
    \[
    \mathtt{Param}^T(\Phi_D; \iota) \coloneqq (X, \Hom^T(\Phi_D,\Phi_D;\iota), C^\ast_{\Phi_D}, [\Te_T]^{(\Phi_D,\Phi_D;\iota)}, \circ_T, \id^T_{(\Phi_D;\iota)})
    \]
    is a Borel parametrization of $\sC^\ast(\Phi_D)$. 
\end{theorem}

Next, we show these parametrizations are strongly good.

\begin{lemma}\label{Lemma Epi Mono Iso}
    Let $\Phi_D$ be an $X$-indexing of $\I(D)$ and $\Phi_E$ a $Y$-indexing of $\I(E)$. For any dense $\Bd \in D^\bN$, the following sets are Borel:
    
    \begin{enumerate}[label=(\arabic*)]
        \item $\operatorname{Epi}(\Phi_D,\Phi_E;\Bd) \coloneqq \{\fu \in \Hom(\Phi_D,\Phi_E;\Bd): \Te_{\fu}\text{ is surjective}\}$,
        \item $\operatorname{Mono}(\Phi_D,\Phi_E;\Bd) \coloneqq \{\fu \in \Hom(\Phi_D,\Phi_E;\Bd): \Te_{\fu}\text{ is injective}\}$, 
        \item $\operatorname{Iso}(\Phi_D,\Phi_E;\Bd) \coloneqq \{\fu \in \Hom(\Phi_D,\Phi_E;\Bd): \Te_{\fu}\text{ is bijective}\}$.
    \end{enumerate}
\end{lemma}
\begin{proof}
    (1) Let $\fu=(\xi,\eta,\Bu)\in\Hom(\Phi_D,\Phi_E;\Bd)$. Since the image of a $\ast$-homomorphism is closed, $\Te_\fu$ is surjective if and only if $(u_n + \Phi_E(\eta))_{n \ge 0}$ is dense in $E/\Phi_E(\eta)$. Fix a dense sequence $\Be \in E^\bN$. Then
    \begin{equation*}\operatorname{Epi}(\Phi_D,\Phi_E;\Bd)=\{(\xi,\eta,\Bu) \in \Hom(\Phi_D,\Phi_E;\Bd):\forall k \ge 0, \forall m \ge 1, \exists n \ge 0, \|e_k - u_n + \Phi_E(\eta)\| < 2^{-m}\}\end{equation*}
    which is Borel by an application of Lemma \ref{lemma distance Borel}.

    (2) A $\ast$-homomorphism is injective if and only if it is isometric when restricted to some (equivalently any) dense subset.
    Thus 
    \begin{equation*} \operatorname{Mono}(\Phi_D,\Phi_E;\Bd)=\{(\xi,\eta,\Bu) \in \Hom(\Phi_D,\Phi_E;\Bd): \forall n \ge 0, \|u_n + \Phi_E(\eta)\| = \|d_n+ \Phi_D(\xi)\|\}\end{equation*}
    which is clearly Borel after a straightforward application of Lemma \ref{lemma distance Borel}.

    (3) Lastly, $\operatorname{Iso}(\Phi_D,\Phi_E;\Bd) $ is Borel because
    \begin{equation*}\operatorname{Iso}(\Phi_D,\Phi_E;\Bd)  = \operatorname{Mono}(\Phi_D,\Phi_E;\Bd) \cap\operatorname{Epi}(\Phi_D,\Phi_E;\Bd). \end{equation*}
\end{proof}

\begin{corollary}\label{Corollary Good Parametrization Category}
     Let $\Phi_D$ be an $X$-indexing of $\I(D)$, let $T$ be a non-empty standard Borel space and let $\iota:T \to D^\mathbb{N}_\mathrm{dense}$ be Borel. Then $\mathtt{Param}^T(\Phi_D;\iota)$ is a strongly good parametrization of $\mathsf{C}^\ast(\Phi_D)$.
\end{corollary}
\begin{proof}
     Fix $\mathbf{d} \in D^\mathbb{N}_\mathrm{dense}$, let $\overline{\mathbf{d}}: T \to D^\mathbb{N}_\mathrm{dense}$ be the constant map, and identify $\operatorname{Hom}^T(\Phi_D,\Phi_D;\overline{\mathbf{d}})$ with $T \times \operatorname{Hom}(\Phi_D,\Phi_D;\mathbf{d})$. Let $\rho: \operatorname{Hom}^T(\Phi_D,\Phi_D;\iota) \to T \times \operatorname{Hom}(\Phi_D,\Phi_D;\mathbf{d})$ be the Borel bijection coming from Proposition \ref{Proposition Change of Basis}. Let $\mathrm{Iso}_{\operatorname{Hom}^T}(\Phi_D;\iota)$ denote the set of all elements of $\operatorname{Hom}^T(\Phi_D,\Phi_D;\iota)$ which induce $\ast$-isomorphisms.
     Because $\rho$ preserves induced $\ast$-homomorphisms, we have $
     \mathrm{Iso}_{\operatorname{Hom}^T}(\Phi_D;\iota) = \rho^{-1}(T \times \mathrm{Iso}(\Phi_D,\Phi_D;\mathbf{d}))$,
     which is Borel by Lemma \ref{Lemma Epi Mono Iso}.
\end{proof}

Lastly, we show the equivalence of the parametrizations constructed here with a modification of the parametrization constructed in \cite[Section 2.6]{gardella-2016-conjugacy-cocycle-conjugacy-automorphisms}, which uses (a slight modification of) the space $\Xi$, introduced in Section \ref{Section Parametrizations of C*-Algebras: Objects}, as the object parametrization space.

\vspace{0.4cm}

\noindent\refstepcounter{theorem}
\textbf{\thetheorem \ The parametrization $\mathtt{Param}(\Xi_0)$}\enspace As before, let $\mathcal{V}$ be the $\mathbb{Q}[i]$-$\ast$-algebra consisting of non-commutative $\mathbb{Q}[i]$-$\ast$ polynomials in countably many variables with zero constant term. Let $\mathcal{P} = (p_n)_{n \ge 0}$ be an enumeration of $\mathcal{V}$. Let $\Xi_0$ be the subset of $\mathbb{R}^\mathcal{V}$ consisting of those functions $\delta: \mathcal{V} \to \mathbb{R}$ such that there exists a C*-algebra $A$ and a generating sequence $(\gamma_n)_{n \ge 0}$ of $A$, such that $\delta(p) = \|p(\gamma)\|$ for all $p \in \mathcal{V}$. We remark that we allow the zero function, hence parametrizing the zero C*-algebra, unlike in \cite[Section 2.6]{gardella-2016-conjugacy-cocycle-conjugacy-automorphisms}, and additionally we only require that $(\gamma_n)_{n\ge0}$ generates the C*-algebra $A$, rather than be dense. Moreover, we consider functions $\mathcal{V} \to \mathbb{R}$ instead of considering sequences and making use of the enumeration $\mathcal{P}$ as in the definition of $\Xi$. This difference is purely cosmetic and one could use $\Xi$ from Section \ref{Section Parametrizations of C*-Algebras: Objects} instead if one wished. Given $\delta \in \Xi_0$, denote $I_\delta = \{p \in \mathcal{V}: \delta(p) = 0\}$. Then $\mathcal{V}/I_\delta$ is a normed $\mathbb{Q}[i]$-$\ast$-algebra, and we denote its completion by $A_\delta$. If $p \in \mathcal{V}$, we denote the induced element of $A_\delta$ by $[p]_\delta$. Next, if $\delta,\delta' \in \Xi_0$, we say $(\Phi_n)_{n \ge 0} \in (\mathcal{V}^\mathcal{V})^\mathbb{N}$ is a {\it code for a $\ast$-homomorphism from $A_\delta$ to $A_{\delta'}$} if 
\begin{enumerate}
    \item The sequence $(\Phi_n(p))_{n \ge 0}$ is uniformly Cauchy in $p$ in the pseudometric $(q,q') \mapsto \delta'(q - q')$, and hence $\bigl([\Phi_n(p)]_{\delta'}\bigr)_{n \ge0}$ converges to an element $\widehat \Phi(p) \in A_{\delta'}$, and
    \item The map $p \mapsto \widehat \Phi(p)$ is a  $\mathbb{Q}[i]$-$\ast$-morphism satisfying $\|\widehat{\Phi}(p)\|_{A_{\delta'}} \le \delta(p)$ for all $p \in \mathcal{V}$, and hence induces a $\ast$-homomorphism $A_\delta \to A_{\delta'}$.
\end{enumerate}
We can then define the Borel set
\[
\mathcal{C}_{\Xi_0} \coloneqq \bigl\{(\delta,\delta',(\Phi_n)_{n \ge 0}): (\Phi_n)_{n \ge 0}\text{ is a code for a $\ast$-homomorphism }A_\delta \to A_{\delta'}\bigr\}.
\]
We let $\mathrm{CompPair}_{\Xi_0}$ be the obvious subset of $\mathcal{C}_{\Xi_0}^2$. If $\Phi = (\Phi_n)_{n \ge 0}$ and $(\Phi'_n)_{n \ge 0}$ are composable codes for $\ast$-homomorphisms, composition is simply given by $(\Phi \circ \Phi')_n \coloneqq \Phi_n \circ \Phi'_n$, and the identity map is parametrized by the function $\delta \mapsto (\delta,\delta,(\Phi_n^\mathrm{id})_{n \ge 0})$ where $\Phi_n^\mathrm{id}(p) = p$ for all $p \in \mathcal{V}$. We denote this parametrization by $\mathtt{Param}(\Xi_0)$.

\begin{theorem}\label{thm equivalent parametrizations morphisms U}
Let $U$ be the universal C*-algebra generated by countably many contractions $\mathbf{u} = (u_n)_{n \ge 0}$. For each polynomial $p_n \in \mathcal{P}, n \ge 0$, let $d_n = p_n(\mathbf{u})$. Then the parametrization $\mathtt{Param}(\mathrm{id}_{\mathcal{I}(U)}; \mathbf{d})$ is equivalent to the parametrization $\mathtt{Param}(\Xi_0)$.
\end{theorem}
\begin{proof}
Let $\alpha_\mathbf{d}: \mathcal{I}(U) \to \Xi_0$ be the Borel map sending $\alpha_\mathbf{d}(I)(p) \coloneqq \|p(\mathbf{d}) + I\|_{U/I}$. By the same argument as in the proof of Theorem \ref{Theorem I(U) Equivalent Parametrization 1}, $\alpha_\mathbf{d}$ is Borel. Recall that $\mathcal{P} = (p_n)_{n \ge 0}$ is simply an ordering of $\mathcal{V}$. On morphisms, given $\mathfrak{v} = (I,J,\mathbf{v}) \in \operatorname{Hom}(\mathrm{id}_{\mathcal{I}(U)},\mathrm{id}_{\mathcal{I}(U)};\mathbf{d})$ and $p \in \mathcal{V}, k \ge 0$, define 
\[
l(k,p,\mathfrak{v}) \coloneqq \min\bigl\{l \ge 0: \|p_l(\mathbf{d}) - p(\mathbf{v}) + J\| < 2^{-k}\bigr\}.
\]
Clearly $l$ is Borel, and the minimum exists because the sequence $(d_n)_{n \ge 0}$ includes the original generators $u_n$. Then define
\[
\Phi_k(\mathfrak{v}): \mathcal{V} \to \mathcal{V} \quad \text{sending}\quad \Phi_k(\mathfrak{v})(p) = p_{l(k,p,\mathfrak{v})}.
\]
The map $\mathfrak{v} \mapsto \Phi_k(\mathfrak{v})$ is clearly Borel. Next, define the Borel map
\[
F: \operatorname{Hom}(\mathrm{id}_{\mathcal{I}(U)},\mathrm{id}_{\mathcal{I}(U)},\mathbf{d}) \to \mathcal{C}_{\Xi_0} \quad\text{by} \quad F(\mathfrak{v}) = \bigl(\alpha_\mathbf{d}(I), \alpha_\mathbf{d}(J), (\Phi_k(\mathfrak{v}))_{k \ge 0}\bigr).
\]
Let $\kappa_I: A_{\alpha_\mathbf{d}(I)} \to U/I$ be the $\ast$-isomorphism that maps $[p]_{\alpha_\mathbf{d}(I)} \mapsto p(\mathbf{d}) + I$. 
Then we have
\begin{align*}
\bigl\| [\Phi_k(\mathfrak{v})(p)]_{\alpha_\mathbf{d}(J)}- \kappa_J^{-1}\Theta_\mathfrak{v}\kappa_I ([p]_{\alpha_\mathbf{d}(I)}) \bigr\|_{A_{\alpha_\mathbf{d}(J)}} &= \bigl\|\kappa_J\bigl([\Phi_k(\mathfrak{v})(p)]_{\alpha_\mathbf{d}(J)}- \kappa_J^{-1}\Theta_\mathfrak{v}\kappa_I ([p]_{\alpha_\mathbf{d}(I)}) \bigr) \bigr\|_{U/J} \\
&= \bigl\|\kappa_J\bigl([p_{l(k,p,\mathfrak{v})}]_{\alpha_\mathbf{d}(J)} - \kappa_J^{-1}(\Theta_\mathfrak{v}(p(\mathbf{d})+I)) \bigr) \bigr\|_{U/J} \\
&= \bigl\| p_{l(k,p,\mathfrak{v})}(\mathbf{d}) - p(\mathbf{v}) + J\|_{U/J} \\
&< 2^{-k}.
\end{align*}
It follows from the triangle inequality that $(\Phi_k(\mathfrak{v})(p))_{k \ge 0}$ is uniformly Cauchy in $p$, that $p \mapsto \widehat{\Phi(\mathfrak{v})}(p)$ is a contractive $\ast$-morphism, and the induced map equals $\kappa_J^{-1} \circ \Theta_\mathfrak{v} \circ \kappa_I$.

We now construct the reverse map. Using notation as in the proof of Theorem \ref{Theorem I(U) Equivalent Parametrization 1} (modified in the obvious way to use $\mathcal{V}$ instead of $\mathbb{N}$ and $\mathcal{P}$), for $\delta \in \Xi_0$ let $\pi_\delta: U \to A_\delta$ be the map $u_n \mapsto a_n^\delta$, and let $\beta(\delta) = \ker \pi_\delta$. Let $\overline{\pi}_\delta: U/\beta(\delta) \to A_\delta$ be the induced isomorphism. 
Suppose $\underline{c} = (\delta, \eta, (\Phi_n)_{n \ge 0}) \in \mathcal{C}_{\Xi_0}$ and let $\psi: A_\delta \to A_\eta$ be the induced $\ast$-homomorphism. Define $D_n(\underline{c}) \coloneqq \pi_{\eta}^{-1}(\psi(\pi_\delta(d_n))) \in \mathcal{F}(U)\setminus \{{\emptyset} \}$, define $w_n(\underline{c}) \coloneqq s(D_n(\underline{c}))$, and define $\mathbf{w}(\underline{c}) = (w_n(\underline{c}))_{n \ge 0}$ where $s: \mathcal{F}(U) \setminus \{{\emptyset} \} \to U$ is a Borel selector as in Castaing's selection Theorem \ref{Thm Castaing's Selection Theorem}. Lastly, define
\[
G: \mathcal{C}_{\Xi_0} \to \operatorname{Hom}(\mathrm{id}_{\mathcal{I}(U)},\mathrm{id}_{\mathcal{I}(U)},\mathbf{d})  \quad\text{sending}\quad G(\underline{c})  = (\beta(\delta),\beta(\eta), \mathbf{w}(\underline{c})).
\]
Note that
\begin{align*}
\Theta_{G(\underline{c})}(d_n + \beta(\delta)) &= w_n(\underline{c})+\beta(\eta) \\
&= \overline{\pi}_\eta^{-1}(\overline{\pi}_\eta(w_n(\underline{c}) + \beta(\eta))) \\
&= \overline{\pi}_\eta^{-1}(\pi_\eta(w_n(\underline{c}))) \\
&= \overline{\pi}_\eta^{-1}(\psi(\pi_\delta(d_n))) \\
&= \overline{\pi}_\eta^{-1}(\psi(\overline{\pi}_\delta(d_n + \beta(\delta)))),
\end{align*}
and by density of $(d_n)_{n \ge 0}$, we conclude that $\Theta_{G(\underline{c})} = \overline{\pi}_\eta^{-1} \psi \overline{\pi}_\delta$. This also proves that the codomain of $G$ really is $\operatorname{Hom}(\mathrm{id}_{\mathcal{I}(U)},\mathrm{id}_{\mathcal{I}(U)},\mathbf{d}) $. We now show that $G$ is Borel. By Borelness of $s$ and $\beta$, it suffices to prove that each $D_n$ is Borel. For any open set $O \subseteq U$, let $F_O \coloneqq \{F \in \mathcal{F}(U): F \cap O \ne {\emptyset} \}$. It suffices to prove that each set $D_n^{-1}(F_{B(d_k,r)})$ is Borel where $k \ge 0, r > 0$. Note that
\begin{align*}
D_n(\underline{c}) \cap B(d_k,r) \ne {\emptyset} & \iff \mathrm{dist}(d_k,D_n(\underline{c})) < r \\
& \iff \|\pi_\eta(d_k) - \psi(\pi_\delta(d_n))\| < r \\
& \iff \|p_k(\mathbf{a}^\eta) - \psi(p_n(\mathbf{a}^\delta))\|<r
\end{align*}
where $\mathbf{a}^\delta = (a_n^\delta)_{n \ge 0}$. Hence it suffices to prove that the map $\underline{c} \mapsto \|p_k(\mathbf{a}^\eta) - \psi(p_n(\mathbf{a}^\delta))\|$ is Borel for all $k \ge 0$. Recall from the proof of Theorem \ref{Theorem I(U) Equivalent Parametrization 1} that $a_n^\delta = e(n,\delta)x_{M(n,\delta)}^\delta$ where $e,M$ are Borel. For each $n \ge 0$, choose $N_n \ge 0$ such that $p_n$ depends only on $X_0,\dots, X_{N_n}$. Set 
\[
q_n(\delta) \coloneqq p_n(e(0,\delta)X_{M(0,\delta)},\dots, e(N_n,\delta)X_{M(N_n,\delta)}) \in \mathcal{V}.
\]
By the argument in the proof of Theorem \ref{Theorem I(U) Equivalent Parametrization 1} but using $p_n$ instead of $p$, we see that $q_n$ is Borel. Furthermore,
\begin{align*}
\pi_\delta(d_n) &= \pi_\delta(p_n(\mathbf{u})) \\
&= p_n(\pi_\delta(\mathbf{u})) \\
&= p_n(\mathbf{a}^\delta) \\
&= p_n(e(0,\delta)x^\delta_{M(0,\delta)},\dots, e(N_n,\delta)x^\delta_{M(N_n,\delta)}) \\
&= [q_n(\delta)]_\delta.
\end{align*}
Next, $\psi(\pi_\delta(d_n)) = \psi([q_n(\delta)]_\delta) = \lim_{j \to \infty} [\Phi_j(q_n(\delta))]_\eta$, and therefore
\begin{align*}
\bigl\|\pi_\eta(d_k) - \psi(\pi_\delta(d_n))\bigr\| &= \bigl\| [q_k(\eta)]_\eta - \lim_{j \to \infty}[\Phi_j(q_n(\delta))]_\eta \bigr\| \\
&= \lim_{j \to \infty} \bigl\|[q_k(\eta)-\Phi_j(q_n(\delta))]_\eta\bigr\| \\
&= \lim_{j \to \infty}\eta\bigl(q_k(\eta) - \Phi_j(q_n(\delta))\bigr)
\end{align*}
Since the map $\underline{c} \mapsto q_k(\eta) - \Phi_j(q_n(\delta))$ is Borel, and evaluation $(\Phi,p) \mapsto \Phi(p)$ is Borel, we see that $\underline{c} \mapsto \eta\bigl(q_k(\eta) - \Phi_j(q_n(\delta))\bigr)$ is Borel. A pointwise limit of Borel functions is Borel, hence $\underline{c} \mapsto \bigl\|\pi_\eta(d_k) - \psi(\pi_\delta(d_n))\bigr\|$ is Borel. As argued above, it follows that $G$ is Borel.
\end{proof}

\begin{theorem}\label{thm equivalent parametrization morphisms main}
Let $\Phi_D$ be a strict $X$-indexing of $\mathcal{I}(D)$, and let $\Phi_E$ be a strict $Y$-indexing of $\mathcal{I}(E)$. Suppose $D$ and $E$ surject onto each other. Let $T,S$ be non-empty standard Borel spaces and let $\iota:T \to D^{\mathbb{N}}_{\mathrm{dense}}$ and $\kappa: S \to E^{\mathbb{N}}_{\mathrm{dense}}$ be Borel. Then $\mathsf{C}^\ast(\Phi_D) = \mathsf{C}^\ast(\Phi_E)$ and the parametrizations $\mathtt{Param}^T(\Phi_D;\iota), \mathtt{Param}^S(\Phi_E;\kappa)$ are equivalent.
\end{theorem}
\begin{proof}
 Let $\pi:D\to E$ be a surjective $\ast$-homomorphism. First, define $\alpha: Y \to X$ by $\alpha(\eta) = \Phi_D^{-1}(\pi^{-1}(\Phi_E(\eta)))$. By Lemma \ref{Lemma Surjection Pullback}, the map $J \mapsto \pi^{-1}(J)$ is Borel. Since $\Phi_D$ is Borel and bijective, $\Phi_D^{-1}$ is also Borel, hence $\alpha$ is Borel. Next, since $\pi$ is onto, for each $\eta \in Y$ define the induced $\ast$-isomorphisms
\[
\lambda_\eta: D/\Phi_D(\alpha(\eta)) \longrightarrow  E/\Phi_E(\eta), \qquad d + \Phi_D(\alpha(\eta)) \longmapsto \pi(d) + \Phi_E(\eta).
\]
Fix $t_0 \in T$ and define $\mathbf{d} = (d_n)_{n \ge 0} \coloneqq  \iota(t_0)$ and $\mathbf{e} =(e_n)_{n \ge 0} \coloneqq \pi(\mathbf{d})$. Let $\underline{\mathbf{e}}: S \to E^{\mathbb{N}}_{\mathrm{dense}}$ be the constant map taking value $\mathbf{e}$. By Proposition \ref{Proposition Change of Basis}, pick a Borel map $\rho: \operatorname{Hom}^S(\Phi_E,\Phi_E;\kappa) \to \operatorname{Hom}^S(\Phi_E,\Phi_E;\underline{\mathbf{e}})$ which preserves the induced $\ast$-homomorphism. For $\underline{\mathfrak{u}} = (s,(\eta_0,\eta_1,\mathbf{u})) \in \operatorname{Hom}^S(\Phi_E,\Phi_E;\kappa)$, write $\rho(\underline{\mathfrak{u}}) = (s,(\eta_0,\eta_1, (\rho_n(\underline{\mathfrak{u}}))_{n \ge 0}))$ where each $\rho_n$ is Borel, and then we have
\[
[\Theta_S]_{\underline{\mathfrak{u}}} (\pi(d_n) + \Phi_E(\eta_0)) = \rho_n(\underline{\mathfrak{u}}) + \Phi_E(\eta_1) \quad \text{ for all } n \ge 0.
\]
Next, since $\pi$ is a surjective, bounded linear map, it has a Borel right inverse $\sigma$. Indeed, by the open mapping Theorem, the function $y \mapsto \pi^{-1}(\{y\}) \in \mathcal{F}(D) \setminus \{{\emptyset} \}$ is Borel, and if $s_D: \mathcal{F}(D)\setminus \{{\emptyset} \} \to D$ is a Borel selector, then $\sigma(y) \coloneqq s_D(\pi^{-1}(\{y\}))$ is a Borel right inverse to $\pi$. Then, given $\underline{\mathfrak{u}} = (s,(\eta_0,\eta_1,\mathbf{u})) \in \operatorname{Hom}^S(\Phi_E,\Phi_E;\kappa)$, define
\[
\beta(\underline{\mathfrak{u}}) \coloneqq \bigl(t_0, (\alpha(\eta_0),\alpha(\eta_1),(\sigma(\rho_n(\underline{\mathfrak{u}})))_{n \ge 0})\bigr).
\]
This is Borel as $\sigma$ and $\rho_n$ are Borel. Furthermore, we have
\begin{align*}
     \lambda_{\eta_1}\bigl(\sigma(\rho_n(\underline{\mathfrak{u}})) + \Phi_D(\alpha(\eta_1))\bigr) &= \pi(\sigma(\rho_n(\underline{\mathfrak{u}}))) + \Phi_E(\eta_1) \\
     &= \rho_n(\underline{\mathfrak{u}}) + \Phi_E(\eta_1) \\
     &= [\Theta_S]_{\underline{\mathfrak{u}}}(e_n + \Phi_E(\eta_0)) \\
     &= [\Theta_S]_{\underline{\mathfrak{u}}}(\pi(d_n) + \Phi_E(\eta_0)) \\
     &=\bigl([\Theta_S]_{\underline{\mathfrak{u}}} \circ \lambda_{\eta_0}\bigr)\bigl(d_n + \Phi_D(\alpha(\eta_0))\bigr)
\end{align*}
which shows that $\beta(\underline{\mathfrak{u}}) \in \operatorname{Hom}^T(\Phi_D,\Phi_D;\iota)$ and $\lambda_{\eta_1} \circ [\Theta_T]_{\beta(\underline{\mathfrak{u}})} = [\Theta_S]_{\underline{\mathfrak{u}}} \circ \lambda_{\eta_0}$. Thus we have constructed a morphism $\mathtt{Param}^S(\Phi_E; \kappa) \to \mathtt{Param}^T(\Phi_D; \iota)$. Since $D$ and $E$ surject onto each other and both $\Phi_D$ and $\Phi_E$ are strict, by symmetry we also get a morphism in the reverse direction.
\end{proof}

\begin{corollary}
If $U$ is any surjectively universal separable C*-algebra, $\Phi_U$ is a strict indexing of $\mathcal{I}(U)$, and $\mathbf{d} \in U^\mathbb{N}$ is dense, then $\mathtt{Param}(\Phi_U;\mathbf{d})$ is equivalent to $\mathtt{Param}(\Xi_0)$.
\end{corollary}
\begin{proof} This follows from Theorem \ref{thm equivalent parametrization morphisms main} and Theorem \ref{thm equivalent parametrizations morphisms U}.
\end{proof}

This last Corollary shows that any descriptive set theoretic result using $\mathtt{Param}(\Xi_0)$ could alternatively have used $\mathtt{Param}(\Phi_U;\mathbf{d})$ instead.

\section{Borel functors}\label{Section Borel Functors}

In this section we discuss functors between categories that come equipped with standard Borel parametrizations, and define what it means for such a functor to be Borel with respect to these parametrizations. We show that the maximal tensor product, the full free product, and Cuntz' functor $q$ are Borel in the appropriate parametrizations.

\begin{definition}\label{Definition Borel parametrization of category}

Let $\sC,\sD$ be categories, and let $\mathtt{Param}_{\sC}=(X^{\sC},Z^{\sC},f^{\sC},g^{\sC}, \circ_{Z^{\sC}},\id_{Z^{\sC}})$ and $\mathtt{Param}_{\sD}=(X^{\sD},Z^{\sD},f^{\sD},g^{\sD}, \circ_{Z^{\sD}},\id_{Z^{\sD}})$ be weak Borel parametrizations of $\sC,\sD$, respectively. We say a functor $\sF:\sC\to\sD$ is {\it Borel in the parametrizations $(\mathtt{Param}_{\sC},\mathtt{Param}_{\sD})$} if there exist Borel maps $\wt\sF_{\mathrm{Ob}}:X^{\sC}\to X^{\sD}$, $\wt\sF_{\mathrm{Hom}}:Z^{\sC}\to Z^{\sD}$ and a family of isomorphisms $\rho_\xi:f^{\sD}(\wt\sF_{\mathrm{Ob}}(\xi)) \to\sF(f^{\sC}(\xi))$, $\xi\in X^{\sC}$, such that:
\begin{enumerate}
    \item For all $\xi_0,\xi_1\in X^{\sC}$, we have     $\wt\sF_{\mathrm{Hom}}(Z^{\sC}[\xi_0,\xi_1])    \subseteq Z^{\sD}[   \wt\sF_{\mathrm{Ob}}(\xi_0),    \wt\sF_{\mathrm{Ob}}(\xi_1)]$.
    \item For every $\xi_0,\xi_1\in X^{\sC}$    and $\fu\in Z^{\sC}[\xi_0,\xi_1]$, we have   $\sF(g^{\sC}(\fu))\circ\rho_{\xi_0}    =\rho_{\xi_1}\circ    g^{\sD}(\wt\sF_{\mathrm{Hom}}(\fu))$.
\end{enumerate}
We call $(\wt\sF_{\mathrm{Ob}},\wt\sF_{\mathrm{Hom}},(\rho_\xi)_{\xi\in X^{\sC}})$
a {\it Borel implementation of $\sF$}.

\end{definition}

Note that the product of two weak Borel parametrizations induces a weak Borel parametrization of the product category $\sC \times \sD$. When the two parametrizations have associative composition, so does their product. Write $Z^{\sC}\sbq (X^{\sC})^2\times Y^{\sC}$ and $Z^{\sD}\sbq (X^{\sD})^2\times Y^{\sD}$, where $Y^{\sC}$ and $Y^{\sD}$ are standard Borel spaces.We have a canonical re-indexing map
\[
    R: (X^\sC \times X^\sC \times Y^\sC) \times (X^\sD \times X^\sD \times Y^\sD) \to (X^\sC \times X^\sD) \times (X^\sC \times X^\sD) \times (Y^\sC \times Y^\sD)
\]
\[
    ((\xi_0, \xi_1, \Bu),(\eta_0,\eta_1,\Bv)) \mapsto ((\xi_0,\eta_0),(\xi_1,\eta_1),(\Bu,\Bv)).
\]
Then we can define
\begin{enumerate}
    \item $X^{\sC \times \sD} \coloneqq X^\sC \times X^\sD$,
    \item $Z^{\sC \times \sD} \coloneqq R(Z^\sC \times Z^\sD) \sbq (X^\sC \times X^\sD) \times (X^\sC \times X^\sD) \times (Y^\sC \times Y^\sD)$,
    \item $f^{\sC \times \sD} \coloneqq f^\sC \times f^\sD$,
    \item $g^{\sC \times \sD}(R(\fu,\fv)) \coloneqq (g^\sC(\fu), g^{\sD}(\fv))$ for all $\fu \in Z^\sC, \fv \in Z^\sD$,
    \item $R(\fv_\sC,\fv_\sD)\ \circ_{Z^{\sC \times \sD}} \ R(\fu_\sC,\fu_\sD) \coloneqq R(\fv_\sC\  \circ_{Z^\sC} \ \fu_\sC, \fv_\sD \ \circ_{Z^\sD} \ \fu_\sD)$ for all $(\fu_\sC,\fv_\sC) \in \operatorname{CompPair}_{Z^{\sC}}$ and $ (\fu_\sD, \fv_\sD) \in \operatorname{CompPair}_{Z^{\sD}}$, and
    \item $\id_{Z^{\sC \times \sD}}(\xi,\eta) \coloneqq R(\id_{Z^\sC}(\xi), \id_{Z^\sD}(\eta))$ for all $\xi \in X^\sC, \eta \in X^\sD$.
\end{enumerate}
We denote this parametrization by $\mathtt{Param}_\mathsf{C} \times \mathtt{Param}_\mathsf{D}$. Let $\sE$ be another category equipped with a weak Borel parametrization $\mathtt{Param}_{\sE}$.Since a bifunctor \(\mathsf{G}\colon\mathsf{C}\times\mathsf{D}\to\mathsf{E}\) is simply a functor from the product category \(\mathsf{C}\times\mathsf{D}\) to \(\mathsf{E}\), the preceding definition of Borelness extends naturally to bifunctors via the product parametrization. Concretely, it means that there exist Borel maps $\widetilde{\mathsf{G}}_{\mathrm{Ob}}: X^{\mathsf{C}} 
\times X^{\mathsf{D}} \to X^{\mathsf{E}}$ and $\widetilde{\mathsf{G}}_{\mathrm{Hom}}: Z^{\mathsf{C}} \times Z^{\mathsf{D}} \to Z^{\mathsf{E}}$ together with isomorphisms $\rho_{\xi,\zeta}: f^{\mathsf{E}}\bigl(\widetilde{\mathsf{G}}_{\mathrm{Ob}}(\xi,\zeta)\bigr) \to \mathsf{G}\bigl(f^{\mathsf{C}}(\xi),f^{\mathsf{D}}(\zeta)\bigr), \xi\in X^{\mathsf{C}}, \zeta \in X^{\mathsf{D}}$ such that 
\begin{enumerate}
    \item For all $\xi_0,\xi_1 \in X^{\mathsf{C}}, \zeta_0,\zeta_1 \in X^{\mathsf{D}}$ and $\mathfrak{u} \in Z^{\mathsf{C}}[\xi_0,\xi_1],\mathfrak{v} \in Z^{\mathsf{D}}[\zeta_0,\zeta_1]$, we have $\widetilde{\mathsf{G}}_{\mathrm{Hom}}(\mathfrak{u},\mathfrak{v}) \in Z^{\mathsf{E}}\bigl[\widetilde{\mathsf{G}}_{\mathrm{Ob}}(\xi_0,\zeta_0),\widetilde{\mathsf{G}}_{\mathrm{Ob}}(\xi_1,\zeta_1)\bigr]$, and
    \item For all $\xi_0,\xi_1 \in X^{\mathsf{C}}, \zeta_0,\zeta_1 \in X^{\mathsf{D}}$ and $\mathfrak{u} \in Z^{\mathsf{C}}[\xi_0,\xi_1],\mathfrak{v} \in Z^{\mathsf{D}}[\zeta_0,\zeta_1]$, we have $\mathsf{G}\bigl(g^{\mathsf{C}}(\mathfrak{u}),g^{\mathsf{D}}(\mathfrak{v})\bigr) \circ \rho_{\xi_0,\zeta_0} = \rho_{\xi_1,\zeta_1} \circ g^{\mathsf{E}} \bigl(\widetilde{\mathsf{G}}_{\mathrm{Hom}}(\mathfrak{u},\mathfrak{v})\bigr)$.
\end{enumerate}
We remark that the composition of two Borel functors is Borel in the relevant parametrizations.

\vspace{0.5em}

\nparagraph{Canonically Induced Isomorphisms.}\label{par Canonically Induced Isomorphisms} Let $\sF:\Csep\to\Csep$ be a functor, and let $\Phi_D:X\to\I(D)$ be an $X$-indexing of $\I(D)$. For each $\xi\in X$, let
\[
q_\xi^D:D \to D/\Phi_D(\xi)
\]
be the quotient map. We define a function
\[
\Phi_{\sF(D)}(\xi)\coloneqq\ker \sF(q_\xi^D)\in \I(\sF(D)).
\]
We call $\Phi_{\sF(D)}:X \to \I(\sF(D))$ the {\it canonically induced indexing} of $\sF$. If $\sF(q_\xi^D)$ is surjective for every $\xi \in X$, then the first isomorphism theorem gives a canonical isomorphism
\[
\rho_\xi^{\mathsf{F}}:\sF(D)/\Phi_{\sF(D)}(\xi) \overset{\cong}{\longrightarrow}\sF(D/\Phi_D(\xi)). 
\]
We refer to the family $(\rho_\xi^{\mathsf{F}})_{\xi \in X}$ as the {\it canonical quotient isomorphisms associated to $\mathsf{F}$ and $\Phi_D$}. In most of our applications, these maps will provide the family of isomorphisms required for a Borel implementation of $\mathsf{F}$.

Similarly, let $\sG:\Csep \times \Csep \to \Csep$ be a bifunctor, let $\Phi_D:X \to \I(D)$ be an $X$-indexing of $\I(D)$, and let $\Phi_E:Y \to \I(E)$ be a $Y$-indexing of $\I(E)$. For $\xi \in X$ and $\eta \in Y$, define
\[
\Phi_{\sG(D,E)}(\xi,\eta)\coloneqq\ker \sG(q_\xi^D,q_\eta^E)\in \I(\sG(D,E)).
\]
If $\sG(q_\xi^D,q_\eta^E)$ is surjective for all $\xi,\eta$, then we get another canonical family of quotient isomorphisms
\[
\rho_{\xi,\eta}^{\mathsf{G}}:\sG(D,E)/\Phi_{\sG(D,E)}(\xi,\eta) \overset{\cong}{\longrightarrow} \sG(D/\Phi_D(\xi),E/\Phi_E(\eta)).
\]
If $\Phi_{\sF(D)}$ is Borel and
$\sF(q_\xi^D)$ is surjective for every $\xi\in X$,
then $\sF$ corestricts to a functor
\[
    \sF^{\Phi_D}:
    \sC^\ast(\Phi_D)\to
    \sC^\ast(\Phi_{\sF(D)}).
\]
Similarly, if $\Phi_{\sG(D,E)}$ is Borel and
$\sG(q_\xi^D,q_\eta^E)$ is surjective for all
$\xi\in X$, $\eta\in Y$, then $\sG$
corestricts to a bifunctor
\[
    \sG^{(\Phi_D,\Phi_E)}:
    \sC^\ast(\Phi_D)\times\sC^\ast(\Phi_E)
    \to\sC^\ast(\Phi_{\sG(D,E)}).
\]

One useful observation is the following. Suppose $\Phi_{\sF(D)}$ is Borel and $\sF(q_\xi^D)$ is surjective for all $\xi\in X$. Let $\Bd\in D^\bN$ and $\Be\in\sF(D)^\bN$ be dense, and suppose we have a Borel map
\[
    \wt\sF_{\Hom}:    \Hom(\Phi_D,\Phi_D;\Bd)    \to    \Hom(\Phi_{\sF(D)},\Phi_{\sF(D)};\Be)
\]
such that
\[
    \wt\sF_{\Hom}(    \Hom(\Phi_D,\Phi_D;\Bd)[\xi_0,\xi_1])    \subseteq    \Hom(\Phi_{\sF(D)},\Phi_{\sF(D)};\Be)    [\xi_0,\xi_1]
\]
for all $\xi_0,\xi_1\in X$. Then $(\id_X,\wt\sF_{\Hom},(\rho_\xi^{\sF})_{\xi\in X})$ is a Borel implementation of $\sF^{\Phi_D}$ if and only if
\begin{equation}\label{Eqn Borel Functor Relation}
    \rho_{\xi_1}^{\sF}    \circ\Te_{\wt\sF_{\Hom}(\fu)}   =   \sF(\Te_\fu)\circ\rho_{\xi_0}^{\sF}
\end{equation}
for every $\fu\in\Hom(\Phi_D,\Phi_D;\Bd)[\xi_0,\xi_1]$.

For bifunctors, suppose the canonically induced indexing is Borel and that $\sG(q_\xi^D,q_\eta^E)$ is surjective for all $(\xi,\eta)\in X\times Y$. If the constructed Borel morphism map preserves the domain and codomain parameters, then the corresponding compatibility condition is
\begin{equation}\label{Eqn Borel Bifunctor Relation}
    \rho_{\xi_1,\eta_1}^{\sG}    \circ\Te_{\wt\sG_{\Hom}(\fu,\fv)}   =   \sG(\Te_\fu,\Te_\fv)    \circ\rho_{\xi_0,\eta_0}^{\sG}.
\end{equation}
Here $\fu\in\Hom(\Phi_D,\Phi_D;\Bd)[\xi_0,\xi_1]$ and $\fv\in\Hom(\Phi_E,\Phi_E;\Be)[\eta_0,\eta_1]$.

The following lemma is elementary. We include a proof in the appendix.

\begin{lemma}\label{Lemma Span Ideal Borel}
    Let $X$ be a separable complex Banach space. Then the map
    \[
    \cl{ \operatorname{span}}: X^\bN \to \F(X) \quad\text{given by} \quad (x_n)_{n\ge0} \mapsto \cl \spn \{x_n:n \ge 0\}
    \]
    is Borel. Additionally, if $A$ is a separable C*-algebra, then the map
    \[
    \operatorname{Ideal}: A^\bN \to \I(A) \quad\text{given by}\quad (a_n)_{n \ge 0} \mapsto \inp{a_n:n \ge 0}
    \]
    is Borel, where $\inp{S}$ denotes the closed, 2-sided ideal generated by $S\sbq A$.
\end{lemma}

Farah, Toms and T\"ornquist asked if the maximal tensor product is Borel on objects \cite[Problem 9.5(i)]{farah-2014-turbulence-orbit-equivalence-classification}. The following theorem answers this affirmatively, and shows the full free product is Borel on morphisms too. Additionally, Kania
\cite[Proposition 9.2]{kania-2026-quotient-codings-descriptive-complexity}
independently proves the maximal-tensor-product part at the object level, and can in fact be implemented by a Wijsman-continuous map when one algebra is fixed and nuclear.

\begin{theorem}\label{Theorem Max Tensor Free Product Borel}
Let $\Phi_D:X\to\I(D)$ and $\Phi_E:Y\to\I(E)$ be indexings, and let $\sG$ be either the maximal tensor product or the non-unital full free product on $\Csep$. Then the canonically induced indexing
\[
\Phi_{\sG(D,E)}:X\times Y\to\I(\sG(D,E))
\]
is Borel, and $\sG(q_\xi^D,q_\eta^E)$ is surjective for every $(\xi,\eta)\in X\times Y$. Moreover, $\sG$ restricts to a bifunctor
\[
\sG^{(\Phi_D,\Phi_E)}: \sC^\ast(\Phi_D)\times\sC^\ast(\Phi_E) \longrightarrow \sC^\ast(\Phi_{\sG(D,E)})
\]
which is Borel in the parametrizations
\[
\bigl( \mathtt{Param}(\Phi_D;\Bd) 
\times \mathtt{Param}(\Phi_E;\Be), \mathtt{Param}(\Phi_{\sG(D,E)};\Bf) \bigr)
\]
for any dense sequences $\Bd\in D^\bN$, $\Be\in E^\bN$, and $\Bf\in\sG(D,E)^\bN$. A Borel implementation can be chosen with object map $\operatorname{id}_{X\times Y}$ and family of isomorphisms $(\rho_{\xi,\eta}^{\sG})_{(\xi,\eta)\in X\times Y}$.
\end{theorem}

\begin{proof}
    We first consider the maximal tensor product. Since $q_\xi^D \otimes q_\eta^E$ is surjective for all $\xi \in X$ and $\eta \in Y$, the canonical quotient isomorphisms $\rho_{\xi,\eta}^{\otimes_{\mathrm{max}}}$ are well-defined. For notation's sake, write $\rho_{\xi,\eta} \coloneqq \rho_{\xi,\eta}^{\otimes_{\mathrm{max}}}$.

    We claim that $\Phi_{D \otimes_{\mathrm{max}} E}$ is Borel. By \cite[Proposition 3.7.1]{brown-2008-calgebras-finitedimensional-approximations}, we have
    \begin{equation}\label{eqn Tensor Product Kernel}
        \ker(q_\xi^D \otimes q_\eta^E) = \Phi_D(\xi) \otimes_{\mathrm{max}} E + D \otimes_{\mathrm{max}} \Phi_E(\eta).
    \end{equation}
    Here $\Phi_D(\xi)\otimes_{\mathrm{max}}E$ and $D\otimes_{\mathrm{max}}\Phi_E(\eta)$ denote the closed ideals of $D\otimes_{\mathrm{max}}E$ generated by the corresponding elementary tensors. By Castaing's selection theorem (Theorem \ref{Thm Castaing's Selection Theorem}), let
    \[
        s_n:X \to D, \quad t_n:Y \to E \tag*{\ensuremath{(n \ge 0)}}
    \]
    be Borel such that $\{s_n(\xi):n\ge0\} \sbq \Phi_D(\xi)$ and $\{t_n(\eta):n\ge0\} \sbq \Phi_E(\eta)$ are dense in $\Phi_D(\xi)$ and $\Phi_E(\eta)$, respectively. Fix a bijection $\alpha:\bN \to \{0,1\} \times \bN \times \bN$, and write $\alpha(n)=(\epsilon(n),i(n),j(n))$. Define
    \[
        h_n(\xi,\eta) =
        \begin{cases}
            s_{i(n)}(\xi) \otimes e_{j(n)}, & \IF \epsilon(n)=0,\\
            d_{i(n)} \otimes t_{j(n)}(\eta), & \IF \epsilon(n)=1.
        \end{cases}
    \]
    Then $\Bh:X \times Y \to (D \otimes_{\mathrm{max}} E)^\bN$ given by $\Bh(\xi,\eta)=(h_n(\xi,\eta))_{n\ge0}$ is Borel, and by (\ref{eqn Tensor Product Kernel}),
    \[
        \Phi_{D \otimes_{\mathrm{max}} E}(\xi,\eta) = \left\langle h_n(\xi,\eta):n\ge0\right\rangle = \operatorname{Ideal}(\Bh(\xi,\eta)).
    \]
    Hence $\Phi_{D \otimes_{\mathrm{max}} E}$ is Borel by Lemma \ref{Lemma Span Ideal Borel}. The object map of the desired Borel implementation is $\id_{X \times Y}$, with family of isomorphisms $(\rho_{\xi,\eta})_{(\xi,\eta) \in X \times Y}$.

    Next we construct the morphism map. By Proposition \ref{Proposition Change of Basis}, we need only show the result holds for one dense sequence $\Bf$. Writing $\Bd=(d_n)_{n\ge0}$ and $\Be=(e_n)_{n\ge0}$, let $\Bf=(f_n)_{n\ge0}$ be an enumeration of all finite $\bQ[i]$-linear combinations of elementary tensors $d_i \otimes e_j$. In particular, every $f_n$ is of the form
    \[
        f_n = \sum_{k=0}^{N_n} \la_{n,k} d_{i(n,k)} \otimes e_{j(n,k)}, \quad \text{for some} \quad \la_{n,k} \in \bQ[i].
    \]
    Then $\Bf$ is dense in $D \otimes_{\mathrm{max}} E$. Given $\fu=(\xi_0,\xi_1,\Bu) \in \Hom(\Phi_D,\Phi_D;\Bd)$ and $\fv=(\eta_0,\eta_1,\Bv) \in \Hom(\Phi_E,\Phi_E;\Be)$, define
    \[
        w_n(\fu,\fv) = \sum_{k=0}^{N_n} \la_{n,k} u_{i(n,k)} \otimes v_{j(n,k)} \tag*{\ensuremath{(n \ge 0).}}
    \]
    Then the map $(\fu,\fv) \mapsto \Bw(\fu,\fv)=(w_n(\fu,\fv))_{n\ge0}$ is Borel. By the definition of $\rho_{\xi,\eta}$ and $\Te_\fu,\Te_\fv$, we have
    \begin{align*}
        &(\Te_\fu \otimes \Te_\fv) \circ \rho_{\xi_0,\eta_0}\bigl(f_n+\Phi_{D \otimes_{\mathrm{max}} E}(\xi_0,\eta_0)\bigr) \\
        &\qquad = \sum_{k=0}^{N_n} \la_{n,k} \bigl(u_{i(n,k)}+\Phi_D(\xi_1)\bigr) \otimes \bigl(v_{j(n,k)}+\Phi_E(\eta_1)\bigr) \\
        &\qquad = \rho_{\xi_1,\eta_1}\bigl(w_n(\fu,\fv)+\Phi_{D \otimes_{\mathrm{max}} E}(\xi_1,\eta_1)\bigr).
    \end{align*}
    Thus $((\xi_0,\eta_0),(\xi_1,\eta_1),\Bw(\fu,\fv)) \in \Hom(\Phi_{D \otimes_{\mathrm{max}} E},\Phi_{D \otimes_{\mathrm{max}} E};\Bf)$, and so we may define the Borel map
    \[
        \wt\otimes_{\Hom}:\Hom(\Phi_D,\Phi_D;\Bd) \times \Hom(\Phi_E,\Phi_E;\Be) \to \Hom(\Phi_{D \otimes_{\mathrm{max}} E},\Phi_{D \otimes_{\mathrm{max}} E};\Bf)
    \]
    \[
        (\fu,\fv) \mapsto \fu\wt\otimes_{\Hom}\fv \coloneqq ((\xi_0,\eta_0),(\xi_1,\eta_1),\Bw(\fu,\fv)).
    \]
    Since $\Bf$ is dense, the preceding calculation shows that
    \[
        \rho_{\xi_1,\eta_1} \circ \Te_{\fu\wt\otimes_{\Hom}\fv} = (\Te_\fu \otimes \Te_\fv) \circ \rho_{\xi_0,\eta_0}.
    \]
    Hence $(\id_{X \times Y},\wt\otimes_{\Hom},(\rho_{\xi,\eta})_{(\xi,\eta) \in X \times Y})$ is a Borel implementation of the maximal tensor product.

    We now prove the result for the non-unital full free product. Write $\iota_D:D \to D \ast E$ and $\iota_E:E \to D \ast E$ for the canonical inclusions. Since $q_\xi^D \ast q_\eta^E$ is surjective, the canonical quotient isomorphisms $\rho_{\xi,\eta}^{\ast}$ are well-defined. By the universal property of the free product,
    \[
        \Phi_{D \ast E}(\xi,\eta) = \ker(q_\xi^D \ast q_\eta^E) = \left\langle \iota_D(\Phi_D(\xi)) \cup \iota_E(\Phi_E(\eta)) \right\rangle.
    \]
    Using the Borel maps $s_n$ and $t_n$ chosen above, we have
    \[
        \Phi_{D \ast E}(\xi,\eta) = \left\langle \iota_D(s_n(\xi)),\iota_E(t_n(\eta)):n\ge0 \right\rangle.
    \]
    Hence $\Phi_{D \ast E}$ is Borel by Lemma \ref{Lemma Span Ideal Borel}. As before, the object map of the desired Borel implementation is $\id_{X \times Y}$, with family of isomorphisms $(\rho_{\xi,\eta}^{\ast})_{(\xi,\eta) \in X \times Y}$.

    For the morphism map, let $\Bf=(f_n)_{n\ge0}$ be an enumeration of all finite $\bQ[i]$-linear combinations of non-empty alternating words in the elements $\iota_D(d_i)$ and $\iota_E(e_j)$. For each $n\ge0$, fix such an expression for $f_n$. Given $\fu=(\xi_0,\xi_1,\Bu) \in \Hom(\Phi_D,\Phi_D;\Bd)$ and $\fv=(\eta_0,\eta_1,\Bv) \in \Hom(\Phi_E,\Phi_E;\Be)$, define $w_n(\fu,\fv)$ by replacing each occurrence of $d_i$ and $e_j$ in this expression by $u_i$ and $v_j$, respectively.
    Then the map $(\fu,\fv) \mapsto \Bw(\fu,\fv)=(w_n(\fu,\fv))_{n\ge0}$ is Borel. By the universal property of the free product and the definition of $\rho_{\xi,\eta}^{\ast}$, we have
    \[
        (\Te_\fu \ast \Te_\fv) \circ \rho_{\xi_0,\eta_0}^{\ast}\bigl(f_n+\Phi_{D \ast E}(\xi_0,\eta_0)\bigr) = \rho_{\xi_1,\eta_1}^{\ast}\bigl(w_n(\fu,\fv)+\Phi_{D \ast E}(\xi_1,\eta_1)\bigr).
    \]
    Thus $((\xi_0,\eta_0),(\xi_1,\eta_1),\Bw(\fu,\fv)) \in \Hom(\Phi_{D \ast E},\Phi_{D \ast E};\Bf)$, and defining the Borel map
    \[
        \wt\ast_{\Hom}:\Hom(\Phi_D,\Phi_D;\Bd) \times \Hom(\Phi_E,\Phi_E;\Be) \to \Hom(\Phi_{D \ast E},\Phi_{D \ast E};\Bf)
    \]
    \[
        (\fu,\fv) \mapsto \fu\wt\ast_{\Hom}\fv \coloneqq ((\xi_0,\eta_0),(\xi_1,\eta_1),\Bw(\fu,\fv)),
    \]
    we obtain
    \[
        \rho_{\xi_1,\eta_1}^{\ast} \circ \Te_{\fu\wt\ast_{\Hom}\fv} = (\Te_\fu \ast \Te_\fv) \circ \rho_{\xi_0,\eta_0}^{\ast}.
    \]
    Hence $(\id_{X \times Y},\wt\ast_{\Hom},(\rho_{\xi,\eta}^{\ast})_{(\xi,\eta) \in X \times Y})$ is a Borel implementation of the non-unital full free product. The result for arbitrary dense sequences $\Bf$ follows from Proposition \ref{Proposition Change of Basis}.
\end{proof}

\begin{remark}\label{Remark Max Tensor/Full Free Product Mixed Morphism}
    One can slightly generalize Theorem \ref{Theorem Max Tensor Free Product Borel} so that the maximal tensor product has a Borel implementation on mixed morphism spaces: if $D_0,D_1,E_0,E_1$ are all separable C*-algebras with corresponding indexings $\Phi_{D_i}: X_i \to \mathcal{I}(D_i)$ and $\Phi_{E_i}: Y_i\to \mathcal{I}(E_i)$ and $\mathbf{d}_0 \in D_0^\mathbb{N}, \mathbf{d}_1 \in D_1^\mathbb{N}$ and $\mathbf{f} \in (D_0 \otimes_{\mathrm{max}} E_0)^\mathbb{N}$ are dense sequences, then a straightforward modification of the above proof produces a Borel map
    \[
    \widehat{\otimes}_{\mathrm{max}} \colon  \operatorname{Hom}(\Phi_{D_0}, \Phi_{E_0}; \mathbf{d}_0) \times \operatorname{Hom}(\Phi_{D_1}, \Phi_{E_1}; \mathbf{d}_1) \longrightarrow \operatorname{Hom}(\Phi_{D_0 \otimes_{\mathrm{max}} D_1}, \Phi_{E_0 \otimes_{\mathrm{max}} E_1}; \mathbf{f})
    \]
    implementing the maximal tensor product. The analogous generalization also holds for the full free product, as well as the functor $q$ discussed below in Theorem \ref{Thm q Functor Borel}.
\end{remark}

\begin{lemma}\label{Lemma Inclusion Borel}
    Let $\Phi_D$ be a strict $X$-indexing of $\I(D)$ and let $\Phi_E$ be a $Y$-indexing of $\I(E)$. Suppose $\pi:D \twoheadrightarrow E$ is a surjection. Then, for any dense $\Bd \in D^\bN, \Be \in E^\bN$, the inclusion functor
    \[
        \iota:\sC^\ast(\Phi_E) \to \sC^\ast(\Phi_D)
    \]
    is Borel in the parametrizations $(\mathtt{Param}(\Phi_E;\Be),\mathtt{Param}(\Phi_D;\Bd))$. Moreover, a Borel implementation can be chosen with object map
    \[
        \alpha:Y \to X \quad\text{given by}\quad \eta \mapsto \Phi_D^{-1}(\pi^{-1}(\Phi_E(\eta)))
    \]
    and family of isomorphisms $(\rho_\eta)_{\eta \in Y}$, where
    \begin{align*}
        \rho_\eta:D/\Phi_D(\alpha(\eta)) &\longrightarrow  E/\Phi_E(\eta) \\
         d + \Phi_D(\alpha(\eta)) &\longmapsto \pi(d) + \Phi_E(\eta)
    \end{align*}
    is the canonical isomorphism induced by $\pi$.
\end{lemma}
\begin{proof}
    Since $\Phi_D$ is strict, the map $\alpha$ is Borel by Lemma \ref{Lemma Surjection Pullback}. Note that the inclusion functor is well-defined, since $E/\Phi_E(\eta) \cong D/\Phi_D(\alpha(\eta))$ for every $\eta \in Y$. Since $\Bd$ is dense, so is $\pi(\Bd) \coloneqq (\pi(d_n))_{n \ge 0}$. By Proposition \ref{Proposition Change of Basis}, it suffices to prove the result for $\Be = \pi(\Bd)$. As in the proof of Theorem \ref{thm equivalent parametrization morphisms main}, fix a Borel right inverse $\sigma:E \to D$ of $\pi$. Given $\fu = (\eta_0,\eta_1,\Bu) \in \Hom(\Phi_E,\Phi_E;\pi(\Bd))$, define
    \[
        S(\fu) \coloneqq (\alpha(\eta_0),\alpha(\eta_1),(\sigma(u_n))_{n \ge 0}).
    \]
    For every $n \ge 0$, we have
    \begin{align*}
        \rho_{\eta_1}(\sigma(u_n) + \Phi_D(\alpha(\eta_1))) &= \pi(\sigma(u_n)) + \Phi_E(\eta_1) \\
        &= u_n + \Phi_E(\eta_1) \\
        &= \Te_\fu(\pi(d_n) + \Phi_E(\eta_0)) \\
        &= \Te_\fu \circ \rho_{\eta_0}(d_n + \Phi_D(\alpha(\eta_0))).
    \end{align*}
    Thus $S(\fu) \in \Hom(\Phi_D,\Phi_D;\Bd)$ and, since $\Bd$ is dense,
    \[
        \Te_\fu \circ \rho_{\eta_0} = \rho_{\eta_1} \circ \Te_{S(\fu)}.
    \]
    Hence the map
    \[
        S:\Hom(\Phi_E,\Phi_E;\pi(\Bd)) \to \Hom(\Phi_D,\Phi_D;\Bd)
    \]
    is Borel and satisfies the compatibility condition of Definition \ref{Definition Borel parametrization of category}. Consequently, $(\alpha,S,(\rho_\eta)_{\eta \in Y})$ is a Borel implementation of $\iota$.
\end{proof}

We can now prove Theorem \ref{Main Theorem 1}.

\begin{corollary}\label{Corollary Max Tensor Free Product Borel}
    Let $U$ be surjectively universal, and suppose $\Phi_U$ is a strict $X$-indexing of $\I(U)$. Let $\mathsf{F}$ be any of the following bifunctors on $\Csep$:
    \begin{enumerate}
    \item the maximal tensor product, and
    \item the non-unital full free product.
    \end{enumerate}
    Then for any dense $\Bu_0, \Bu_1,\Bu_2 \in U^\bN$, the bifunctor 
    \[
    \sF: \Csep \times \Csep \to \Csep
    \]
    is Borel in the parametrizations $(\mathtt{Param}(\Phi_U; \Bu_0) \times \mathtt{Param}(\Phi_U; \Bu_1),\mathtt{Param}(\Phi_U; \Bu_2))$.
\end{corollary}
\begin{proof}

Fix a dense sequence $\Bv \in (\sF(U,U))^\bN$. By Theorem \ref{Theorem Max Tensor Free Product Borel}, the corestriction 
$$\sF^{(\Phi_U,\Phi_U)}: \Csep \times \Csep \to \sC^\ast(\Phi_{\sF(U,U)})$$
is Borel in the parametrizations $((\mathtt{Param}(\Phi_U;\Bu_0),\mathtt{Param}(\Phi_U;\Bu_1)), \mathtt{Param}(\Phi_{\sF(U,U)};\Bv))$. Since $U$ is surjectively universal, $U$ surjects onto $\sF(U,U)$, so Lemma \ref{Lemma Inclusion Borel} shows that the inclusion functor 
$$\iota:\sC^\ast(\Phi_{\sF(U,U)})\to\Csep$$
is Borel in the parametrizations $(\mathtt{Param}(\Phi_{\sF(U,U)};\Bv), \mathtt{Param}(\Phi_U;\Bu_2))$. Hence their composition $\sF = \iota \circ \sF^{(\Phi_U,\Phi_U)}$ is Borel in the parametrizations $(\mathtt{Param}(\Phi_U; \Bu_0) \times \mathtt{Param}(\Phi_U; \Bu_1),\mathtt{Param}(\Phi_U; \Bu_2))$.
\end{proof}

The same proof works for any $D$ and any strict $X$-indexing $\Phi_D$ of $\I(D)$ such that $D$ surjects onto $\sF(D,D)$, with $\Csep$ replaced by $\sC^\ast(\Phi_D)$.

\nparagraph{The functor $q$.}\label{Paragraph the functor q}
Given a C*-algebra $A$, define $QA \coloneqq A \ast A$ to be the non-unital full free product, and let $\iota_0^A,\iota_1^A:A \to QA$ denote the canonical inclusions. Given $\ast$-homomorphisms $\phi,\psi:A \to B$, the universal property gives a unique $\ast$-homomorphism $Q(\phi,\psi):QA \to B$ such that the diagram
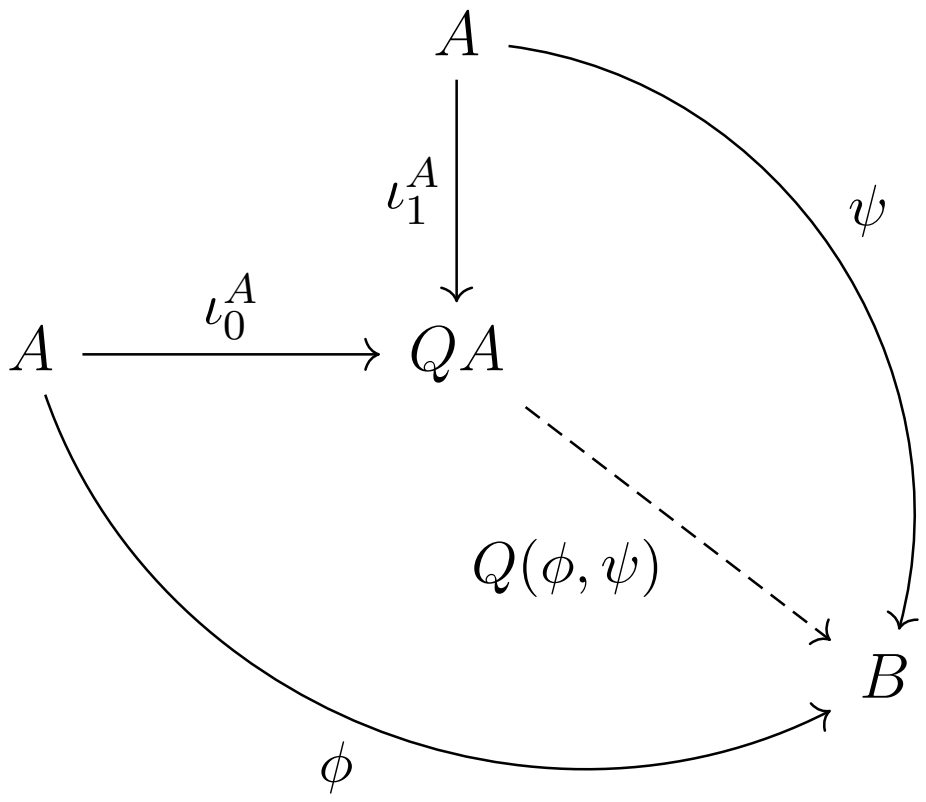
\[
    \begin{tikzcd}
 &  & A \arrow[rrdddd, "\psi", bend left=49] \arrow[dd, "\iota_1^A"'] &  &   \\
 &  & &  &   \\
A \arrow[rrrrdd, "\phi"', bend right=49] \arrow[rr, "\iota_0^A"] &  & QA \arrow[rrdd, "{Q(\phi,\psi)}"', dashed]   &  &   \\
 &  & &  &   \\
 &  & &  & B
\end{tikzcd}
\]
commutes. We define $\mu_A \coloneqq Q(\id_A,\id_A):QA \to A$ and $qA \coloneqq \ker\mu_A$. For $a \in A$, write $q^A(a) \coloneqq \iota_0^A(a)-\iota_1^A(a)$.
Then $qA$ is the closed ideal of $QA$ generated by $\{q^A(a):a\in A\}$. More precisely, as shown in \cite[Section 1]{cuntz-1987-new-look-kktheory}, the algebra $qA$ is generated by elements of the form
\[
    \iota_0^A(a_0)q^A(a_1)\cdots q^A(a_n)
    \qand
    q^A(a_1)\cdots q^A(a_n),
\]
where $n \ge 1$ and $a_0,\ldots,a_n \in A$. Given a $\ast$-homomorphism $\phi:A \to B$, let $Q\phi:QA \to QB$ denote the $\ast$-homomorphism induced by $\phi$ on both copies of $A$, i.e. $Q\phi = \phi \ast \phi$. Then
\[
    Q\phi\circ\iota_i^A = \iota_i^B\circ\phi
    \quad\text{for }i=0,1,
    \qand
    \mu_B\circ Q\phi = \phi\circ\mu_A.
\]
In particular, $Q\phi(qA)\subseteq qB$, and hence $Q\phi$ restricts to a $\ast$-homomorphism
\[
    q\phi \coloneqq (Q\phi)|_{qA}:qA \to qB.
\]
On generators, $q\phi$ acts by
\begin{equation}\label{eqn q equation}
    (q\phi)(\iota_0^A(a_0)q^A(a_1)\cdots q^A(a_n))
    =
    \iota_0^B(\phi(a_0))q^B(\phi(a_1))\cdots q^B(\phi(a_n))
\end{equation}
and
\[
    (q\phi)(q^A(a_1)\cdots q^A(a_n))
    =
    q^B(\phi(a_1))\cdots q^B(\phi(a_n)).
\]
Clearly $q$ is functorial. Now, let $\Phi_D:X \to \I(D)$ be an $X$-indexing of $\I(D)$. For every $\xi \in X$, we have
\[
    Q(q_\xi^D)=q_\xi^D\ast q_\xi^D
    \qand
    q(q_\xi^D)=Q(q_\xi^D)|_{qD}.
\]
Consequently,
\begin{equation}\label{eqn q Induced Kernel}
    \begin{aligned}
        \Phi_{qD}(\xi)
        &= \ker q(q_\xi^D) \\
        &= qD\cap\ker(q_\xi^D\ast q_\xi^D) \\
        &= qD\cap\left\langle
        \iota_0^D(\Phi_D(\xi)) \cup \iota_1^D(\Phi_D(\xi))
        \right\rangle,
    \end{aligned}
\end{equation}
where the ideal in the last expression is generated inside $QD$.

The functor $q$ will be crucial in defining the KK-groups and the Kasparov product. We now show that it is Borel in the appropriate parametrizations.

\begin{theorem}\label{Thm q Functor Borel}
    Let $\Phi_D$ be an $X$-indexing of $\I(D)$. Then the canonically induced indexing $\Phi_{qD}$ is Borel, and $q(q_\xi^D)$ is surjective for every $\xi \in X$. Consequently, the functor $q$ restricts to a functor $q:\sC^\ast(\Phi_D) \to \sC^\ast(\Phi_{qD})$ which is Borel in the parametrizations $(\mathtt{Param}(\Phi_D;\Bd),\mathtt{Param}(\Phi_{qD};\Be))$ for any dense sequences $\Bd \in D^\bN$ and $\Be \in (qD)^\bN$. Moreover, a Borel implementation can be chosen with object map $\id_X$ and family of isomorphisms given by the canonical quotient isomorphisms $(\rho_\xi^q)_{\xi \in X}$.

    In particular, if $U$ is surjectively universal and $\Phi_U$ is a strict $X$-indexing of $\I(U)$, then $q:\Csep \to \Csep$ is Borel in the parametrizations $(\mathtt{Param}(\Phi_U;\Bu),\mathtt{Param}(\Phi_U;\Bu'))$ for any dense sequences $\Bu,\Bu' \in U^\bN$.
\end{theorem}

\begin{proof}
    We first show that $\Phi_{qD}$ is Borel. For each $\xi \in X$, define
    \[
        J_\xi \coloneqq \ker Q(q_\xi^D) = \ker(q_\xi^D \ast q_\xi^D) \in \I(QD).
    \]
    By Theorem \ref{Theorem Max Tensor Free Product Borel}, the map
$\Phi_{D\ast D}:X\times X \to \I(QD)$ is Borel. Since
$J_\xi=\Phi_{D\ast D}(\xi,\xi)$ and the diagonal map
$\xi\mapsto(\xi,\xi)$ is Borel, the map $\xi\mapsto J_\xi$
is Borel. Furthermore, by the definition of $q(q_\xi^D)$,
we have
    \[
        \Phi_{qD}(\xi) = \ker q(q_\xi^D) = J_\xi \cap qD.
    \]
    Fix a dense sequence $(a_m)_{m \ge 0}$ in $qD$. By Castaing's selection theorem (Theorem \ref{Thm Castaing's Selection Theorem}), let $s_n:X \to QD$, $n \ge 0$, be Borel such that $\{s_n(\xi):n \ge 0\}$ is dense in $J_\xi$ for every $\xi \in X$. Since $J_\xi$ and $qD$ are closed ideals of $QD$, we have
    \[
        J_\xi \cap qD = \cl\spn\{a_m s_n(\xi):m,n \ge 0\}.
    \]
    Thus $\Phi_{qD}$ is Borel by Lemma \ref{Lemma Span Ideal Borel}. Next, since $qD$ is generated by the elements $q^D(a)$ and $\iota_0^D(a)q^D(b)$, and since $q(q_\xi^D)$ maps these elements to the corresponding generators of $q(D/\Phi_D(\xi))$, the map $q(q_\xi^D)$ is surjective for every $\xi \in X$. Hence the canonical quotient isomorphisms $\rho_\xi^q$ are well-defined, and the object map of the desired Borel implementation is $\id_X$.

    We now construct the morphism map. By Proposition \ref{Proposition Change of Basis}, we need only show the result holds for one dense sequence $\Be$. Writing $\Bd=(d_n)_{n \ge 0}$, let $\Be=(e_n)_{n \ge 0}$ be an enumeration of all noncommutative $\bQ[i]$-$\ast$-polynomials with zero constant term in the elements
    \[
        q^D(d_i) \qand \iota_0^D(d_i)q^D(d_j), \qquad i,j \ge 0.
    \]
    Then $\Be$ is dense in $qD$. For each $n \ge 0$, fix such a polynomial expression for $e_n$. Given $\fu=(\xi_0,\xi_1,\Bu) \in \Hom(\Phi_D,\Phi_D;\Bd)$, define $w_n(\fu) \in qD$ by replacing each occurrence of $d_i$ in the expression for $e_n$ by $u_i$. Then the map $\fu \mapsto \Bw(\fu)=(w_n(\fu))_{n \ge 0}$ is Borel. By the definition of $\rho_\xi^q$ and the action of $q$ on generators, we have
    \[
        q(\Te_\fu) \circ \rho_{\xi_0}^q \bigl(e_n+\Phi_{qD}(\xi_0)\bigr) = \rho_{\xi_1}^q \bigl(w_n(\fu)+\Phi_{qD}(\xi_1)\bigr).
    \]
    Since $(\rho_{\xi_1}^q)^{-1} \circ q(\Te_\fu) \circ \rho_{\xi_0}^q$ is a $\ast$-homomorphism, it follows that $(\xi_0,\xi_1,\Bw(\fu)) \in \Hom(\Phi_{qD},\Phi_{qD};\Be)$. Thus we may define the Borel map
    \begin{align*}
        \wt q_{\Hom}:\Hom(\Phi_D,\Phi_D;\Bd) &\longrightarrow  \Hom(\Phi_{qD},\Phi_{qD};\Be) \\
        \fu &\longmapsto (\xi_0,\xi_1,\Bw(\fu)).
    \end{align*}
    Since $\Be$ is dense, the preceding calculation shows that
    \[
        \rho_{\xi_1}^q \circ \Te_{\wt q_{\Hom}(\fu)}
        =
        q(\Te_\fu) \circ \rho_{\xi_0}^q.
    \]
    Hence $(\id_X,\wt q_{\Hom},(\rho_\xi^q)_{\xi \in X})$ is a Borel implementation of $q$.
    
    Lastly, suppose $U$ is surjectively universal and $\Phi_U$ is strict. Since $U$ surjects onto $qU$, Lemma \ref{Lemma Inclusion Borel} shows that the inclusion functor $\iota:\sC^\ast(\Phi_{qU}) \to \Csep$ is Borel in the appropriate parametrizations. Hence the functor $q:\Csep \to \Csep$ is Borel as it is the composition of two Borel functors.
\end{proof}

Lastly, we show that the operations of pre-composition and post-composition by $\ast$-homomorphisms are Borel, provided the $\ast$-homomorphisms respect the ideal-indexed structure.

\begin{theorem}\label{Theorem Pre/Post Composition Borel}
    Let $\Phi_{D_i}$ be an $X$-indexing of $\I(D_i), i=0,1$, and $\Phi_{E_i}$ be a $Y$-indexing of $\I(E_i), i=0,1$. Suppose we have $\ast$-homomorphisms
    \[
    \phi:D_1 \to D_0 \qand \psi: E_0 \to E_1
    \]
    and for each $\xi \in X, \eta \in Y$ we have $\ast$-homomorphisms
    \[
    \phi_\xi: D_1/\Phi_{D_1}(\xi) \to D_0/\Phi_{D_0}(\xi) \qand \psi_\eta: E_0/\Phi_{E_0}(\eta) \to E_1/\Phi_{E_1}(\eta)
    \]
    such that the following diagrams commute:
\[
    \begin{tikzcd}
D_1 \arrow[r, "\phi"] \arrow[d]    & D_0 \arrow[d]   \\
D_1/\Phi_{D_1}(\xi) \arrow[r, "\phi_\xi"'] & D_0/\Phi_{D_0}(\xi)
\end{tikzcd} \qand \begin{tikzcd}
E_0 \arrow[r, "\psi"] \arrow[d]  & E_1 \arrow[d]    \\
E_0/\Phi_{E_0}(\eta) \arrow[r, "\psi_\eta"'] & E_1/\Phi_{E_1}(\eta).
\end{tikzcd}
\]
Then for any dense $\Bd \in D_0^\bN, \Bd' \in D_1^\bN$, there exists a Borel map
\[
    \psi_\ast \circ  \phi^\ast: \Hom(\Phi_{D_0}, \Phi_{E_0}; \Bd) \to \Hom(\Phi_{D_1}, \Phi_{E_1}; \Bd')
\]
such that 
\[
    \Te_{(\psi_\ast \circ \phi^\ast)(\fu)} = \psi_\eta \circ \Te_\fu \circ \phi_\xi \quad \FORAL \fu = (\xi,\eta,\Bu) \in \Hom(\Phi_{D_0},\Phi_{E_0};\Bd).
\]
\end{theorem}
\begin{proof}
    As usual, by Proposition \ref{Proposition Change of Basis}, we only need to show the result holds for some dense sequences $\Bd,\Bd'$. Let $\Bd' = (d_n')_{n \ge 0} \in D_1^\bN$ be dense, and let $(\de_n)_{n \ge 0} \in D_0^\bN$ be dense. Define
    \[
    d_{2n} = \phi(d_n') \qand d_{2n+1} = \de_n \tag*{\ensuremath{(n \ge 0)}}.
    \]
        Thus $\Bd = (d_n)_{n \ge 0}$ is dense. Given $\fu = (\xi,\eta,\Bu) \in \Hom(\Phi_{D_0},\Phi_{E_0};\Bd)$, define $w_n(\fu) = \psi(u_{2n})$. Then for any $n\ge 0$ we have
    \begin{align*}
    w_n(\fu) + \Phi_{E_1}(\eta) &= \psi(u_{2n}) + \Phi_{E_1}(\eta) \\
    &= \psi_\eta(u_{2n} + \Phi_{E_0}(\eta)) \\
    &= \psi_\eta \circ \Te_\fu(d_{2n} + \Phi_{D_0}(\xi)) \\
    &= \psi_\eta \circ \Te_\fu (\phi(d_n') + \Phi_{D_0}(\xi))\\
    &= \psi_\eta \circ \Te_\fu \circ \phi_\xi(d_n' + \Phi_{D_1}(\xi)).
    \end{align*}
    Thus $(\xi,\eta, (w_n(\fu))_{n \ge 0}) \in \Hom(\Phi_{D_1},\Phi_{E_1}; \Bd')$ and the function
    \[
    \psi_\ast \circ  \phi^\ast: \Hom(\Phi_{D_0}, \Phi_{E_0}; \Bd) \to \Hom(\Phi_{D_1}, \Phi_{E_1}; \Bd')
    \]
    \[
    (\psi_\ast \circ \phi^\ast)(\fu) = (\xi,\eta, (w_n(\fu))_{n \ge 0})
    \]
    is Borel and satisfies 
    \[
    \Te_{(\psi_\ast \circ \phi^\ast)(\fu)} = \psi_\eta \circ \Te_\fu \circ \phi_\xi.
\]
This completes the proof.
\end{proof}

\section{Cuntz' construction of the Kasparov product}\label{Section KK-Theory and a Construction of the Kasparov Product}

This section is an exposition of Cuntz' quasihomomorphism picture of $KK$ and the construction of the Kasparov product in this picture.

\medskip


As discussed in the introduction, the picture of $\mathsf{KK}$ we choose to use in this paper is  Cuntz' quasihomomorphism picture. The Kasparov product is particularly nice to describe in this picture, and plays nicely with the tools built up in Sections \ref{Section Parametrizations of C*-Algebras: Morphisms} and \ref{Section Borel Functors}.

Recall the functor $q$ defined in Paragraph \ref{Paragraph the functor q}. Being a functor, if we are given a $\ast$-homomorphism $\rho: A \to B$, we get a $\ast$-homomorphism $q\rho: qA \to qB$. On generators, $q\rho$ acts by
\begin{equation*}
    \iota_0^A(a_0) q^A(a_1) \cdots q^A(a_n) \mapsto \iota_0^B\bigl(\rho(a_0)\bigr) q^B\bigl(\rho(a_1)\bigr) \cdots q^B\bigl(\rho(a_n)\bigr)
\end{equation*}
and
\begin{equation*}
    q^A(a_1) \cdots q^A(a_n) \mapsto q^B\bigl(\rho(a_1)\bigr) \cdots q^B\bigl(\rho(a_n)\bigr)
\end{equation*}

\begin{definition}
    Let $A,B$ be C*-algebras. We say two $\ast$-homomorphisms $\rho,\gamma: A \to B$ are {\it homotopic}, written $\rho \sim_h \gamma$, if there exists a point-norm continuous path $\te_t: A \to B, 0 \le t \le 1$ of $\ast$-homomorphisms such that $\te_0 = \rho, \te_1 = \gamma$. We denote the set of all $\ast$-homomorphisms $A \to B$, modulo homotopy, by $[A,B]$. Lastly, we define 
    $$KK(A,B) \coloneqq [qA, B \otimes \mathcal K].$$
\end{definition}

$KK(A,B)$ has a natural abelian group structure given as follows: fix some $\ast$-isomorphism $\chi: M_2 \otimes \mathcal K \to \mathcal K$, and then given $\rho,\gamma: qA \to B \otimes \mathcal K$ define 
$$[\rho] + [\gamma] \coloneqq \left[ (\id_B \otimes \chi) \circ \begin{pmatrix} \rho & 0 \\ 0 & \gamma \end{pmatrix}\right].$$
It is routine to check that this addition does not depend on the choice of isomorphism $\chi$, and that with this addition $[qA,B\otimes \K]$ is an abelian group with zero element $[0]$. See, for instance, \cite[Proposition 1.4]{cuntz-1987-new-look-kktheory}.

\medskip

Next, we give an overview of Cuntz' construction of the Kasparov product \cite[Corollary 1.9]{cuntz-1987-new-look-kktheory}. 
As is almost always the case when dealing with a concrete picture of $KK$, the Kasparov product in Cuntz' picture is constructed at the level of representatives rather than purely at the level of $KK(A,B)$. In other words, we construct a function
$$\boxtimes: \Hom(qA,B\otimes \K) \times \Hom(qB, C \otimes \K) \to \Hom(qA, C \otimes \K)$$
 and then, given $x \in KK(A,B), y \in KK(B,C)$, we pick representatives $\rho: qA \to B \otimes \K, \gamma: qB \to C \otimes \K$ of $x,y$ respectively, and define the Kasparov product of $x$ and $y$ to be
$$x \times y = [\rho] \times [\gamma] \coloneqq [\rho \boxtimes \gamma] \in KK(A,C)$$
where $\rho \boxtimes \gamma \coloneqq \boxtimes (\rho,\gamma)$.
The idea behind the construction of $\boxtimes$ is the following: we start with $\rho: qA \to B \otimes \K, \gamma: qB \to C \otimes \K$, we apply various functors to $\rho$ to obtain a map $qA \to M_2(q(B \otimes \K))$, then we apply various functors to $\gamma$ to obtain a map $M_2(q(B \otimes \K)) \to C \otimes \K$, and lastly we compose the two maps to get a map $qA \to M_2(q(B \otimes\K)) \to C \otimes \K$. 

We start with $\rho$. Applying the functor $q$ gives the map
$$q\rho: q^2 A \to q(B \otimes \K).$$ 
Applying the functor $M_2$ then gives 
$$M_2(q \rho): M_2(q^2A) \to M_2\bigl(q(B \otimes \K)\bigr).$$
Next, we wish to precompose with a certain map $\varphi_A: qA \to M_2(q^2A)$ introduced by Cuntz. Consider the map $Q(\mathrm{id}_{qA},0): Q(qA) \to qA$. We denote the restriction of this map to $q^2A$ by $p_A \coloneqq Q(\mathrm{id}_{qA},0) \vert_{q^2A}$. If $B$ is another C*-algebra and $\psi:A \to B$ is a $\ast$-homomorphism, then it induces a $\ast$-homomorphism into the top left corner of $M_2(B)$, which we shall denote as $\psi \oplus 0$. In particular, $\mathrm{id} \oplus 0$ denotes the inclusion into the top left corner.
\begin{theorem}[{\cite[Theorem 1.6]{cuntz-1987-new-look-kktheory}}]\label{Cuntz Theorem 1.6}
    Let $A$ be separable. Then there exists a $\ast$-homomorphism $\varphi_A:qA \to M_2(q^2 A)$ such that 
    \begin{enumerate}[label=(\arabic*)]
    \item $M_2(p_A) \circ \varphi_A$ is homotopic to $\mathrm{id}_{qA} \oplus 0$, and
    \item $\varphi_A \circ p_A$ is homotopic to the upper-left corner embedding $\mathrm{id}_{q^2A} \oplus 0$.
\end{enumerate}
\end{theorem}
We can then precompose $M_2(q\rho)$ by the map $\varphi_A$ to get 
$$M_2(q\rho) \circ \varphi_A: qA \to M_2(q(B \otimes \K)).$$
On the $\gamma$ side, we can first apply the functor $- \otimes \id_\K$ to get 
$$\gamma \otimes \id_\K: qB \otimes \K \to C \otimes \K \otimes \K.$$
Next, note that we have a natural map $\vartheta_B: q(B \otimes \K) \to qB \otimes \K$. Indeed, let $\iota_j^B: B \to QB$ be the canonical inclusions and consider the maps $\iota_j^B \otimes \mathrm{id}_\mathcal{K}: B \otimes \mathcal{K} \to QB \otimes \mathcal{K}$. By the universal property of $Q$, these two maps induce a $\ast$-homomorphism $\Psi_B: Q(B \otimes \mathcal{K}) \to QB \otimes \mathcal{K}$. This restricts to a map $\vartheta_B \coloneqq (\Psi_B) \vert_{q(B \otimes \mathcal{K})}: q(B \otimes \mathcal{K}) \to qB \otimes \mathcal{K}$ which acts on generators as 
\[
\vartheta_B(q^{B \otimes \mathcal{K}}(b_1 \otimes k_1) \cdots q^{B \otimes \mathcal{K}}(b_n \otimes k_n)) = q^B(b_1) \cdots q^B(b_n) \otimes k_1 \cdots k_n
\]
and
\[
\vartheta_B(\iota_0^{B \otimes \mathcal{K}}(b_0 \otimes k_0) q^{B \otimes \mathcal{K}}(b_1 \otimes k_1) \cdots q^{B \otimes \mathcal{K}}(b_n \otimes k_n)) = \iota_0^B(b_0) q^B(b_1) \cdots q^B(b_n) \otimes k_0 \cdots k_n
\]
where $q^A(a) = \iota_0^A(a) - \iota_1^A(a)$.
We can then precompose $\gamma \otimes \id_\K$ with $\vartheta_B$ to obtain
$$(\gamma \otimes \id_\K) \circ \vartheta_B: q(B \otimes \K) \to C \otimes \K \otimes \K.$$
Next, apply the functor $M_2$ to get
$$M_2((\gamma \otimes \id_\K) \circ \vartheta_B): M_2(q(B \otimes \K)) \to M_2(C \otimes \K \otimes \K).$$
Lastly, fix a $\ast$-isomorphism
\begin{equation*}\kappa: \K \otimes \K \otimes M_2 \to \K.\end{equation*}
After identifying
\begin{equation*}M_2(C \otimes \K \otimes \K)\cong C \otimes \K \otimes \K \otimes M_2,\end{equation*}
postcompose with $\id_C \otimes \kappa$ to get
\begin{equation*}
    (\id_C \otimes \kappa) \circ
    M_2\bigl((\gamma \otimes \id_\K) \circ \vartheta_B\bigr):
    M_2\bigl(q(B \otimes \K)\bigr) \to C \otimes \K.
\end{equation*}
Then we define $\gamma \boxtimes \rho$ to be the composition of these two maps:
\begin{equation*}
    \gamma \boxtimes \rho =
    (\id_C\otimes \kappa)
    \circ M_2\bigl((\gamma \otimes \id_\K) \circ \vartheta_B\bigr)
    \circ M_2(q\rho)
    \circ \varphi_A.
\end{equation*}
See Figure \ref{figure Kasparov Product} for a pictorial description.

One important observation is that {\it any} choice of $\varphi_A$ satisfying the necessary homotopy conditions will induce the Kasparov product via the construction in Figure \ref{figure Kasparov Product}. To make this more precise, we have the following theorem, which was essentially proved in \cite[Corollary 1.7(c)]{cuntz-1987-new-look-kktheory}.

\begin{theorem}\label{Theorem Cuntz varphi_A Kasparov product}
    Let $A,B,C$ be separable C*-algebras. Let $\varphi_A: qA \to M_2(q^2A)$ be any $\ast$-homomorphism such that 
    \begin{enumerate}[label=(\arabic*)]
    \item $M_2(p_A) \circ \varphi_A$ is homotopic to $\mathrm{id}_{qA} \oplus 0$, and
    \item $\varphi_A \circ p_A$ is homotopic to $\mathrm{id}_{q^2A} \oplus 0$.
\end{enumerate}
Then the construction in Figure \ref{figure Kasparov Product} induces the Kasparov product.
That is, the operation
\begin{equation*}
    KK(A,B) \times KK(B,C) \to KK(A,C)
\end{equation*}
given by
\begin{equation*}
    ([\rho], [\gamma]) \mapsto \left[\bigl((\id_C \otimes \kappa) \circ M_2\bigl((\gamma \otimes \id_\K) \circ \vartheta_B\bigr)\bigr) \circ \bigl(M_2(q\rho) \circ \varphi_A\bigr) \right]
\end{equation*}
is equal to the Kasparov product.
\end{theorem}

\par

\ifdim\pagegoal=\maxdimen
    \setlength{\kasparovavailable}{\textheight}
\else
    \setlength{\kasparovavailable}{
        \dimexpr\pagegoal-\pagetotal\relax
    }
\fi

\setlength{\kasparovavailable}{
    \dimexpr\kasparovavailable
        -2\intextsep
        -\abovecaptionskip
        -\belowcaptionskip
        -2\baselineskip
    \relax
}

\begin{lrbox}{\kasparovdiagram}
    \begin{adjustbox}{max width=\linewidth}
        \(\displaystyle
\begin{tikzcd}[
    column sep={2.2cm,between origins},
    row sep=1.2em
]
    &   &  &[1cm] qB \arrow[rr, "\gamma"]  &[1cm]  &[1cm] C \otimes \K  \\
    &   &  &    & {} \arrow[d, Rightarrow, maps to]    &\\
    &   &  &    & {}&\\
qA \arrow[rr, "\rho"]
    &   & B \otimes \K
    & qB \otimes \K \arrow[rr, "\gamma \otimes \id_\K"]
    &[3cm]  &[3cm] C \otimes \K \otimes \K \\
    & {} \arrow[d, Rightarrow, maps to]    &  &    & {} \arrow[d, Rightarrow, maps to]    &\\
    & {}&  &    & {}&\\
q^2 A \arrow[rr, "q\rho"]
    &   & q(B \otimes \K)
    & q(B \otimes \K) \arrow[rr, "(\gamma \otimes \id_\K) \circ \vartheta_B"]
    &[3cm]  &[3cm] C \otimes \K \otimes \K \\
    & {} \arrow[d, Rightarrow, maps to]    &  &    & {} \arrow[d, Rightarrow, maps to]    &\\
    & {}&  &    & {}&\\
M_2(q^2 A) \arrow[rr, "M_2(q\rho)"]
    &   & M_2\bigl(q (B \otimes \K)\bigr)
    & M_2\bigl(q(B \otimes \K)\bigr) \arrow[rr, "M_2\bigl((\gamma \otimes \id_\K) \circ \vartheta_B\bigr)"{yshift=1mm}]
    &[3cm]  &[3cm] M_2 (C\otimes \K \otimes \K) \\
    & {} \arrow[d, Rightarrow, maps to]    &  &    & {} \arrow[d, Rightarrow, maps to]    &\\
    & {}&  &    & {}&\\
qA \arrow[rr, "M_2(q\rho) \circ \varphi_A"]
    &   & M_2\bigl(q(B \otimes \K)\bigr)
    & M_2\bigl(q(B \otimes \K)\bigr) \arrow[rr,
        "{(\id_C \otimes \kappa) \circ M_2\bigl((\gamma \otimes \id_\K) \circ \vartheta_B\bigr)}"{yshift=1mm}
      ]
    &[3cm]  &[3cm] |[xshift=6mm]| C \otimes \K  \\
    & {} \arrow[rddd, Rightarrow, maps to] &  &    & {} \arrow[lddd, Rightarrow, maps to] &\\
    &   &  &    &   &\\
    &   &  {}    & |[xshift=2cm]| {} &   &\\
    &   & |[xshift=1cm]| qA \arrow[r, "\gamma \boxtimes \rho"]
    & |[xshift=1cm]| C \otimes \K &   &
\end{tikzcd}
        \)
    \end{adjustbox}
\end{lrbox}

\setlength{\kasparovheight}{
    \dimexpr\ht\kasparovdiagram+\dp\kasparovdiagram\relax
}

\begin{figure}[!htbp]
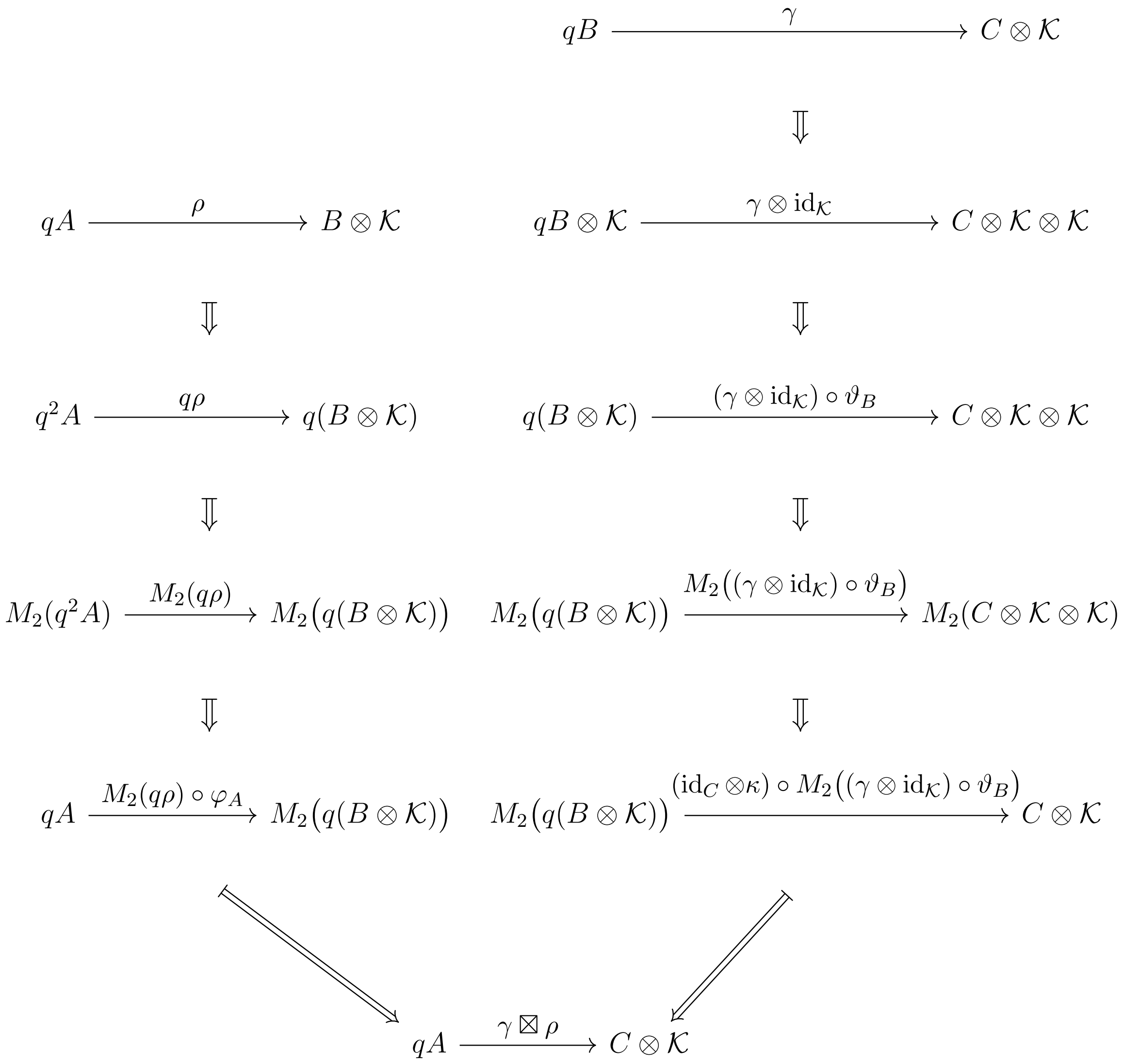

    \centering

    \ifdim\kasparovavailable<.85\kasparovheight
        \usebox{\kasparovdiagram}
    \else
        \adjustbox{max totalheight=\kasparovavailable}{
            \usebox{\kasparovdiagram}
        }
    \fi

    \caption{The construction of the Kasparov product
        (on representatives).}
    \label{figure Kasparov Product}
\end{figure}

\section{The Kasparov product is Borel}\label{Section The Kasparov Product is Borel}

In this section we prove that the Kasparov product is Borel in the appropriate parametrizations. We begin by briefly reviewing actions of topological spaces on C*-algebras; see \cite[Section 10]{gabe-2024-classification-O_infty-stable-algebras} and \cite{meyer-2009-calgebras-topological-spaces-bootstrap} for a comprehensive treatment. 
This framework will allow us to apply results of Cuntz and Gabe, in the special case of the primitive ideal-space of $D$ acting canonically on $D$, to construct the homomorphism $\varphi_A$ appearing in Figure \ref{figure Kasparov Product} in an ideal-compatible manner, obtaining Theorem \ref{Lemma Ideal-Compatible varphi}. This will allow us to Apply Theorem \ref{Theorem Pre/Post Composition Borel}. Combined with Borelness results established in Sections 2 and 3, this will yield Borelness of the Kasparov product.

\begin{definition}
    Let $\mathcal{X}$ be a topological space and let $D$ be a C*-algebra. An {\it $\mathcal{X}$-action on $D$} is an order-preserving map $\alpha: \mathcal{O}(\mathcal{X}) \to \mathcal{I}(D)$, where $\mathcal{O}(\mathcal{X})$ denotes the open subsets of $\mathcal{\mathcal{X}}$. We usually write $D(U)$ instead of $\alpha(U)$. 
If $D$ and $E$ are C*-algebras with an action of $\mathcal{X}$, a $\ast$-homomorphism $\psi: D \to E$ is called {\it $\mathcal{X}$-equivariant} if $\psi(D(U)) \subseteq E(U)$ for all $U \in \mathcal{O}(\mathcal{X})$. 
\end{definition}

\begin{example}
    Let $D$ be a C*-algebra. Let $\operatorname{Prim}(D)$ denote the set of primitive ideals of $D$, equipped with the Jacobson topology. Recall (see for instance \cite[Theorem 4.1.3]{pedersen-1979-calgebras-their-automorphism-groups}) that there is a canonical order isomorphism
    \[
    I_D: \mathcal{O}\bigl(\operatorname{Prim}(D)\bigr) \longrightarrow \mathcal{I}(D), \qquad 
    I_D(V) \coloneqq \bigcap_{P \in \operatorname{Prim}(D)\setminus V}P.
    \]
    This is called the {\it canonical tight action} on $D$.
\end{example}

\begin{remark}
    At first glance, an action of a topological space $\mathcal{X}$ on $D$ seems similar to the notion of an $X$-indexing $\Phi_D$ of $D$. Indeed, both definitions involve a map into $\mathcal{I}(D)$. However, there is generally no canonical Borel structure one can put on $\mathcal{O}(X)$ so that the action $\mathcal{O}(\mathcal{X}) \to \mathcal{I}(D)$ is Borel. By contrast, the indexing space $X$ is not equipped with an order, and no order-preservation is imposed on $\Phi_D$.
\end{remark}

\nparagraph{The Induced Action on $qD$ and $M_2(q^2D)$.} Let $\mathcal{X}$ be a topological space acting on a C*-algebra $D$. Then there is a natural $\mathcal{X}$-action on $qD$ as well given by $(qD)(U) \coloneqq \ker (q\pi_{D(U)})$ where $\pi_{D(U)}: D \to D/D(U)$ is the quotient map. We therefore get an action of $\mathcal{X}$ on $q^2D$ as well:
\[
(q^2D)(U) = \ker \bigl(q(\pi_{(qD)(U)}): q^2D \to q(qD/(qD)(U)) \bigr).
\]
Note that $q(\pi_{D(U)})$ induces an isomorphism $qD/((qD)(U)) = qD/\ker q\pi_{D(U)} \cong q(D/D(U))$  and so $(q^2D)(U)$ is equal to $\ker q^2 \pi_{D(U)}$.

The action of $\mathcal{X}$ on $D$ also induces an action of $\mathcal{X}$ on $M_2(D)$ by $M_2(D)(U) \coloneqq M_2(D(U))$. Combining all of these observations yields an action of $\mathcal{X}$ on $M_2(q^2D)$, given by 
\[
M_2(q^2 D)(U) \coloneqq M_2\bigl(\ker q^2 \pi_{D(U)}\bigr).
\]


\begin{theorem}[{\cite[Proposition 3.2.1 and discussion preceding Proposition 4.0.4]{cuntz-2024-generalized-homomorphisms-kk-extra}}] \label{thm Cuntz Gabe}
Let $\mathcal{X}$ be a topological space acting on a separable C*-algebra $D$. There exists an $\mathcal{X}$-equivariant $\ast$-homomorphism $\varphi_D: qD \to M_2(q^2 D)$ and point-norm continuous homotopies of $\mathcal{X}$-equivariant $\ast$-homomorphisms 
\[
\psi_t: qD \to M_2(qD), \quad \lambda_t: q^2D \to M_2(q^2D), \quad 0 \le t \le 1
\]
such that 
\begin{enumerate}
    \item $\psi_0 = \mathrm{id}_{qD} \oplus 0$ and $\psi_1 = M_2(p_D) \circ \varphi_D$;
    \item $\lambda_0 = \mathrm{id}_{q^2D} \oplus 0$ and $\lambda_1 = \varphi_D \circ p_D$.
\end{enumerate}
\end{theorem}

Comparing with Theorem \ref{Cuntz Theorem 1.6}, this is an $\mathcal{X}$-equivariant version where we also ensure the homotopies are $\mathcal{X}$-equivariant.

\begin{remark}\label{Rmk equivariant induced map and homotopy}
Suppose a topological space $\mathcal{X}$ acts on $D$ and $E$. Suppose $\psi: D \to E$ is $\mathcal{X}$-equivariant. Then since $\psi(D(U))  \subseteq E(U)$ for every open subset $U  \subseteq \mathcal{X}$, $\psi$ induces a $\ast$-homomorphism $\overline{\psi}: D/D(U) \to E/E(U)$. If the open set $U$ is relevant, we may write $\overline{\psi}^U$ to remove ambiguity. Note that if $(\psi_t)$ is a point-norm continuous homotopy of $\mathcal{X}$-equivariant $\ast$-homomorphisms from $\varphi$ to $\lambda$, then $(\overline{\psi_t})$ is a point-norm continuous homotopy of $\ast$-homomorphisms from $\overline{\varphi}$ to $\overline{\lambda}$.
\end{remark}

We can now prove our desired compatibility theorem.


\begin{theorem}\label{Lemma Ideal-Compatible varphi}
    Let $D$ be separable. There exists a $\ast$-homomorphism
    \begin{equation*}
    \varphi_D: qD \to M_2(q^2D)
    \end{equation*}
    with the following property: for any separable $E$ and surjective $\ast$-homomorphism $\pi: D \to E$, there exists 
    \begin{equation*}
    \varphi_E: qE \to M_2(q^2 E)
    \end{equation*}
    such that 
    \begin{enumerate}[label=(\arabic*)]
 \item $M_2(p_D) \circ \varphi_D \sim_h \mathrm{id}_{qD} \oplus 0$,
 \item $M_2(p_E) \circ \varphi_{E} \sim_h \mathrm{id}_{qE} \oplus 0$,
 \item $  \varphi_D \circ p_D \sim_h \mathrm{id}_{q^2D} \oplus 0$, and 
 \item $ \varphi_{E} \circ p_E \sim_h \mathrm{id}_{q^2E} \oplus 0$.
 \end{enumerate}
 Furthermore, the diagram
 \begin{equation}\label{Eqn varphi_A Commutative Diagram 1}
 \begin{tikzcd}
qD \arrow[r, "\varphi_D"] \arrow[d, "q\pi"'] & M_2(q^2 D) \arrow[d, "M_2(q^2 \pi)"] \\
qE \arrow[r, "\varphi_{E}"']   & M_2(q^2 E) 
\end{tikzcd}
 \end{equation}
 commutes.
\end{theorem}
\begin{proof}
    Let $\mathcal{X} = \operatorname{Prim}(D)$ act on $D$ via the canonical tight action. Given $I \in \mathcal{I}(D)$, let $U_I = \{P \in \operatorname{Prim}(D): I \nsubseteq P\} \in \mathcal{O}(\mathcal{X})$ so that $D(U_I) = I$. By Theorem \ref{thm Cuntz Gabe}, choose $\mathcal{X}$-equivariant $\varphi_D: qD \to M_2(q^2D)$ and point-norm continuous paths of $\mathcal{X}$-equivariant homotopies $\psi_t: qD \to M_2(qD) ,\lambda_t: q^2D \to M_2(q^2D), 0 \le t \le 1$, such that $\psi_0 = \mathrm{id}_{qD} \oplus 0, \psi_1 = M_2(p_D) \circ \varphi_D$ and $\lambda_0 = \mathrm{id}_{q^2D} \oplus 0, \lambda_1 = \varphi_D \circ p_D$. 

    Let $E$ be separable and let $\pi: D \to E$ be a surjective $\ast$-homomorphism. Let $I = \ker \pi$ and note that $
    (qD)(U_I) = \ker(q\pi)$, and $M_2(q^2D) (U_I) = \ker \bigl(M_2(q^2 \pi)\bigr)$.
    By $\mathcal{X}$-equivariance of $\varphi_D$ and surjectivity of $\pi$ (so we can identify $D/D(U_I) \cong E$), $\varphi_D$ induces a $\ast$-homomorphism
    $
    \varphi_E  \colon  qE \to M_2(q^2 E)
    $
    satisfying
    \[
    \varphi_E\bigl(q\pi(x)\bigr) = M_2(q^2 \pi) \bigl(\varphi_D(x)\bigr), \quad \text{ for all } x \in qD.
    \]
    This is exactly commutativity of (\ref{Eqn varphi_A Commutative Diagram 1}). Lastly, as noted in Remark \ref{Rmk equivariant induced map and homotopy}, the $\mathcal{X}$-equivariant homotopies $\psi_t, \lambda_t$ descend to the desired homotopies on $E$ as well and satisfy $p_E \circ q^2 \pi = q\pi \circ p_D$.
\end{proof}

\nparagraph {Canonically Induced Isomorphisms Part 2.} Recall that elements of $KK(A,B)$ are homotopy classes of $\ast$-homomorphisms $qA \to B \otimes \mathcal{K}$. If $A,B$ come from some Borel parametrization, say $A = D/\Phi_D(\xi), B = E/\Phi_E(\eta)$, then $KK(A,B)$ is exactly homotopy classes of maps $q(D/\Phi_D(\xi)) \to E/\Phi_E(\eta) \otimes \mathcal{K}$. We wish to parametrize $KK(A,B)$ by $\operatorname{Hom}(\Phi_{qD}, \Phi_{E \otimes \mathcal{K}}; \mathbf{d})$ where $\mathbf{d} \in qD^{\mathbf{N}}$ is a dense sequence, but we encounter a problem: if $\mathfrak{u} \in \operatorname{Hom}(\Phi_{qD}, \Phi_{E \otimes \mathcal{K}}; \mathbf{d})$ then the induced $\ast$-homomorphism $\Theta_{\mathfrak{u}}$ has domain $qD/\Phi_{qD}(\xi)$ with codomain $(E \otimes \mathcal{K})/\Phi_{E \otimes \mathcal{K}}(\eta)$ rather than $q(D/\Phi_D(\xi))$ and $E/\Phi_E(\eta) \otimes \mathcal{K}$ respectively. However, there are natural isomorphisms $qD/\Phi_{qD}(\xi) \cong q(D/\Phi_D(\xi))$ and $(E\otimes \mathcal{K})/\Phi_{E \otimes \mathcal{K}}(\eta) \cong (E/\Phi_E(\eta)) \otimes \mathcal{K}$; these are exactly the canonically induced isomorphisms discussed in paragraph \ref{par Canonically Induced Isomorphisms}. Lemma \ref{Lemma KK Morphism Transfer} is a formal lemma that shows that composition, applying another Borel functor, and pre/post composition with a coherent set of $\ast$-homomorphisms all interact nicely with the canonically induced isomorphisms. We first set out some notation.

Let $\Phi_D$ be an $X$-indexing of $\mathcal{I}(D)$, and let $\mathsf{F}: \mathsf{C}^\ast_{\mathrm{sep}} \to \mathsf{C}^\ast_{\mathrm{sep}}$ be a functor preserving surjections and such that the induced indexing of $\mathcal{I}(\mathsf{F}(D))$ is Borel. From now on, $\Phi_{\mathsf{F}(D)}$ shall always denote the induced indexing of $\mathcal{I}(\mathsf{F}(D))$. As discussed in Section \ref{par Canonically Induced Isomorphisms}, for each $\xi \in X$ there is a canonically induced isomorphism $\rho_\xi^{\mathsf{F},D}: \mathsf{F}(D)/\Phi_{\mathsf{F(D)}}(\xi) \to \mathsf{F}\bigl(D/\Phi_D(\xi)\bigr)$ which satisfies $\rho_\xi^{\mathsf{F},D} \circ q_\xi^{\mathsf{F}(D)} = \mathsf{F}(q_\xi^D)$ (note that we are using the more explicit notation $\rho_\xi^{\mathsf{F},D}$ rather than just $\rho_\xi^{\mathsf{F}}$ as we will soon be dealing with more than one indexing).
Next, suppose $\Phi_E$ is a $Y$-indexing of $\mathcal{I}(E)$ and suppose we have another functor $\mathsf{G}: \mathsf{C}^\ast_{\mathrm{sep}} \to \mathsf{C}^\ast_{\mathrm{sep}}$ preserving surjections and such that the induced indexing of $\mathcal{I}(\mathsf{G}(E))$ is Borel. Let $\mathbf{d} \in \mathsf{F}(D)^\mathbb{N}$ be dense and let $\mathfrak{u} = ( \xi,\eta , \mathbf{u}) \in \operatorname{Hom}(\Phi_{\mathsf{F}(D)}, \Phi_{\mathsf{G}(E)}; \mathbf{d})$. Then define
\[
\overline{\Theta}_\mathfrak{u} \coloneqq \rho_\eta^{\mathsf{G},E} \circ \Theta_{\mathfrak{u}} \circ \bigl(\rho_\xi^{\mathsf{F},D}\bigr)^{-1}: \mathsf{F}\bigl(D/\Phi_D(\xi)\bigr) \to \mathsf{G}\bigl(E/\Phi_E(\eta)\bigr).
\]
This map $\overline{\Theta}$ is the one we actually want to use to parametrize $\mathsf{KK}$; it is simply $\Theta$ but with the domain and codomain corrected by passing through the canonically induced isomorphisms.

Lastly, we make some observations about the composition of functors and their induced indexings. Suppose $\mathsf{T}:\mathsf{C}^\ast_{\mathrm{sep}} \to \mathsf{C}^\ast_{\mathrm{sep}}$ is another functor preserving surjections, and suppose that the composition $\mathsf{T} \circ \mathsf{F}$ induces a Borel indexing of $\mathcal{I}(\mathsf{T}(\mathsf{F}(D)))$. Then a straightforward calculation shows the following:
\begin{enumerate}
    \item The indexing of $\mathcal{I}(\mathsf{T}(\mathsf{F}(D)))$ induced by $\mathsf{T}\circ \mathsf{F}$ agrees with the indexing of $\mathcal{I}(\mathsf{T}(\mathsf{F}(D)))$ obtained by successively inducing an indexing first with $\mathsf{F}$, then with $\mathsf{T}$: 
    \[
    \Phi_{(\mathsf{T} \circ \mathsf{F})(D)}(\xi) = \ker \bigl(\mathsf{T}(\mathsf{F}(q_\xi^D))\bigr) = \ker\bigl(\mathsf{T}(q_\xi^{\mathsf{F}(D)})\bigr) = \Phi_{\mathsf{T}(\mathsf{F}(D))}(\xi)
    \]
    for all $\xi \in X$.
    \item We have $\rho_\xi^{\mathsf{T} \circ \mathsf{F},D} = \mathsf{T}\bigl(\rho_\xi^{\mathsf{F},D} \bigr) \circ \rho_\xi^{\mathsf{T}, \mathsf{F}(D)}$ for all $\xi \in X$.
\end{enumerate}
Thus there is no ambiguity when discussing the indexing of $\mathcal{I}(\mathsf{T}(\mathsf{F}(D)))$ induced by $\mathsf{T}$ and $\mathsf{F}$. We repeat that the following Lemma is a purely formal tool used to transfer the results of Section \ref{Section Borel Functors} through the canonically induced functions.

\begin{lemma}\label{Lemma KK Morphism Transfer}
Let $\Phi_D$ be an $X$-indexing of $\mathcal{I}(D)$ and let $\Phi_E$ be a $Y$-indexing of $\mathcal{I}(E)$. Suppose all functors below preserve surjections and all relevant induced indexings are Borel. 
\begin{enumerate}
    \item  Let $\mathsf{F}, \mathsf{G}, \mathsf{T}: \mathsf{C}^\ast_{\mathrm{sep}} \to \mathsf{C}^\ast_{\mathrm{sep}}$ be functors. Let $\mathsf{d} \in \mathsf{F}(D)^\mathbb{N}$ and $\mathsf{e} \in \mathsf{T}(\mathsf{F}(D))^\mathbb{N}$ be dense sequences. Let
    \[
    \widetilde{T}_{\operatorname{Hom}} \colon \operatorname{Hom}(\Phi_{\mathsf{F}(D)}, \Phi_{\mathsf{G}(E)}; \mathbf{d}) \longrightarrow \operatorname{Hom}(\Phi_{\mathsf{T}(\mathsf{F}(D))}, \Phi_{\mathsf{T}(\mathsf{G}(E))} ; \mathbf{e})
    \]
    be a Borel map preserving the first two coordinates. Then for all $\mathfrak{u} = (\xi,\eta, \mathbf{u}) \in \operatorname{Hom}(\Phi_{\mathsf{F}(D)}, \Phi_{\mathsf{G}(E)}; \mathbf{d})$, we have
    \[
    \rho_\eta^{\mathsf{T},\mathsf{G}(E)} \circ \Theta_{\widetilde{T}_{\operatorname{Hom}}(\mathfrak{u})} = \mathsf{T}(\Theta_\mathfrak{u}) \circ \rho_\xi^{\mathsf{T}, \mathsf{F}(D)} \iff \overline{\Theta}_{\widetilde{T}_{\operatorname{Hom}}(\mathfrak{u})}^{\mathsf{T} \circ \mathsf{F}, \mathsf{T} \circ \mathsf{G}} = \mathsf{T} \bigl(\overline{\Theta}_{\mathfrak{u}}^{\mathsf{F},\mathsf{G}}\bigr).
    \]
    \item Let $\mathsf{F}_0, \mathsf{F}_1, \mathsf{G}_0, \mathsf{G}_1: \mathsf{C}^\ast_{\mathrm{sep}} \to \mathsf{C}^\ast_{\mathrm{sep}}$ be functors. Suppose there are $\ast$-homomorphisms
    \[
    s_D \colon  \mathsf{F}_1(D) \longrightarrow \mathsf{F}_0(D), \qquad s_\xi \colon  \mathsf{F}_1(D/\Phi_D(\xi)) \longrightarrow \mathsf{F}_0(D/\Phi_D(\xi)) \qquad (\xi \in X),
    \]
    \[
    t_E\colon  \mathsf{G}_0(E) \longrightarrow  \mathsf{G}_1(E), \qquad t_\eta \colon \mathsf{G}_0(E/\Phi_E(\eta)) \longrightarrow \mathsf{G}_1(E/\Phi_E(\eta)) \qquad (\eta \in Y),
    \]
    such that 
    \[
    \mathsf{F}_0(q_\xi^D) \circ s_D = s_\xi \circ \mathsf{F}_1(q_\xi^D), \quad \text{and} \quad  \mathsf{G}_1(q_\eta^E) \circ t_E = t_\eta \circ \mathsf{G}_0(q_\eta^E) 
    \]    
    for all $\xi \in X, \eta \in Y$. 
    Then, for all $\xi \in X, \eta \in Y$, there exist unique $\ast$-homomorphisms
    \[
    \widehat{s}_\xi \colon \mathsf{F}_1(D) /\Phi_{\mathsf{F}_1(D)}(\xi) \longrightarrow \mathsf{F}_0(D)/\Phi_{\mathsf{F}_0(D)}(\xi) 
    \]
    \[
    \widehat{t}_\eta\colon  \mathsf{G}_0(E) / \Phi_{\mathsf{G}_0(E)}(\eta) \longrightarrow \mathsf{G}_1(E)/\Phi_{\mathsf{G}_1(E)}(\eta) 
    \]
    such that 
    \[
    \widehat{s}_\xi \circ q_\xi^{\mathsf{F}_1(D)} = q_\xi^{\mathsf{F}_0(D)} \circ s_D \quad \text{and} \quad \widehat{t}_\eta \circ q_\eta^{\mathsf{G}_0(E)} = q_\eta^{\mathsf{G}_1(E)} \circ t_E.
    \]
    Moreover, these satisfy
    \[
    \rho_\xi^{\mathsf{F}_0,D} \circ \widehat{s}_\xi = s_\xi \circ \rho_\xi^{\mathsf{F}_1,D} \quad \text{and} \quad \rho_\eta^{\mathsf{G}_1,E} \circ \widehat{t}_\eta = t_\eta \circ \rho_\eta^{\mathsf{G}_0,E}.
    \]
    Furthermore, if $\mathbf{d}_0 \in \mathsf{F}_0(D)^\mathbb{N}, \mathbf{d}_1 \in \mathsf{F}_1(D)^\mathbb{N}$ are dense sequences, then there exists a Borel map
    \[
    S\colon \operatorname{Hom}(\Phi_{\mathsf{F}_0(D)}, \Phi_{\mathsf{G}_0(E)}; \mathbf{d}_0)  \longrightarrow \operatorname{Hom}(\Phi_{\mathsf{F}_1(D)}, \Phi_{\mathsf{G}_1(E)}; \mathbf{d}_1)
    \]
    such that for any $\mathfrak{u} = (\xi,\eta, \mathbf{u})$, we have
    \[
     \overline{\Theta}_{S(\mathfrak{u})}^{\mathsf{F}_1, \mathsf{G}_1} = t_\eta \circ \overline{\Theta}_\mathfrak{u}^{\mathsf{F}_0, \mathsf{G}_0} \circ s_\xi.
    \]
    \item  Let $C$ be any separable C*-algebra and let $\Phi_C: Z \to \mathcal{I}(C)$ be a $Z$-indexing of $\mathcal{I}(C)$. Let $\mathsf{F}, \mathsf{G}, \mathsf{H}: \mathsf{C}^\ast_{\mathrm{sep}} \to \mathsf{C}^\ast_{\mathrm{sep}}$ be functors. Let $\mathbf{d}, \mathbf{d}' \in \mathsf{F}(D)^\mathbb{N}, \mathbf{e} \in \mathsf{G}(E)^\mathbb{N}$ be dense sequences. Let $\mathfrak{u} = (\xi,\eta,\mathbf{u}) \in \operatorname{Hom}(\Phi_{\mathsf{F}(D)}, \Phi_{\mathsf{G}(E)}; \mathbf{d}), \mathfrak{v} = (\eta,\zeta, \mathbf{v}) \in \operatorname{Hom}(\Phi_{\mathsf{G}(E)}, \Phi_{\mathsf{H}(C)}; \mathbf{e})$, and $\mathfrak{w} = (\xi,\zeta, \mathbf{w}) \in \operatorname{Hom}(\Phi_{\mathsf{F}(D)}, \Phi_{\mathsf{H}(C)}; \mathbf{d}')$. Then
    \[
    \Theta_\mathfrak{w} = \Theta_\mathfrak{v} \circ \Theta_\mathfrak{u} \iff \overline{\Theta}_\mathfrak{w} = \overline{\Theta}_\mathfrak{v} \circ \overline{\Theta}_\mathfrak{u}.
    \]
\end{enumerate}
\end{lemma}
\begin{proof}
    (1). On one hand we have
    \begin{align*}
     \overline{\Theta}^{\mathsf{T}\circ\mathsf{F}, \mathsf{T}\circ \mathsf{G}}_{\widetilde{T}_{\operatorname{Hom}}(\mathfrak{u})} &= \rho_\eta^{\mathsf{T}\circ \mathsf{G},E} \circ \Theta_{\widetilde{T}_{\operatorname{Hom}}(\mathfrak{u})} \circ (\rho_\xi^{\mathsf{T} \circ \mathsf{F},D} )^{-1} \\
     &= \mathsf{T}(\rho_\eta^{\mathsf{G},E}) \circ \rho_\eta^{\mathsf{T},\mathsf{G}(E)} \circ \Theta_{\widetilde{T}_{\operatorname{Hom}}(\mathfrak{u})}  \circ (\rho_\xi^{\mathsf{T},\mathsf{F}(D)})^{-1} \circ \mathsf{T}\bigl((\rho_\xi^{\mathsf{F},D})^{-1} \bigr).
    \end{align*}
    On the other hand, we have
    \[
    \mathsf{T}(\overline{\Theta}_\mathfrak{u}^{\mathsf{F},\mathsf{G}}) = \mathsf{T}(\rho_\eta^{\mathsf{G},E}) \circ \mathsf{T}(\Theta_\mathfrak{u}) \circ \mathsf{T}\bigl((\rho_\xi^{\mathsf{F},D})^{-1}\bigr).
    \]
    Since $\mathsf{T}(\rho_\eta^{\mathsf{G},E})$ and $\mathsf{T}\bigl((\rho_\xi^{\mathsf{F},D})^{-1}\bigr)$ are isomorphisms, the above expressions are equal if and only if $\rho_\eta^{\mathsf{T},\mathsf{G}(E)} \circ \Theta_{\widetilde{T}_{\operatorname{Hom}}(\mathfrak{u})} \circ (\rho_\xi^{\mathsf{T},\mathsf{F}(D)})^{-1} = \mathsf{T}(\Theta_\mathfrak{u})$, or equivalently, if and only if $ \rho_\eta^{\mathsf{T},\mathsf{G}(E)} \circ \Theta_{\widetilde{T}_{\operatorname{Hom}}(\mathfrak{u})} = \mathsf{T}(\Theta_\mathfrak{u}) \circ \rho_\xi^{\mathsf{T}, \mathsf{F}(D)}$.

    (2). Fix $\xi \in X$. Since $ \mathsf{F}_0(q_\xi^D) \circ s_D = s_\xi \circ \mathsf{F}_1(q_\xi^D)$, we see that $s_D$ maps $\ker \mathsf{F}_1(q_\xi^D) = \Phi_{\mathsf{F}_1(D)}(\xi)$ into $\ker \mathsf{F}_0(q_\xi^D) = \Phi_{\mathsf{F}_0(D)}(\xi)$ and hence induces a unique $\widehat{s}_\xi: \mathsf{F}_1(D)/\Phi_{\mathsf{F}_1(D)}(\xi) \to \mathsf{F}_0(D)/\Phi_{\mathsf{F_0}(D)}(\xi)$ satisfying $\widehat{s}_\xi \circ q_\xi^{\mathsf{F}_1(D)} = q_\xi^{\mathsf{F}_0(D)} \circ s_D$. An identical argument shows the existence and uniqueness of $\widehat{t}_\eta$. Next, 
    \begin{align*}
        \rho_\xi^{\mathsf{F}_0,D} \circ \widehat{s}_\xi \circ q_\xi^{\mathsf{F}_1(D)} &= \rho_\xi^{\mathsf{F}_0,D} \circ q_\xi^{\mathsf{F}_0(D)} \circ s_D \\
        &= F_0(q_\xi^D) \circ s_D \\
        &= s_\xi \circ F_1(q_\xi^D) \\
        &= s_\xi \circ \rho_\xi^{\mathsf{F}_1,D} \circ q_\xi^{\mathsf{F}_1(D)}.
    \end{align*}
    Since $q_\xi^{\mathsf{F}_1(D)}$ is surjective, we conclude that $\rho_\xi^{\mathsf{F}_0,D} \circ \widehat{s}_\xi = s_\xi \circ \rho_\xi^{\mathsf{F}_1,D}$. An identical argument shows that analogous identity holds for $\widehat{t}_\eta$. Next, applying Theorem \ref{Theorem Pre/Post Composition Borel} to the maps $s_D$ and  $\widehat{s}_\xi$ as well as $t_E$ and $\widehat{t}_\eta$ gives a Borel map
    \[
    S\colon \operatorname{Hom}(\Phi_{\mathsf{F}_0(D)}, \Phi_{\mathsf{G}_0(E)}; \mathbf{d}_0)  \longrightarrow \operatorname{Hom}(\Phi_{\mathsf{F}_1(D)}, \Phi_{\mathsf{G}_1(E)}; \mathbf{d}_1)
    \]
    such that $\Theta_{S(\mathfrak{u})} = \widehat{t}_\eta \circ \Theta_\mathfrak{u} \circ \widehat{s}_\xi$ for all $\mathfrak{u} = (\xi,\eta,\mathbf{u})$. We then have
    \begin{align*}
        \overline{\Theta}^{\mathsf{F}_1,\mathsf{G}_1}_{S(\mathfrak{u})} 
        &= \rho_\eta^{\mathsf{G}_1,E}\circ \Theta_{S(\mathfrak{u})} \circ (\rho_\xi^{\mathsf{F}_1,D})^{-1} \\
        &= \rho_\eta^{\mathsf{G}_1,E} \circ \widehat{t}_\eta \circ \Theta_\mathfrak{u}\circ \widehat{s}_\xi \circ (\rho_\xi^{\mathsf{F}_1,D})^{-1} \\
        &= t_\eta \circ \rho_\eta^{\mathsf{G}_0,E} \circ \Theta_\mathfrak{u} \circ (\rho_\xi^{\mathsf{F}_0,D})^{-1} \circ s_\xi \\
        &= t_\eta \circ \overline{\Theta}^{\mathsf{F}_0, \mathsf{G}_0}_\mathfrak{u} \circ s_\xi.
    \end{align*}
    (3). Note that
    \begin{align*}
         \overline{\Theta}_\mathfrak{v} \circ \overline{\Theta}_\mathfrak{u} &= \bigl(\rho_\zeta^{\mathsf{H},C} \circ \Theta_\mathfrak{v} \circ (\rho_\eta^{\mathsf{G},E})^{-1} \bigr) \circ \bigl(\rho_\eta^{\mathsf{G},E} \circ \Theta_\mathfrak{u} \circ (\rho_\xi^{\mathsf{F},D})^{-1} \bigr) \\
         &= \rho_\zeta^{\mathsf{H},C} \circ \Theta_\mathfrak{v} \circ \Theta_\mathfrak{u} \circ (\rho_\xi^{\mathsf{F},D})^{-1}.
    \end{align*}
    Since $\rho_\zeta^{\mathsf{H},C}$ and $(\rho_\xi^{\mathsf{F},D})^{-1}$ are isomorphisms, it follows that $\Theta_\mathfrak{w} = \Theta_\mathfrak{v} \circ \Theta_\mathfrak{u}$ if and only if $ \overline{\Theta}_\mathfrak{v} \circ \overline{\Theta}_\mathfrak{u} = \overline{\Theta}_\mathfrak{w}$.
\end{proof}

As a final piece of notation, let $\Phi_D: X \to \mathcal{I}(D), \Phi_E: Y \to \mathcal{I}(E)$, and $\Phi_F: Z \to \mathcal{I}(F)$ be indexings, and let $\mathbf{d} \in (qD)^\mathbb{N}$ and $\mathbf{e} \in (qE)^\mathbb{N}$ be dense sequences. Then define
\begin{equation*}
    \operatorname{KpCompPair}(\Bd,\Be) = \bigl\{((\xi,\eta,\Bu), (\eta',\zeta,\Bv)) \in \Hom(\Phi_{qD}, \Phi_{E \otimes \K}; \Bd) \times \Hom(\Phi_{qE}, \Phi_{F \otimes \K};\Be): \eta = \eta'\bigr\}.
\end{equation*}
We call this the set of Kasparov product composable pairs (in the relevant parametrizations). We will sometimes just write $\operatorname{KpCompPair}$. This set is Borel and parametrizes, up to the canonical identifications above and taking homotopy classes, exactly the pairs of representatives whose Kasparov product is defined. 

Lastly, for the following Theorem, we will use $\mathcal{K}$ to denote both the C*-algebra of compact operators, as well as the functor $\mathcal{K}(A) = A \otimes \mathcal{K}$ (which acts on morphisms by $\mathcal{K}(\phi) = \phi \otimes \mathrm{id}_\mathcal{K}$). We use analogous notation for $M_2$ as well.

\begin{theorem}\label{Theorem Kasparov Product Borel}
    Let $\Phi_D$ be an $X$-indexing of $\I(D)$, let $\Phi_E$ be a $Y$-indexing of $\I(E)$, and let $\Phi_F$ be a $Z$-indexing of $\I(F)$. Let $\Bd \in qD^\bN$ and $ \Be \in qE^\bN$ be dense. Then there is a Borel map
    \begin{equation*}
    \wh \times: \operatorname{KpCompPair}(\Bd,\Be) \to \Hom(\Phi_{qD}, \Phi_{F \otimes \K}; \Bd)
    \end{equation*}
    written $\fv \wh \times \fu$, such that 
    \begin{equation*}
    \cl \Te_{\fv \wh \times \fu}^{q,\mathcal{K}} = \cl \Te_\fv^{q,\mathcal{K}} \boxtimes \cl \Te_\fu^{q,\mathcal{K}} \quad \FORAL (\fu,\fv) = ((\xi,\eta,\Bu),(\eta,\zeta,\Bv)) \in \operatorname{KpCompPair}
    \end{equation*}
    where $\boxtimes$ is defined using the family of homomorphisms $(\varphi_{D/\Phi_D(\xi)})_{\xi \in X}$ obtained from Theorem \ref{Lemma Ideal-Compatible varphi}. In particular, 
    \begin{equation*}
    [ \cl \Te_{\fv \wh \times \fu}^{q,\mathcal{K}}] = [\cl  \Te_\fv^{q,\mathcal{K}}] \times [\cl \Te_\fu^{q,\mathcal{K}}]\quad \FORAL (\fu,\fv) \in \operatorname{KpCompPair}.
    \end{equation*}
\end{theorem}

\begin{proof}
 Recall the construction of the Kasparov product as given in Figure \ref{figure Kasparov Product}. It suffices to show that each arrow in the construction is Borel in the appropriate parametrization.

We start at the top left. First, let $\mathbf{d}_1 \in (q^2D)^\mathbb{N}$ be dense, and apply Theorem \ref{Thm q Functor Borel} and Remark \ref{Remark Max Tensor/Full Free Product Mixed Morphism}, to get a Borel map
 \[
 \widehat{q}\colon \operatorname{Hom}(\Phi_{qD}, \Phi_{\mathcal{K}(E)}; \mathbf{d}) \longrightarrow \operatorname{Hom}(\Phi_{q^2D}, \Phi_{q(E \otimes \mathcal{K})}; \mathbf{d}_1)
 \]
 such that $\rho_\eta^{q,E \otimes \mathcal{K}} \circ \Theta_{\widehat{q}(\mathfrak{u})} = q(\Theta_\mathfrak{u}) \circ \rho_\xi^{q,q(D)}$ for all $\mathfrak u = (\xi,\eta,\mathbf{u})$. By Lemma \ref{Lemma KK Morphism Transfer} (1), we also have $\overline{\Theta}_{\widehat{q}(\mathfrak{u})}^{q^2, q\circ \mathcal{K}} = q(\overline{\Theta}^{q,\mathcal{K}}_\mathfrak{u})$ for all $\mathfrak{u}$. 

 Next, by Theorem \ref{Theorem Max Tensor Free Product Borel}, Remark \ref{Remark Max Tensor/Full Free Product Mixed Morphism}, and Lemma \ref{Lemma KK Morphism Transfer} (1), if $\mathbf{d}_2 \in (M_2(q^2D))^\mathbb{N}$ is dense, there exists a Borel map
 \[
 \widehat{M_2}^L \colon  \operatorname{Hom}(\Phi_{q^2D}, \Phi_{q(E \otimes \mathcal{K})}; \mathbf{d}_1) \longrightarrow \operatorname{Hom}(\Phi_{M_2(q^2D)}, \Phi_{M_2(q(E \otimes \mathcal{K}))} ; \mathbf{d}_2)
 \]
 which implements the functor $M_2$. The ``$L$'' denotes the application of $M_2$ as we proceed down the left branch of Figure \ref{figure Kasparov Product}.
 
 Next, apply Theorem \ref{Lemma Ideal-Compatible varphi} to obtain a map $\varphi_D: qD \to M_2(q^2D)$ as well as a collection of maps 
 \[
 \varphi_{D/\Phi_D(\xi)}: q(D/\Phi_D(\xi)) \to M_2(q^2 (D/\Phi_D(\xi)))
 \]
 such that $(M_2 \circ q^2)(q_\xi^D) \circ \varphi_D = \varphi_{D/\Phi_D(\xi)} \circ q(q_\xi^D)$ for all $\xi \in X$. We can then apply Lemma \ref{Lemma KK Morphism Transfer} (2) with $s_D = \varphi_D, s_\xi = \varphi_{D/\Phi_D(\xi)}$, and $t_E = \mathrm{id}_{M_2(q(E \otimes \mathcal{K}))}, t_\eta = \mathrm{id}_{M_2(q(E/\Phi_E(\eta) \otimes \mathcal{K}))}$ to obtain dense $\mathbf{d}_3 \in (qD)^\mathbb{N}$ and a Borel map
 \[
 \varphi^\ast \colon  \operatorname{Hom}(\Phi_{M_2(q^2D)}, \Phi_{M_2(q(E \otimes \mathcal{K}))}; \mathbf{d}_2) \longrightarrow \operatorname{Hom}(\Phi_{qD}, \Phi_{M_2(q(E \otimes \mathcal{K}))}; \mathbf{d}_3)
 \]
 implementing pre-composition with $\varphi_{D/\Phi_D(\xi)}$.
 Set $\widehat{L}= \varphi^\ast \circ \widehat{M_2}^L \circ \widehat{q}$. Then by construction,
 \[
 \overline{\Theta}^{q, M_2 \circ q \circ \mathcal{K}}_{\widehat{L}(\mathfrak{u})} = M_2\bigl(q(\overline{\Theta}_\mathfrak{u}^{q,\mathcal{K}})\bigr) \circ \varphi_{D/\Phi_D(\xi)}.
 \]

We now construct the right side of Figure \ref{figure Kasparov Product}. Apply Theorem \ref{Theorem Max Tensor Free Product Borel}, Remark \ref{Remark Max Tensor/Full Free Product Mixed Morphism}, and Lemma \ref{Lemma KK Morphism Transfer} (1) to obtain a dense sequence $\mathbf{e}_1 \in (qE \otimes \mathcal{K})^\mathbb{N}$ and a Borel map
\[
\widehat{\mathcal{K}} \colon  \operatorname{Hom}(\Phi_{qE}, \Phi_{F \otimes \mathcal{K}}; \mathbf{e}) \longrightarrow  \operatorname{Hom}(\Phi_{qE \otimes \mathcal{K}}, \Phi_{F \otimes \mathcal{K} \otimes \mathcal{K}}; \mathbf{e}_1)
\]
implementing the functor $\mathcal{K}$.

 Next, recall that, on generators, the map $\vartheta_B$ from Figure \ref{figure Kasparov Product} acts as
\[
\vartheta_B(q^{B \otimes \mathcal{K}}(b_1 \otimes k_1) \cdots q^{B \otimes \mathcal{K}}(b_n \otimes k_n)) = q^B(b_1) \cdots q^B(b_n) \otimes k_1 \cdots k_n
\]
and
\[
\vartheta_B(\iota_0^{B \otimes \mathcal{K}} (b_0 \otimes k_0)q^{B \otimes \mathcal{K}}(b_1 \otimes k_1) \cdots q^{B \otimes \mathcal{K}}(b_n \otimes k_n)) = \iota_0^B(b_0) q^B(b_1) \cdots q^B(b_n) \otimes k_0 \cdots k_n.
\]
We want to apply Lemma \ref{Lemma KK Morphism Transfer} (2) with $s_E = \vartheta_E, s_\eta = \vartheta_{E/\Phi_E(\eta)}$ and $t_F = \mathrm{id}_{F \otimes \mathcal{K}\otimes \mathcal{K}}, t_\zeta = \mathrm{id}_{F/\Phi_F(\zeta) \otimes \mathcal{K}\otimes \mathcal{K}}$. To apply Lemma \ref{Lemma KK Morphism Transfer} (2), we need to check that 
\begin{equation}\label{Eqn Theorem Kasparov Product Borel 1}
(q(q_\eta^E) \otimes \mathrm{id}_\mathcal{K}) \circ \vartheta_E = \vartheta_{E/\Phi_E(\eta)} \circ q(q_\eta^E \otimes \mathrm{id}_\mathcal{K})
\end{equation}

For notational convenience, if $A$ is a C*-algebra, write $m^A(a) = \iota_0^A (a) - \iota_1^A(a) \in qA$ rather than $q^A(a)$ (as to avoid confusion with the functor $q$ as well as the quotient maps $q_\eta^E$).
Then, for a generator $x = m^{E \otimes \mathcal{K}}(a_1 \otimes k_1) \cdots m^{E \otimes \mathcal{K}}(a_n 
\otimes k_n)$ of the first type we have
\begin{align*}
    ((q(q_\eta^E) \otimes \mathrm{id}_\mathcal{K}) \circ \vartheta_E)(x) &= (q(q_\eta^E) \otimes \mathrm{id}_\mathcal{K})(m^E(a_1) \cdots m^E(a_n) \otimes k_1 \cdots k_n) \\
    &= (q(q_\eta^E))(m^E(a_1) \cdots m^E(a_n)) \otimes k_1 \cdots k_n \\
    &= (q(q_\eta^E))(m^E(a_1)) \cdots (q(q_\eta^E))(m^E(a_n)) \otimes k_1 \cdots k_n \\
    &= m^{E/\Phi_E(\eta)}(q_\eta^E(a_1)) \dots m^{E/\Phi_E(\eta)}(q_\eta^E(a_n)) \otimes k_1 \cdots k_n \\
    &= \vartheta_{E/\Phi_E(\eta)}(m^{E/\Phi_E(\eta) \otimes \mathcal{K}}(q_\eta^E(a_1) \otimes k_1) \cdots m^{E/\Phi_E(\eta) \otimes \mathcal{K}}(q_\eta^E(a_n) \otimes k_n))\\
    &= (\vartheta_{E/\Phi_E(\eta)} \circ q(q_\eta^E \otimes\mathrm{id}_\mathcal{K}))(x).
\end{align*}
A similar computation shows that equality also holds for generators of the second type $y = \iota_0^{E \otimes \mathcal{K}}(a_0 \otimes k_0)m^{E \otimes \mathcal{K}}(a_1 \otimes k_1) \cdots m^{E \otimes \mathcal{K}}(a_n 
\otimes k_n)$. Thus (\ref{Eqn Theorem Kasparov Product Borel 1}) holds. Applying Lemma \ref{Lemma KK Morphism Transfer} (2) then yields a dense sequence $\mathbf{e}_2 \in (q(E \otimes \mathcal{K}))^\mathbb{N}$ and a Borel map
\[
\vartheta^\ast\colon  \operatorname{Hom}(\Phi_{qE \otimes \mathcal{K}}, \Phi_{F \otimes \mathcal{K} \otimes \mathcal{K}}; \mathbf{e}_1) \longrightarrow  \operatorname{Hom}(\Phi_{q(E \otimes \mathcal{K})}, \Phi_{F \otimes \mathcal{K} \otimes \mathcal{K}}; \mathbf{e}_2)
\]
implementing pre-composition with $\vartheta_{E/\Phi_E(\eta)}$.

Next, Theorem \ref{Theorem Max Tensor Free Product Borel}, Remark \ref{Remark Max Tensor/Full Free Product Mixed Morphism}, and Lemma \ref{Lemma KK Morphism Transfer} (1) produce a dense sequence $\mathbf{e}_3 \in (M_2(q(E \otimes \mathcal{K})))^\mathbb{N}$ and a Borel map
\[
\widehat{M_2}^R\colon  \operatorname{Hom}(\Phi_{q(E \otimes \mathcal{K})}, \Phi_{F \otimes \mathcal{K} \otimes \mathcal{K}}; \mathbf{e}_2) \longrightarrow \operatorname{Hom}(\Phi_{M_2(q(E \otimes \mathcal{K}))}, \Phi_{F \otimes \mathcal{K} \otimes \mathcal{K} \otimes M_2} ; \mathbf{e}_3)
\]
implementing the functor $M_2$.

Next, as in Figure \ref{figure Kasparov Product}, let $\kappa: \mathcal{K} \otimes \mathcal{K} \otimes M_2 \to \mathcal{K}$ be an isomorphism. Define the maps $t_F: F \otimes \mathcal{K} \otimes \mathcal{K} \otimes M_2 \to F \otimes \mathcal{K}$ by $t_F \coloneqq \mathrm{id}_F \otimes \kappa$ and for $\zeta \in Z$ define $t_\zeta:F/\Phi_F(\zeta) \otimes \mathcal{K} \otimes \mathcal{K} \otimes M_2 \to F/\Phi_F(\zeta) \otimes \mathcal{K}$ by $t_\zeta \coloneqq \mathrm{id}_{F/\Phi_F(\zeta)} \otimes \kappa$. We wish to apply Lemma \ref{Lemma KK Morphism Transfer} (2) with the $t_F,t_\zeta$ just defined, as well as $s_E = \mathrm{id}_{M_2(q(E \otimes \mathcal{K}))}$ and $s_\eta = \mathrm{id}_{M_2(q(E/\Phi_E(\eta) \otimes \mathcal{K}))}$. To verify the necessary commutativity conditions of the $t_\zeta$ and $t_F$, on elementary tensors $f \otimes a$ where $f \in F, a \in \mathcal{K} \otimes \mathcal{K} \otimes M_2$ we have
\begin{align*}
    (\mathcal{K}(q_\zeta^F) \circ t_F)(f \otimes a) &= ((q_\zeta^F \otimes \mathrm{id}_\mathcal{K}) \circ (\mathrm{id}_F \otimes \kappa))(f \otimes a) \\
    &= q_\zeta^F(f) \otimes \kappa(a) \\
    &=  ((\mathrm{id}_{F/\Phi_F(\zeta)} \otimes \kappa) \circ (q_\zeta^F \otimes \mathrm{id}_{\mathcal{K} \otimes \mathcal{K} \otimes M_2})) (f \otimes a)\\
    &= (t_\zeta \circ (M_2 \circ \mathcal{K} \circ \mathcal{K})(q_\zeta^F))(f \otimes a),
\end{align*}
so $\mathcal{K}(q_\zeta^F) \circ t_F = t_\zeta \circ (M_2 \circ \mathcal{K} \circ \mathcal{K})(q_\zeta^F)$. Applying Lemma \ref{Lemma KK Morphism Transfer} (2) then produces a Borel map
\[
\kappa_\ast \colon \operatorname{Hom}(\Phi_{M_2(q(E \otimes \mathcal{K}))}, \Phi_{F \otimes \mathcal{K} \otimes \mathcal{K} \otimes M_2}; \mathbf{e}_3) \longrightarrow \operatorname{Hom}(\Phi_{M_2(q(E \otimes \mathcal{K}))}, \Phi_{F \otimes \mathcal{K}}; \mathbf{e}_3)
\]
implementing post-composition with $\mathrm{id}_{F/\Phi_F(\zeta)} \otimes \kappa$. Then define $\widehat{R} \coloneqq \kappa_\ast \circ \widehat{M_2}^R \circ \vartheta^\ast \circ \widehat{\mathcal{K}}$. This is a Borel map, and by construction it satisfies
\[
\overline{\Theta}_{\widehat{R}(\mathfrak{v})}^{M_2 \circ q \circ \mathcal{K},\mathcal{K}} = (\mathrm{id}_{F/\Phi_F(\zeta)} \otimes \kappa) \circ M_2\bigl((\overline{\Theta}_\mathfrak{v}^{q,\mathcal{K}} \otimes \mathrm{id}_\mathcal{K}) \circ \vartheta_{E/\Phi_E(\eta)}\bigr).
\]
Lastly, we can define the Borel operation
\[
\mathfrak{v} \widehat{\times} \mathfrak{u} \coloneqq  \widehat{R}(\mathfrak{v}) \circ_{\mathbf{d}_3, \mathbf{e}_3}^{\mathbf{d}} \widehat{L}(\mathfrak{u})
\]
where $ \circ_{\mathbf{d}_3, \mathbf{e}_3}^{\mathbf{d}}$ is the composition operator coming from Proposition \ref{proposition composition}. By construction of $\widehat{R}$ and $\widehat{L}$, and by Lemma \ref{Lemma KK Morphism Transfer} (3), we have
\begin{align*}
    \overline{\Theta}_{\mathfrak{v} \widehat{\times}\mathfrak{u}}^{q,\mathcal{K}} &= \overline{\Theta}_{\widehat{R}(\mathfrak{v})}^{M_2 \circ q \circ \mathcal{K}, \mathcal{K}} \circ \overline{\Theta}_{\widehat{L}(\mathfrak{u})}^{q,M_2 \circ q \circ \mathcal{K}} \\
    &= (\mathrm{id}_{F/\Phi_F(\zeta)} \otimes \kappa) \circ M_2\bigl((\overline{\Theta}_\mathfrak{v}^{q,\mathcal{K}} \otimes \mathrm{id}_\mathcal{K}) \circ \vartheta_{E/\Phi_E(\eta)}\bigr) \circ M_2\bigl(q(\overline{\Theta}_\mathfrak{u}^{q,\mathcal{K}})\bigr) \circ \varphi_{D/\Phi_D(\xi)} \\
    &= \overline{\Theta}_\mathfrak{v}^{q,\mathcal{K}} \boxtimes \overline{\Theta}_\mathfrak{u}^{q,\mathcal{K}}.
\end{align*}

\end{proof}

\section{Parametrizing the category \texorpdfstring{$\mathsf{KK}$}{KK}}\label{Section Parametrizing the Category KK}

In this section, we complete the construction of a weak Borel parametrization of the category $\mathsf{KK}$. We show that this parametrization also captures the additive structure on $KK$-groups, and that the functor
\begin{equation*}
KK:\Csep \to \mathsf{KK}
\end{equation*}
is Borel with respect to the relevant parametrizations.

\nparagraph{The functor $KK$.}
    We first provide a brief description of the functor $KK: \Csep \to \mathsf{KK}$ in Cuntz' quasihomomorphism picture. On objects, the functor $KK$ acts as the identity: Given $A \in \Ob(\Csep)$, one has $KK(A) \coloneqq A$. On morphisms, the functor $KK$ acts as follows. Consider the map $Q(\mathrm{id}_A,0): QA \to A$. We denote the restriction of this map to $qA$ by $\varepsilon_A: qA \to A$. Note that $\varepsilon_{qA} = p_A$.
    Next, if $B$ is a separable C*-algebra, define 
    \begin{equation*}
        e_B: B \to B \otimes \K \quad \text{given by} \quad b \mapsto b \otimes e_{11}.
    \end{equation*}
    Moreover, we define 
    Then, $KK(\phi)$ is defined to be
    \begin{equation*}
        KK(\phi) \coloneqq [e_B \circ \phi \circ \varepsilon_A] \in KK(A,B),
    \end{equation*}
    where $[ \ \cdot \ ]$ denotes the homotopy class of a $\ast$-homomorphism.

\begin{lemma}\label{Lemma KK Functor Borel}
    Let $\Phi_D$ be an $X$-indexing of $\I(D)$ and let $\Phi_E$ be a $Y$-indexing of $\I(E)$. Let $\Bd_0 \in D^\bN$ and $\Bd \in (qD)^\bN$ be dense sequences. Then there is a Borel map
    \begin{equation*}
    \wh{KK}:\Hom(\Phi_D,\Phi_E;\Bd_0) \to \Hom(\Phi_{qD}, \Phi_{E \otimes\K}; \Bd)
    \end{equation*}
    such that 
    \begin{equation*}
    \cl \Te^{q,\mathcal{K}}_{\wh{KK}(\fu)} = e_{E/\Phi_E(\eta)} \circ \Te_\fu \circ _{D/\Phi_D(\xi)}: q(D/\Phi_D(\xi)) \to E/\Phi_E(\eta) \otimes \K
    \end{equation*}
    for all $\fu = (\xi,\eta,\Bu) \in \Hom(\Phi_D,\Phi_E;\Bd_0)$. In particular,
    \begin{equation*}
    [\cl {\Te}^{q,\mathcal{K}}_{\wh {KK}(\fu)}] = KK(\Te_\fu).
    \end{equation*}
\end{lemma}

\begin{proof}
     A straightforward computation shows that the diagrams
\begin{equation*}
    \begin{tikzcd}
qD \arrow[rr, "\varepsilon_D"] \arrow[dd, "q\pi_\xi"']  &  & D \arrow[dd, "\pi_\xi"] &    & E \arrow[dd, "\pi_\eta"'] \arrow[rr, "e_E"]  &  & E \otimes \K \arrow[dd, "\pi_\eta \otimes \id_\K"] \\
   &  & & \text{and} &  &  &    \\
q(D/\Phi_D(\xi)) \arrow[rr, "\varepsilon_{D/\Phi_D(\xi)}"'] &  & D/\Phi_D(\xi)   &    & E/\Phi_E(\eta) \arrow[rr, "e_{E/\Phi_E(\eta)}"'] &  & E/\Phi_E(\eta) \otimes \K 
\end{tikzcd}
\end{equation*}
commute. Applying Theorem \ref{Theorem Pre/Post Composition Borel} and Lemma \ref{Lemma KK Morphism Transfer} yields the desired Borel map $\widehat{KK}$.
\end{proof}

We note that we are using a slight abuse of notation by simply writing $\wh{KK}$, as $\wh{KK}$ depends on the choice of dense sequences $\Bd_0$ and $\Bd$. However, by Proposition \ref{Proposition Change of Basis}, a different choice of dense sequences will yield equivalent parametrizations.

\begin{definition}
    Suppose $\sC$ is an additive category. A {\it weak additive Borel parametrization} of $\sC$ consists of a weak Borel parametrization $(X,Z,f,g,\circ_Z,\id_Z)$ of $\sC$ (see Definition \ref{Def Borel Category}), along with Borel maps
    \begin{equation*}
    +_Z: \operatorname{Summable}_Z= \bigl\{(\fu,\fv)\in Z^2 : \text{there exist }\xi,\xi'\in X \text{ with } \fu,\fv\in Z[\xi,\xi']\bigr\} \longrightarrow  Z
    \end{equation*}
    written $\fu +_Z \fv$, and
    $
    0_Z: X \times X \to Z
    $
    such that: 
    \begin{enumerate}
    \item For all $\xi,\xi' \in X, \fu,\fv \in Z[\xi,\xi']$ we have $\fu +_Z \fv \in Z[\xi,\xi']$.
    \item $g(\fu +_Z \fv) = g(\fu) + g(\fv)$ for all $(\fu,\fv) \in \operatorname{Summable}_Z$.
    \item $0_Z(\xi,\xi') \in Z[\xi,\xi']$ and $g\bigl(0_Z(\xi,\xi')\bigr) = 0 \in \Hom_\sC\bigl(f(\xi),f(\xi')\bigr)$.
    \end{enumerate} We call this weak additive Borel parametrization an {\it additive Borel parametrization} if $(X,Z,f,g,\circ_Z,\id_Z)$ is a Borel parametrization. We call this weak additive Borel parametrization {\it good} if $(X,Z,f,g,\circ_Z,\id_Z)$ is good.
\end{definition}

\begin{remark}[Addition in $\mathsf{KK}$]
    Recall that if $\phi, \psi: qA \to B \otimes \mathcal{K}$, then the sum $[\phi] + [\psi] \in KK(A,B)$ is defined as follows. Fix a $\ast$-isomorphism $\kappa: \K \otimes M_2 \to \K$.
    Define 
    \begin{equation*}
   \phi +_0 \psi \coloneqq \phi \otimes e_{11} + \psi \otimes e_{22}: qA \to B \otimes \K \otimes M_2.
    \end{equation*}
    Then define
    \begin{equation*}
    [\phi] + [\psi] = [(\id_B \otimes \kappa) \circ (\phi +_0 \psi)].
    \end{equation*}
    This addition does not depend on the choice of $\kappa$.
\end{remark}

\begin{lemma}\label{Lemma addition Borel}
    Let $\Phi_D$ be an $X$-indexing of $\I(D)$ and let $\Phi_E$ be a $Y$-indexing of $\I(E)$. Let $\Bd, \Bd', \Bd'' \in (qD)^\bN$ be dense. Let $\operatorname{Summable}(\Phi_D, \Phi_E; \Bd,\Bd')$ be the following Borel set
    \begin{equation*}
 \{((\xi,\eta,\Bu),(\xi',\eta',\Bv)) \in \Hom(\Phi_{qD}, \Phi_{E \otimes \K}; \Bd) \times \Hom(\Phi_{qD}, \Phi_{E \otimes \K}; \Bd'): \xi = \xi', \eta = \eta'\}.
    \end{equation*}
    Then there exists a Borel map
    \begin{equation*}
    \wh +: \operatorname{Summable}(\Phi_D,\Phi_E;\Bd,\Bd') \to \Hom(\Phi_{qD},\Phi_{E \otimes \K};\Bd'')
    \end{equation*}
    written $\fu \wh + \fv$, such that, for any $(\fu,\fv) \in \operatorname{Summable}(\Phi_D,\Phi_E;\Bd,\Bd')$, we have 
    \begin{equation*}
    [\cl \Te^{q,\mathcal{K}}_{\fu \wh + \fv}] = [\cl \Te^{q,\mathcal{K}}_\fu] + [\cl \Te^{q,\mathcal{K}}_\fv] \in KK(D/\Phi_D(\xi), E/\Phi_E(\eta)).
    \end{equation*}
\end{lemma}
\begin{proof}
    First, by Proposition \ref{Proposition Change of Basis}, we may assume $\Bd = \Bd' = \Bd''$. Consider the map
    \begin{equation*}
    \wh +_0: \operatorname{Summable}(\Phi_D,\Phi_E;\Bd,\Bd) \to \Hom(\Phi_{qD}, \Phi_{E \otimes \K \otimes M_2};\Bd)
    \end{equation*}
    \begin{equation*}
    \bigl((\xi,\eta,(u_n)_{n\ge 0}), (\xi,\eta,(v_n)_{n \ge 0})\bigr) \mapsto \bigl(\xi,\eta, (u_n \otimes e_{11} + v_n \otimes e_{22})_{n \ge 0}\bigr).
    \end{equation*}
    Clearly $\wh +_0$ is Borel, and up to the natural identifications, codes the map $(\phi,\psi) \mapsto \phi +_0 \psi$. Next, a straightforward computation shows that 
    \begin{equation*}
    \begin{tikzcd}
E \otimes \K \otimes M_2 \arrow[rr, "\id_E \otimes \kappa"] \arrow[dd, "\pi_\eta \otimes \id_{\K \otimes M_2}"'] &  & E \otimes \K \arrow[dd, "\pi_\eta \otimes \id_\K"] \\
 &  &    \\
E/\Phi_E(\eta) \otimes \K \otimes M_2 \arrow[rr, "\id_{E/\Phi_E(\eta)} \otimes \kappa"'] &  & E/\Phi_E(\eta) \otimes \K 
\end{tikzcd}
    \end{equation*}

    is a commutative diagram. Thus applying Theorem \ref{Theorem Pre/Post Composition Borel}  and Lemma \ref{Lemma KK Morphism Transfer}, we get a Borel map
    \begin{equation*}
    \wh {(\id \otimes \kappa)}: \Hom(\Phi_{qD}, \Phi_{E \otimes \K \otimes M_2};\Bd) \to \Hom(\Phi_{qD}, \Phi_{E \otimes \K};\Bd)
    \end{equation*}
    which implements post-composition with $\id_{E/\Phi_E(\eta)} \otimes \kappa$. Then define
    \begin{equation*}
    \fu \wh + \fv \coloneqq  \wh {(\id \otimes \kappa)} (\fu \wh +_0 \fv).
    \end{equation*}
    Then $\wh +$ is Borel, and by construction of $\wh +_0$ and $ \wh {(\id \otimes \kappa)}$, we have
    \begin{equation*}
    [\cl \Te^{q,\mathcal{K}}_{\fu \wh + \fv}] = [(\id_{E/\Phi_E(\eta)} \otimes \kappa)\circ (\cl \Te^{q,\mathcal{K}}_\fu +_0 \cl \Te^{q,\mathcal{K}}_\fv)] = [\cl \Te^{q,\mathcal{K}}_\fu] + [\cl \Te^{q,\mathcal{K}}_\fv].
    \end{equation*}
\end{proof}

\nparagraph{The category $\mathsf{KK}(\Phi_D)$.}\label{Paragraph KK parametrization}
Let $\Phi_D$ be an $X$-indexing of $\I(D)$. We then define the category ${\sf KK}(\Phi_D)$ to be the full subcategory of ${\sf KK}$ whose objects are exactly those C*-algebras $A$ which are $KK$-equivalent to a C*-algebra of the form $D/\Phi_D(\xi)$ for some $\xi \in X$. Note that $\mathsf{KK}(\Phi_D)$ is a preadditive category  and
the functor $KK:\Csep \to \mathsf{KK}$ corestricts to a functor
\begin{equation*}
    KK \vert_{\Phi_D}: \sC^\ast(\Phi_D) \to \mathsf{KK}(\Phi_D).
\end{equation*}

Moreover, $\mathsf{KK}(\Phi_D)$ is an additive category if and only if the following two conditions are satisfied:
\begin{enumerate}
    \item There exists $\xi_0 \in X$ such that $D/\Phi_D(\xi_0) \cong_{KK} 0$, and
    \item For any $\xi,\eta \in X$, there exists $\zeta \in X$ such that $D/\Phi_D(\zeta) \cong_{KK} D/\Phi_D(\xi) \oplus D/\Phi_D(\eta)$.
\end{enumerate}
\begin{definition}
Let $\Phi_D$ be an $X$-indexing of $\mathcal{I}(D)$. We call $\Phi_D$ {\it $KK$-additively closed} if the above two conditions are satisfied, or equivalently, if $\mathsf{KK}(\Phi_D)$ is an additive category.
\end{definition}

\noindent\refstepcounter{theorem}
\textbf{\thetheorem \ The parametrization $\mathtt{Param}_{\mathsf{KK}}$. }  \enspace  \label{Paragraph Param KK} Furthermore, $\Phi_D$ (along with some fixed dense sequences $\Bd_0 \in D^\bN$ and $ \Bd \in (qD)^\bN$) naturally induces a weak Borel parametrization of $\mathsf{KK}(\Phi_D)$. Indeed, as we have already seen, $(X,C^\ast_{\Phi_D})$ parametrizes the objects of $\mathsf{KK}(\Phi_D)$, and the morphisms are parametrized by $(\Hom(\Phi_{qD},\Phi_{D \otimes \K}; \Bd), [\cl \Te])$. Composition is parametrized by the map $\wh \times$ from Theorem \ref{Theorem Kasparov Product Borel}. The identity map can be parametrized as follows: Using the fixed $\Bd_0 \in D^\bN$, let 
\begin{equation*}
    \wh {KK}: \Hom(\Phi_D,\Phi_D;\Bd_0) \to \Hom(\Phi_{qD}, \Phi_{D \otimes \K};\Bd)
\end{equation*}
be the map from Lemma \ref{Lemma KK Functor Borel}. Then define
\begin{equation*}
    \wh \id: X \to \Hom(\Phi_{qD}, \Phi_{D \otimes \K};\Bd) \quad\text{given by}\quad \wh \id(\xi) = \wh{KK}(\xi,\xi,\Bd_0).
\end{equation*}
Again we are using a slight abuse of notation as $\wh \id$ depends on both $\Bd_0$ and $\Bd$. Clearly $\Te_{(\xi,\xi,\Bd_0)} = \id_{D/\Phi_D(\xi)}$, and hence by the properties of $\wh{KK}$, we have that $[\cl \Te^{q,\mathcal{K}}_{\wh \id(\xi)}] = KK(\id_{D/\Phi_D(\xi)})$. Then 
\begin{equation*}
    \mathtt{Param}_{\mathsf{KK}}(\Phi_D;\Bd_0,\Bd) \coloneqq (X,\Hom(\Phi_{qD},\Phi_{D \otimes \K};\Bd), C^\ast_{\Phi_D}, [\cl \Te^{q,\mathcal{K}}], \wh\times, \wh \id)
\end{equation*}
is a weak parametrization of the category $\mathsf{KK}(\Phi_D)$. Note that $\widehat{\times}$ might not be associative, so we only get a weak parametrization. The additive structure on $\mathsf{KK}(\Phi_D)$ is also weakly parametrized. Indeed, the zero map can be parametrized by 
\begin{equation*}
    \wh 0: X\times X \to \Hom(\Phi_{qD},\Phi_{D \otimes \K};\Bd) \quad\text{given by}\quad \wh 0(\xi,\xi') = \wh {KK}(\xi,\xi',(0)_{n \ge 0}).
\end{equation*}
Lastly, addition is parametrized by the map $\wh +$ from Lemma \ref{Lemma addition Borel}.
It follows that
\begin{equation*}
    \mathtt{Param}^+_{\mathsf{KK}}(\Phi_D;\Bd_0,\Bd) \coloneqq (X,\Hom(\Phi_{qD},\Phi_{D \otimes \K};\Bd), C^\ast_{\Phi_D}, [\cl \Te^{q,\mathcal{K}}], \wh\times, \wh \id, \wh +, \wh 0)
\end{equation*}
is a weak additive standard Borel parametrization of $\mathsf{KK}(\Phi_D)$.

\begin{example}\label{Example KK-equivalence categories}
    Let $\Phi_D$ be an $X$-indexing of $\I(D)$, and let $\Bd_0 \in D^\bN$ and $\Bd \in (qD)^\bN$ be dense sequences.
    \begin{enumerate}
        \item If $D= U$ is surjectively universal and $\Phi_U$ is strict, then $\Phi_U$ is $KK$-additively closed, and $\mathtt{Param}_{\mathsf{KK}}^+(\Phi_U;\Bd_0,\Bd)$ is a weak additive standard Borel parametrization of $\mathsf{KK}$.
        \item Let $Q = [0,1]^\bN$ and fix some point $p \in Q$. Let $D= C_0(Q \setminus \{p\})$ and note that every separable commutative C*-algebra is a quotient of $D$. Let $\Phi_D$ be a strict $X$-indexing of $\I(D)$. Then $\Phi_D$ is $KK$-additively closed, and $\mathtt{Param}_{\mathsf{KK}}^+(\Phi_D;\Bd_0,\Bd)$ is a weak additive standard Borel parametrization of the full subcategory of $\mathsf{KK}$ whose objects consist of those separable C*-algebras $KK$-equivalent to a commutative C*-algebra, or in other words, those separable C*-algebras satisfying the UCT.
    \end{enumerate}
\end{example}


\begin{lemma}\label{Lemma KK-equality analytic}
    Let $\Phi_D$ be an $X$-indexing of $\I(D)$ and let $\Phi_E$ be a $Y$-indexing of $\I(E)$. Let $\Bd \in (qD)^\mathbb{N}$ be a dense sequence. Define an equivalence relation $\mathrm{EqHom}_{KK}$ on $\Hom(\Phi_{qD},\Phi_{E \otimes \mathcal{K}}; \Bd)$ by
    \begin{equation*}
    (\fu,\fu') \in \mathrm{EqHom}_{KK} \iff \xi = \xi', \eta = \eta', \text{ and } [\overline{\Theta}^{q,\mathcal{K}}_{\mathfrak{u}}] = [\overline{\Theta}^{q,\mathcal{K}}_{\mathfrak{u}'}] \in KK\bigl(D/\Phi_D(\xi),E/\Phi_E(\eta)\bigr)
    \end{equation*}
    where $\fu = (\xi,\eta, \Bu)$ and $\fu' = (\xi', \eta', \Bu')$. Then $\mathrm{EqHom}_{KK}$ is analytic.
\end{lemma}
\begin{proof}
    Let $C_E = C\bigl([0,1], E \otimes \K\bigr)$, which we canonically identify with $C\bigl([0,1]\bigr) \otimes E \otimes \mathcal{K}$. Let $\Phi_{C_E}: Y \to \I(C_E)$ denote the naturally induced function, i.e.
\begin{equation*}
\Phi_{C_E}(\eta) = C\bigl([0,1], \Phi_E(\eta) \otimes \mathcal{K}\bigr) \vartriangleleft C_E.
\end{equation*}
This is a $Y$-indexing of $C_E$.
Note that $\Phi_{C_E}$ is Borel by Theorem \ref{Theorem Max Tensor Free Product Borel}. Next, for $i=0,1$ and $\eta \in Y$, let
\begin{equation*}
\mathrm{ev}_i: C_E \to E\otimes \mathcal{K} 
\quad \text{and} \quad
\mathrm{ev}_i^\eta: C\bigl([0,1], E/\Phi_E(\eta) \otimes \mathcal{K}\bigr) \to E/\Phi_E(\eta) \otimes \mathcal{K}
\end{equation*}
denote the evaluation maps at $i$.
Note that if $\eta \in Y$, then $\mathrm{ev}_i(\Phi_{C_E}(\eta)) \subseteq \Phi_{E \otimes \mathcal{K}}(\eta)$, and hence each $\mathrm{ev}_i$ induces a *-homomorphism
\begin{equation*}
\overline{\mathrm{ev}}_i^\eta: C_E/\Phi_{C_E}(\eta) \to (E \otimes \mathcal{K})/\Phi_{E \otimes \mathcal{K}}(\eta).
\end{equation*}
These maps fit into the commutative diagram
\begin{equation*}
\begin{tikzcd}
C_E \arrow[d] \arrow[rr, "\mathrm{ev}_i"]                                             &  & E \otimes \mathcal{K} \arrow[d]                                              \\
C_E/\Phi_{C_E}(\eta) \arrow[d, "\sim"'] \arrow[rr, "\overline{\mathrm{ev}}_i^\eta"]              &  & (E \otimes \mathcal{K})/\Phi_{E \otimes \mathcal{K}}(\eta) \arrow[d, "\sim"] \\
{C\bigl([0,1],E/\Phi_E(\eta) \otimes \mathcal{K}\bigr)} \arrow[rr, "\mathrm{ev}_i^\eta"] &  & E/\Phi_E(\eta) \otimes\mathcal{K}.             
\end{tikzcd}
\end{equation*}
Thus Theorem \ref{Theorem Pre/Post Composition Borel} and Lemma \ref{Lemma KK Morphism Transfer} give Borel maps
\begin{equation*}
\widehat{\mathrm{ev}}_i: \Hom(\Phi_{qD}, \Phi_{C_E};\Bd) \to \Hom(\Phi_{qD}, \Phi_{E \otimes \mathcal{K}}; \Bd)
\end{equation*}
such that 
\begin{equation*}
\overline{\Theta}^{q,\mathcal{K}}_{\widehat{\mathrm{ev}}_i(\fh)} = \mathrm{ev}_i^\eta\circ \overline{\Theta}^{q,C[0,1] \otimes \mathcal{K}}_{\fh} \quad \text{ for all }  \fh = (\xi,\eta,\Bh) \in \Hom(\Phi_{qD},\Phi_{C_E}; \Bd)
\end{equation*}
Next, define an equivalence relation $\mathrm{EqHom}$ on $\Hom(\Phi_{qD}, \Phi_{E \otimes \mathcal{K}};\Bd)$ by
\begin{equation*}
(\fu,\fu') \in \mathrm{EqHom} \iff \xi = \xi', \eta = \eta', \text{ and }\overline{\Theta}^{q,\mathcal{K}}_\fu = \overline{\Theta}^{q,\mathcal{K}}_{\fu'}
\end{equation*}
where $\fu = (\xi,\eta, \Bu)$ and $\fu' = (\xi',\eta', \Bu')$. Note that if $\xi = \xi'$ and $\eta = \eta'$, then
\begin{equation*}
\overline{\Theta}^{q,\mathcal{K}}_\fu = \overline{\Theta}^{q,\mathcal{K}}_{\fu'} \iff \|u_n - u_n' + \Phi_{E \otimes \mathcal{K}}(\eta)\|_{E \otimes {\ensuremath {\mathcal{K}}}/\Phi_{E \otimes {\ensuremath {\mathcal{K}}}}(\eta)} = 0 \text{ for all }n \ge 0.
\end{equation*}
Thus $\mathrm{EqHom}$ is Borel. Lastly, note that if $\xi=\xi'$ and $\eta =\eta'$, then
\begin{align*}
[\overline{\Theta}^{q,\mathcal{K}}_\fu] = [\overline{\Theta}_{\fu'}^{q, \mathcal{K}}]\  & \iff \  \begin{gathered}
    \exists H: q(D/\Phi_D(\xi)) \to C\bigl([0,1], E/\Phi_E(\eta) \otimes \mathcal{K}\bigr) \text{ such that}\\
    \mathrm{ev}_0^\eta \circ H = \overline{\Theta}^{q,\mathcal{K}}_\fu \text{ and } \mathrm{ev}_1^\eta \circ H  = \overline{\Theta}^{q,\mathcal{K}}_{\fu'}
\end{gathered}\\
&  \iff \ \begin{gathered}
    \exists \fh \in \Hom(\Phi_{qD},\Phi_{C_E};\Bd) \text{ such that} \\
    (\widehat{\mathrm{ev}}_0(\fh),\fu)\in \mathrm{EqHom}, \text{ and } (\widehat{\mathrm{ev}}_1(\fh), \fu') \in \mathrm{EqHom}.
\end{gathered}
\end{align*}
It follows that $\mathrm{EqHom}_{KK}$ is analytic.
\end{proof}

We next give the formal statement and proof of Theorem \ref{Main Theorem 2}.

\begin{theorem}\label{Theorem KK Param Good}
    Let $\Phi_D$ be a $KK$-additively closed $X$-indexing of $\I(D)$. For any dense sequences $\Bd_0 \in D^\bN$ and $ \Bd \in (qD)^\bN$, the tuple $\mathtt{Param}^+_{\mathsf{KK}}(\Phi_D;\Bd_0,\Bd)$ is a weakly good, weak additive Borel parametrization of $\mathsf{KK}(\Phi_D)$.  Moreover, the functor $KK\vert_{\Phi_D}$ is Borel in the parametrizations 
    \begin{equation*}
\bigl(\mathtt{Param}(\Phi_D;\Bd_0), \mathtt{Param}_{\mathsf{KK}}(\Phi_D;\Bd_0,\Bd)\bigr).
    \end{equation*}
    A Borel implementation is $(\mathrm{id}_X, \widehat{KK}, (KK(\mathrm{id}_{D/\Phi_D(\xi)}))_{\xi \in X})$ where $\widehat{KK}$ is the Borel map from Lemma \ref{Lemma KK Functor Borel}.
\end{theorem}
\begin{proof}
    As discussed in \ref{Paragraph Param KK}, $\mathtt{Param}_{\mathsf{KK}}(\Phi_D)$ is a weak additive parametrization. Lemma \ref{Lemma KK Functor Borel} shows exactly that $KK \vert_{\Phi_D}$ is Borel with the specified implementation.
The only thing that remains to be shown is that $\mathtt{Param}_{\mathsf{KK}}(\Phi_D; \mathbf{d}_0, \mathbf{d})$ is weakly good. Write 
\[
\operatorname{Iso}_{\mathsf{KK}(\Phi_D)} = \{\mathfrak{u} \in \operatorname{Hom}(\Phi_{qD}, \Phi_{D \otimes \mathcal{K}}; \mathbf{d}): [\overline{\Theta}^{q,\mathcal{K}}_{\mathfrak{u}}]\text{ is an isomorphism}\}.
\]
We need to show this is analytic. Let $\mathfrak{u} = (\xi,\xi'; \mathbf{u}) \in \operatorname{Hom}(\Phi_{qD}, \Phi_{D \otimes \mathcal{K}}; \mathbf{d})$ and note that $[\overline{\Theta}^{q,\mathcal{K}}_{\mathfrak{u}}]$ is an isomorphism if and only if there exists $ \fu' \in Z[\xi', \xi]$ such that 
    \begin{equation*}
[\overline{\Theta}^{q,\mathcal{K}}_{\fu'}] \times [\overline{\Theta}^{q,\mathcal{K}}_{\fu}] = KK(\operatorname{id}_{D/\Phi_D(\xi)}) \text{ and } [\overline{\Theta}_{\fu}] \times [\overline{\Theta}_{\fu'}] = KK(\operatorname{id}_{D/\Phi_D(\xi')}).
    \end{equation*}
    Note that
    \begin{equation*}
    [\overline{\Theta}^{q,\mathcal{K}}_{\fu'}] \times [\overline{\Theta}^{q,\mathcal{K}}_{\fu}] = KK(\operatorname{id}_{D/\Phi_D(\xi)})  \iff \bigl(\fu' \widehat{\times} \fu, \widehat{\operatorname{id}}(\xi)\bigr) \in \mathrm{EqHom}_{KK}
    \end{equation*}
    and 
    \begin{equation*}
    [\overline{\Theta}^{q,\mathcal{K}}_{\fu}] \times [\overline{\Theta}^{q,\mathcal{K}}_{\fu'}] = KK(\operatorname{id}_{D/\Phi_D(\xi')})  \iff \bigl(\fu \widehat{\times} \fu', \widehat{\operatorname{id}}(\xi')\bigr) \in \mathrm{EqHom}_{KK}.
    \end{equation*}
    Then we have
    \begin{equation*}
          \mathfrak{u} \in \operatorname{Iso}_{\mathsf{KK}(\Phi_D)} \quad  \iff \quad
         \begin{gathered}
              \exists \fu' \in \operatorname{Hom}(\Phi_{qD},\Phi_{D \otimes \mathcal{K}} ; \mathbf{d})[\xi',\xi], \text{ such that } \\
             \bigl(\fu' \widehat{\times} \fu,\widehat{\operatorname{id}}(\xi)\bigr) \in \mathrm{EqHom}_{KK}, \text{ and } \bigl(\fu \widehat{\times} \fu', \widehat{\operatorname{id}}(\xi')\bigr) \in \mathrm{EqHom}_{KK}.
         \end{gathered}
\end{equation*}
Since $\widehat{\times}$ and $\widehat{\id}$ are Borel, the conditions $\fu\in Z[\xi,\xi']$ and $\fu'\in Z[\xi',\xi]$ are Borel, and $\mathrm{EqHom}_{KK}$ is analytic by Lemma \ref{Lemma KK-equality analytic}, it follows that $\operatorname{Iso}_{\mathsf{KK}(\Phi_D)}$ is analytic.
\end{proof}

As a corollary we obtain a concrete proof of the fact, originally proved by Pi, Szachniewicz, and Tartarotti \cite[Theorem E]{pi-2026-gametheoretic-unital-classification-theorem} that $KK$-equivalence is analytic. Consequently, we also obtain a  proof that the class of separable C*-algebras satisfying the UCT is analytic.

\begin{corollary}\label{theorem KK-equiv analytic}
    Let $\Phi_D$ be a $KK$-additively closed $X$-indexing of $\I(D)$.  Define an equivalence relation $\mathrm{Eq}_{KK}$ on $X$ by
    \begin{equation*}
    (\xi,\xi') \in \mathrm{Eq}_{KK} \iff D/\Phi_D(\xi) \cong_{KK} D/\Phi_D(\xi')
    \end{equation*}
    where $\cong_{KK}$ denotes $KK$-equivalence.  Then $\mathrm{Eq}_{KK}$ is analytic.
\end{corollary}
\begin{proof}
Using notation as in the proof of Theorem \ref{Theorem KK Param Good},
\[
(\xi,\xi') \in \mathrm{Eq}_{KK} \iff \exists \mathfrak{u} \in \mathrm{Iso}_{\mathsf{KK}(\Phi_D)} \cap \operatorname{Hom}(\Phi_{qD}, \Phi_{D \otimes \mathcal{K}} ; \mathbf{d})[\xi',\xi]
\]
Analyticity of $\mathrm{Eq}_{KK}$ then follows immediately from analyticity of $\mathrm{Iso}_{\mathsf{KK}(\Phi_D)}$.
\end{proof}

Recall from \ref{Parametrization Xi} that $\Xi$ is a standard Borel parametrization of the objects of $\Csep$, and equivalent to the induced parametrization of any strict indexing of any surjectively universal C*-algebra by Theorem \ref{Theorem I(U) equivalent parametrization main}.

\begin{corollary}\label{Corollary UCT Analytic}
    Let $U$ be surjectively universal and let $\Phi_U$ be a strict $X$-indexing of $\I(U)$. Then the set
   \begin{equation*}
    X_{\mathrm{UCT}} \coloneqq\{ \xi \in X: C^\ast_{\Phi_U}(\xi)\text{ satisfies the UCT} \}
   \end{equation*}
   is an analytic subset of $X$. Similarly,
   \begin{equation*}
    \{\delta \in \Xi: A_\delta\text{ satisfies the UCT}\}
   \end{equation*}
   is an analytic subset of $\Xi$.
\end{corollary}
\begin{proof}
    Note that $\xi \in X_{\mathrm{UCT}}$ if and only if $U/\Phi_U(\xi)$ is $KK$-equivalent to a commutative C*-algebra. Note that the set
    \begin{equation*}
    X_{\mathrm{Comm}} \coloneqq \{\xi \in X: U/\Phi_U(\xi)\text{ is commutative}\}
    \end{equation*}
    is Borel, for if $(u_n)_{n \ge 0}$ is a fixed dense sequence in $U$, then 
    \begin{equation*}
    U/\Phi_U(\xi)\text{ is commutative} \iff \|[u_m,u_n] + \Phi_U(\xi)\| = 0 \text{ for all } m,n \ge 0.
    \end{equation*}
    Hence $
    \xi \in X_{\mathrm{UCT}}$ if and only if there exists $\xi' \in X_{\mathrm{Comm}}$ such that $(\xi,\xi') \in \mathrm{Eq}_{KK}$.
    It then follows from Corollary \ref{theorem KK-equiv analytic} that $X_{\mathrm{UCT}}$ is analytic.
    
    \medskip
    
    Lastly,
    by Theorem \ref{Theorem I(U) equivalent parametrization main}, $\Xi$ is equivalent, as a parametrization of the objects of $\Csep$, to the parametrization induced by $\Phi_U$, hence 
    $\bigl\{\delta \in \Xi: A_\delta\text{ satisfies the UCT}\bigr\}$
    is also an analytic set. 
\end{proof}

Corollaries \ref{theorem KK-equiv analytic} and \ref{Corollary UCT Analytic} together complete the proof of Theorem \ref{Main Theorem 3}.

\begin{remark}
Although Corollary \ref{Corollary UCT Analytic} and Example \ref{Example KK-equivalence categories} (2) concern the same class of C*-algebras, they assert different kinds of descriptive-set-theoretic statements. Example \ref{Example KK-equivalence categories} (2) gives a standard Borel parametrization of the full subcategory of $\mathsf{KK}$ whose objects are separable C*-algebras satisfying the UCT and whose morphism sets are the corresponding $KK$-groups. In contrast, Corollary \ref{Corollary UCT Analytic} is a statement about the complexity of the UCT property inside a fixed ambient parametrization: it shows that the set of $\xi \in X$ for which $U/\Phi_U(\xi)$ satisfies the UCT, and equivalently the corresponding set of codes in $\Xi$, is analytic.
\end{remark}

\appendix
\section{Deferred proofs}\label{Appendix A}

In this appendix, we include the full proofs of results whose proofs were omitted above.  \\

Many proofs rely on Castaing's selection theorem, which we state here for completeness. A proof can be found in \cite[Proposition 5.2.7]{srivastava-1998-course-borel-sets}.\\

\begin{theorem}[Castaing's Selection Theorem]\label{Thm Castaing's Selection Theorem}
Let $(T,\Sigma)$ be a measurable space, let $X$ be a Polish space, and equip $\F(X)$ with the Effros-Borel structure. Suppose
    $$F: T \to \F(X)$$
    is measurable and $F(t) \ne \emptyset$ for all $t \in T$. Then there exists a sequence $f_n: T\to X$ of measurable functions such that 
    $$\cl{\{f_n(t): n \ge 1\}} = F(t) \quad \FORAL t \in T.$$
\end{theorem}

\begin{proof}[Proof of Lemma {\ref{lemma distance Borel}}]
    Applying Castaing's selection theorem to the inclusion map $\F(X)\setminus\{\emptyset\} \to \F(X)$,  there exist Borel maps
    \begin{equation*}
        s_n: \F(X) \to X \tag*{\ensuremath{(n \ge 0)}}
    \end{equation*}
    such that $\{s_n(F): n\ge 0\}$ is dense in $F$ for all $F \in \F(X)$. Then 
    $$d(x,F)= \inf_{n \ge 0} d(x, s_n(F)).$$
    For each $n$, the function $(x,F) \mapsto d(x,s_n(F))$ is Borel as $s_n$ is Borel and the metric $d$ is continuous, hence $(x,F) \mapsto d(x,s_n(F))$ is Borel as taking countable infimum preserves Borelness. 
\end{proof}

\begin{proof}[Proof of Proposition \ref{Proposition I(A) is Borel}]
       For notation's sake, given $a \in A$ and $F \in \F(A)$ let 
    $$\de_a(F) = d(a,F) = \inf_{b \in F} \|a-b\|.$$
    By Lemma \ref{lemma distance Borel}, $\de_a$ is Borel in $F$. Moreover, for fixed $F$, the map $a \mapsto \de_a(F)$ is 1-Lipschitz, i.e. $|\de_a(F) - \de_b(F)\| \le \|a-b\|$ for all $a,b \in A, F \in \F(A)$. Next, let $\{a_n:n \ge 1\}$ be a countable dense subset of $A$. Then, if $F \in \F(A)$, I claim that
    \begin{enumerate}[label=(\arabic*)]
        \item $F$ is closed under scaling if and only if for any $j \ge 1, \la \in \bQ[i]$, we have $\de_{\la a_j}(F) \le |\la| \de_{a_j}(F),$
        \item $F$ is closed under addition if and only if for all $j,k \ge 1$ we have $\de_{a_j + a_k} \le \de_{a_j} + \de_{a_k}$,
        \item $F$ is closed under left multiplication by elements of $A$ if and only if for all $j,k \ge 1$ we have $\de_{a_ia_j} \le \|a_i\|\de_{a_j}$.
        \item $F$ is closed under right multiplication by elements of $A$ if and only if for all $j,k \ge 1$ we have $\de_{a_ia_j} \le \de_{a_i}\|a_j\|$.
        \item $F$ is closed under adjoints if and only if for all $j \ge 1$, we have $\de_{a_j^\ast} \le \de_{a_j}$.
    \end{enumerate}
     We prove (3); the other cases are similar. We first prove that $F$ is closed under left multiplication by elements of $A$ if and only if $\de_{ab}(F) \le \|a\| \de_b(F)$ for all $a,b \in A$. Indeed, if $F$ is closed under left multiplication by $A$,  then given $a,b \in A$, for any $\e>0$ we can pick $y \in F$ such that $\|y - b\| < \e + \de_b(F)$. Note that $ay \in F$. Then 
    $$\de_{ab}(F) \le \|ab - ay\| \le \|a\|\|b-y\| \le \|a\|(\e + \de_b(F))$$
    Taking $\e \to 0$, we conclude that $\de_{ab}(F) \le \|a\| \de_b(F)$. Conversely, if $\de_{ab}(F) \le \|a\| \de_b(F)$ for all $a,b \in A$, then given $x \in F$ and $a \in A$, we have
    $$\de_{ax} (F)\le \|a\| \de_x(F) = \|a\| \cdot 0 = 0.$$
    Hence $ax \in F$. \\
    
    Next we prove (3). The forward direction follows from what was just proven. For the converse, assume that for any $j,k \ge 1$ we have $\de_{a_ja_k} (F)\le \|a_j\|\de_{a_k} (F)$. Let $a \in A, x \in F$, and by density, pick sequences $(a_{j_n})_{n\ge 1}, (a_{k_n})_{n \ge 1}$ such that $a_{j_n} \to a, a_{k_n} \to x$. Since $a \mapsto \de_a(F)$ is 1-Lipschitz, it follows that
    $$ \de_{ax} = \lim_{n \to \infty} \de_{a_{j_n}a_{k_n}}(F)  \le  \lim_{n \to \infty} \|a_{j_n}\| \de_{a_{k_n}}  =  \|a\|\de_x = 0.$$
    Hence $ax \in F$. As mentioned earlier, the proofs of (1), (2), (4) and (5) are similar.

    Finally, $F \in \F(A)$ is an ideal if and only if it satisfies conditions $(1)-(5)$, and each of these conditions is Borel.
\end{proof}

\begin{proof}[Proof of Theorem \ref{Theorem I(U) Equivalent Parametrization 1}]
    By Definition \ref{Def Object Parametrization} (5') it suffices to construct Borel monomorphisms $\I(U) \to \Xi$ and $\Xi \to \I(U)$. First, let $\mathbf u = (u_n)_{n=0}^\infty$ be the canonical generators of $U$. Define
$$\ap: \I(U) \to \Xi \quad\text{given by}\quad \ap(I)(j) = \|p_j(\Bu) + I\|_{U/I}$$
Note, by definition of $\Xi$, that $\ap(I)$ really is in $\Xi$ and not just in $\bR^\bN$. Recall that ${\mathcal{V}}$ is the free non-unital countable unnormed $\bQ[i]$-$\ast$-algebra. By definition of $I_{\ap(I)} \vartriangleleft \V$, we clearly have
$$\overline{\V/I_{\ap(I)}} \cong U/I$$
So $\ap$ is a homomorphism. The $j$-th coordinate of $\ap$ is the function
$$I \mapsto \|p_j(\Bu) + I\|_{U/I} = d(p_j(\Bu), I)$$
which is Borel by Lemma \ref{lemma distance Borel}
and hence $\ap$ is Borel as each coordinate function is. Lastly, we show $\ap$ is injective. Let $I,J \in \I(U)$ with $\ap(I) = \ap(J)$, and let $x \in I$. \\

By density of $\{p_j(\Bu): j \ge 0\}$, pick a sequence $(p_{j_n}(\Bu))_{n=1}^\infty$ such that $x = \lim_{n \to \infty} p_{j_n}(\Bu)$. Then 
$$\|x + J\|_{U/J} = \lim_{n \to \infty} \|p_{j_n}(\Bu) + J\|_{U/J} = \lim_{n \to \infty} \|p_{j_n}(\Bu) + I \|_{U/I} = \|x + I\|_{U/I} = 0$$
Hence $x \in J$, and so $I \sbq J$. By symmetry we conclude that $J \sbq I$ as well.\\

Next we construct a Borel monomorphism $\be: \Xi \to \I(U)$. Given $\de \in \Xi$, we get a C*-algebra 
$$f_\Xi (\de) \coloneqq \overline{\V / I_\de}.$$
Note that there is a natural map $\Te: \V \to f_\Xi(\de)$. Recalling that we can identify $\V$ with $\{p_j: j \ge 0\}$, for each $n$ consider the monomial $X_n \in \V$ and let $x_n^\de$ denote the image of $X_n \in \V$ under $\Te$. Since the monomials $\{X_m: m \ge 0\}$ generate $\V$ as a $\bQ[i]$-$\ast$-algebra, we see that $\{x_m^\de: m \ge 0\}$ generates $f_\Xi(\de)$ as a C*-algebra. Let $j(n)$ be the index such that $p_{j(n)} = X_n$, and note that, by definition of $\de$, we have 
$$\de(j(n)) = \|x_n^\de\|.$$
Next, let 
\begin{equation}\label{Proof Lemma parametrization Algebra Equivalence Eqn m_n}
    m_n(\de) = \min\{m \ge 1: 2^{-m} \|x_n^\de\| \le 1\} = \min\{m \ge 1: 2^{-m} \de(j(n)) \le 1\}
\end{equation}
and define
$$b_n^\de \coloneqq 2^{-m_n(\de)} x_n^\de$$
so that we still have  $C^\ast(b_0^\de, b_1^\de,\dots) = f_\Xi(\de)$, but we now also have $\|b_m^\de\| \le 1$ for all $m$. Next, let $0_\Xi$ denote the unique element of $\Xi$ which parametrizes the zero algebra. If $\de = 0_\Xi$, then we define $a_n^\de=0$ for all $n\ge0$.
Otherwise, for $\de \ne 0_\Xi$ define
$$n_0(\de) \coloneqq \min\{k \ge 0: \de(j(k))>0\}.$$
Note that $n_0$ is Borel on $\Xi \setminus \{0_\Xi\}$. Then for $\de \ne 0_\Xi$, define
$$z_\de \coloneqq b_{n_0(\de)}^\de.$$
Next, note that both $\Xi$, and $\{0,1\}^{\bZ_{\ge0}}$ with the product topology are uncountable standard Borel spaces, and hence there exists a Borel injection
$$c: \Xi \to \{0,1\}^{\bZ_{\ge0}} 
\quad\text{such that}\quad c(\de)(0) = 1 \quad\text{for all}\quad \de \in \Xi.$$
For $\de \ne 0_\Xi$, we then define
\begin{equation*}
    a_{2r}^\de = c(\de)(r) z_\de \qand a_{2r+1}^\de = b_r^\de \tag*{\ensuremath{(r \ge 0)}}.
\end{equation*}
Each $a_n^\de$ is a contraction. Moreover, if $\de \ne 0_\Xi$, then 
\begin{equation*}
    C^\ast(a_n^\de:n \ge 0) = C^\ast(b_r^\de: r \ge 0) = f_\Xi(\de)
\end{equation*}
because the odd subsequence $(a_{2r+1}^\de)_{r \ge 0}$ is exactly $(b_r^\de)_{r \ge 0}$. If $\de = 0_\Xi$ this equality is also true as $a_n^\de=0$ for all $n \ge 0$ in this case.
By the universal property of $U$, there exists a unique surjective $\ast$-homomorphism 
\begin{equation*}\pi_\de: U \to f_\Xi(\de) \quad\text{such that}\quad \pi_\de(u_n) = a_n^\de\tag*{\ensuremath{(n \ge 0)}}
\end{equation*}
Finally, define
$$\be(\de) = \ker \pi_\de.$$
By the first isomorphism theorem, we have
$$f_\Xi(\de) = C^\ast(a_0^\de,a_1^\de,\dots) = \Range (\pi_\de) \cong U/\ker \pi_\de = U/\be(\de).$$
Thus, we see that $\be$ is a homomorphism. To see $\be$ is injective, suppose $\de,\de' \in \Xi$ with $\be(\de) = \be(\de')$. First, if $\de = 0_\Xi$, then because $\be$ is a homomorphism, 
$$0 = f_\Xi(\de) \cong U/\be(\de) = U/\be(\de') \cong f_\Xi(\de').$$
Since there is a unique element of $\Xi$ which parametrizes the zero algebra, we conclude that $\de' = 0_\Xi$ as well. By symmetry, $\de = 0_\Xi$ if and only if $\de' = 0_\Xi$. Thus we may now assume $\de,\de' \ne 0_\Xi$. Then we have
\begin{equation*}
\|u_n + \be(\de)\|_{U/\be(\de)} = \|u_n + \be(\de')\|_{U/\be(\de')}  \tag*{\ensuremath{(n\ge0)}}.
\end{equation*}
But also, the map
$$U/\be(\de) \to C^\ast(a_n^\de: n \ge 0)$$
$$u_n + \be(\de) \mapsto a_n^\de$$
is a $\ast$-isomorphism, hence 
\begin{equation*}
    \|a_n^\de\| = \|u_n + \be(\de)\|_{U/\be(\de)} = \|u_n + \be(\de')\|_{U/\be(\de')} = \|a_n^{\de'}\| \tag*{\ensuremath{(n\ge0)}}.
\end{equation*}
Since $\de \ne 0_\Xi$, we have, by the definition of $n_0(\de)$, that $\|z_\de\| = \|b_{n_0(\de)}^\de\| >  0$. Moreover, since $c(\de)(0)= 1 = c(\de')(0)$, we have
\begin{equation*}
    \|z_\de\| = \|a_0^\de\| = \|a_0^{\de'}\| = \|z_{\de'}\|.
\end{equation*}
Next, for every $r \ge 0$,
\begin{equation*}
    c(\de)(r)\|z_\de\| = \|a_{2r}^\de\| = \|a_{2r}^{\de'}\| =c(\de')(r)\|z_{\de'}\| = c(\de')(r)\|z_\de\|.
\end{equation*}
Since $\|z_\de\| \ne 0$, we have $c(\de)(r) = c(\de')(r)$ for all $r \ge 0$, and hence $c(\de) = c(\de')$. By injectivity of $c$, we conclude that $\de = \de'$.\\

Lastly we show $\be$ is Borel. We need to show that $\be^{-1}(\I_V)$ is Borel where 
$$\I_V = \{I \in \I(U): I \cap V \ne \es\}$$
and $V \sbq U$ is open. It is enough to check on the countable basis of open balls $B(p(\Bu),r)$ where $p \in \P$ and $0 < r \in \bQ$. Note that, if $\de \in \Xi$, then 
\begin{align*}
   \be(\de) \cap B(p(\Bu),r) \ne \es & \iff d(p(\Bu), \be(\de)) < r \\
   & \iff r> \|\pi_\de(p(\mathbf u))\| \\
   & \iff r > \|p(\mathbf a^\de)\|
\end{align*}
where $\mathbf a^\de = (a_n^\de)_{n \ge 0}$. Hence
$$\be^{-1}(\I_{B(p(\mathbf u),r)}) = \{\de \in \Xi: r> \|p(\bf a^\de)\|\}.$$
Thus it suffices to show that the map
$$\de \mapsto \|p(\mathbf a^\de)\|$$
is Borel for all $p \in \P$. Fix $p \in \P$. Note that the map $m_n: \Xi \to \bN$ from (\ref{Proof Lemma parametrization Algebra Equivalence Eqn m_n}) is Borel. Next, extend $n_0$ to $\Xi$ by setting $n_0(0_\Xi)=0$, and define the Borel maps
$$e: \bN \times \Xi \to \bQ$$
given by
$$e(n,\de) = \begin{cases}
    0 & \IF \de = 0_\Xi, \\
    c(\de)(r) \cdot 2^{-m_{n_0(\de)}(\de)} & \IF \de\ne 0_\Xi,\  n = 2r, \\
    2^{-m_r(\de)} & \IF \de \ne 0_\Xi, \ n = 2r+1,
\end{cases}$$
and
$$M: \bN \times \Xi \to \bN$$
given by
$$M(n,\de) = \begin{cases}
0 & \IF \de = 0_\Xi,\\
    n_0(\de) & \IF \de \ne 0_\Xi, \ n= 2r,\\
    r & \IF \de \ne 0_\Xi, \ n =2r+1.
\end{cases}$$
Then
$$a_n^\de = e(n,\de) x_{M(n,\de)}^\de \quad \FORAL \de \in \Xi, n \ge 0.$$

Choose $N\ge0$ such that $p$ only involves the variables
$X_0,\dots,X_N$. Define
\[
q_\de
=
p\bigl(e(0,\de)X_{M(0,\de)},\dots,e(N,\de)X_{M(N,\de)}\bigr)
\in \mathcal P.
\]
We regard $\mathcal P$ as a countable standard Borel space via the fixed
enumeration $\mathcal P=\{p_0,p_1,\dots\}$, equivalently with its
discrete Borel structure. We claim that the map $
\de\mapsto q_\de$ is Borel. Indeed, define
\begin{equation*}
    F: \Xi \to \bQ^{N+1} \times \bN^{N+1}
\end{equation*}
given by 
\begin{equation*}
    F(\de) = \bigl(e(0,\de),\dots,e(N,\de),M(0,\de),\dots,M(N,\de)\bigr)
\end{equation*}
Then $F$ is a Borel map from $\Xi$ into the countable discrete space $\mathbb Q^{N+1}\times\mathbb N^{N+1}$.
Define
\begin{equation*}
    T:\mathbb Q^{N+1}\times\mathbb N^{N+1}\to\mathcal P
\end{equation*}
given by
\[
T(\lambda_0,\dots,\lambda_N,m_0,\dots,m_N)
=
p(\lambda_0X_{m_0},\dots,\lambda_NX_{m_N}).
\]
Since both the domain and codomain are countable standard Borel spaces, $T$
is Borel. Therefore
\[
\de\mapsto q_\de=T(F(\de))
\]
is Borel. Next, define
\[
d_p(\de)=\min\{j\ge0:p_j=q_\de\}.
\]
Then $d_p:\Xi\to\mathbb N$ is Borel. By construction,
\[
p(\mathbf a^\de)
=
q_\de(\mathbf x^\de)
=
p_{d_p(\de)}(\mathbf x^\de),
\]
where $\mathbf x^\de=(x_n^\de)_{n\ge0}$. 
Recall that $x_n^\de$ is the image of $X_n$ in $f_\Xi(\de)$, and that the norm of the image of $p_j$ is exactly $\de(j)$. 
Hence
\[
\|p(\mathbf a^\de)\|
=
\|p_{d_p(\de)}(\mathbf x^\de)\|
=
\de(d_p(\de)).
\]
Finally, the map $\de\mapsto \de(d_p(\de)) = \|p(\mathbf {a}^\de)\|$ is Borel, since for every
$r\in\mathbb R$,
\[
\{\de:\de(d_p(\de))<r\}
=
\bigcup_{j\ge0}
\bigl(\{\de:d_p(\de)=j\}\cap\{\de:\de(j)<r\}\bigr).
\]
Thus $\de\mapsto \|p(\mathbf a^\de)\|$ is Borel. As argued above, this implies $\be$ is Borel.
\end{proof}


Next, we need the following elementary lemma.

\begin{lemma}\label{Lemma Effros-Borel criteria}
    Let $S$ be a standard Borel space, let $X$ be a separable metric space, and let $(x_n)_{n \ge 0}$ be a dense sequence in $X$. Let
    \begin{equation*}
        \Gamma: S \to \F(X) \setminus \{\emptyset\}
    \end{equation*}
    be a function. Then $\Gamma$ is Borel if and only if the function
    \begin{equation*}
        \gamma_n: S \to \bR \quad\text{given by}\quad s \mapsto d(x_n,\Gamma(s))
    \end{equation*}
    is Borel for every $n \ge 0$.
\end{lemma}
\begin{proof}
    Suppose $\Gamma$ is Borel. Then for any $r>0$ and $n \ge 0$, we have
    \begin{align*}
        \{s \in S: d(x_n, \Gamma(s))<r\} &= \{s \in S: \Gamma(s) \cap B(x_n,r) \ne \emptyset\} \\
        &= \Gamma^{-1}(\{F \in \F(X): F \cap B(x_n,r) \ne \emptyset\}).
    \end{align*}
    Thus $\gamma_n$ is Borel.\\

    Conversely, suppose each $\gamma_n$ is Borel. We need to show that
    \begin{equation*}
    \{s \in S: \Gamma(s) \cap U \ne \emptyset\} \end{equation*}
    is Borel for any open subset $U \sbq X$. If $U = \emptyset$ then the above set is empty, and if $U = X$ then the above set is all of $S$ as $\Gamma(s) \ne \emptyset$ for all $s \in S$. Thus, we may assume that $U$ is a non-empty proper open subset of $X$. For each $j \ge 0$ with $x_j \in U$, define
    \begin{equation*}
        \de_j = d(x_j, X \setminus U)>0.
    \end{equation*}
    I claim that 
    \begin{equation*}
        \Gamma(s) \cap U \ne \emptyset
    \end{equation*}
    if and only if there exists $j \ge 0$ such that
    \begin{equation*}
        x_j \in U \qand d(x_j,\Gamma(s)) < \de_j.
    \end{equation*}
    Indeed, if $y \in \Gamma(s) \cap U$, choose $\e>0$ with $B(y,2\e) \sbq U$. By density, pick $j \ge 0$ such that $d(x_j,y)<\e$. Then $x_j \in U$ and
    \begin{equation*}
        d(x_j,\Gamma(s)) \le d(x_j,y) < \e \le d(x_j, X \setminus U) = \de_j.
    \end{equation*}
    Conversely, if $d(x_j,\Gamma(s)) < \de_j$, then choose $y \in \Gamma(s)$ with $d(x_j,y) < \de_j$. Then $y \in U$ as every point outside $U$ has distance at least $\de_j$ from $x_j$. Hence $\Gamma(s) \cap U \ne \emptyset$. It follows that
    \begin{equation*}
        \{s \in S: \Gamma(s) \cap U \ne \emptyset\} = \bigcup_{\substack{j\ge 0 \\ x_j \in U}} \{s \in S: d(x_j,\Gamma(s)) < d(x_j, X\setminus U)\}.
    \end{equation*}
    By assumption, the functions $s\mapsto d(x_j,\Gamma(s))$ are Borel. Therefore the displayed set is a countable union of Borel sets, and hence is Borel. We conclude that $\Gamma$ is Borel.
\end{proof}

\begin{proof}[Proof of Proposition \ref{Proposition Change of Basis}]
     For the sake of notation, write
     $$\Hom^T(\Phi_D,\Phi_E; \iota) = \Hom^T_\iota \qand \Hom^T(\Phi_D,\Phi_E;\iota') = \Hom^T_{\iota'}.$$ 
     Set $I_\xi = \Phi_D(\xi)$ and $ J_\eta = \Phi_E(\eta)$, and write
     $$\Te_T = \Te_T^{(\Phi_D,\Phi_E;\iota)} \qand \Te_T' = \Te_T^{(\Phi_D,\Phi_E; \iota')}.$$
     Let $q_\eta: E \to E/J_\eta$ be the quotient map.
     Lastly, write 
     $$\Te_{(t,\fu)}= [\Te_T]_{(t,\fu)}^{(\Phi_D,\Phi_E;\iota)} \qand\Te'_{(t,\fu)}= [\Te_T]_{(t,\fu)}^{(\Phi_D,\Phi_E;\iota')}. $$
     
     {\bf Claim 1:} For all $n \ge 0$, the map
     $$C_n^{\iota \to \iota}: \Hom^T_\iota \to \F(E)\setminus \{\emptyset\} \quad\text{given by}\quad (t,(\xi,\eta,\Bu)) \mapsto q_\eta^{-1}(\Te_{(t,(\xi,\eta,\Bu))}(\iota_n(t) + I_\xi)) $$
     is Borel.\\
    
     {\it Proof of claim 1.} 
     Define
    $$F_n^{\iota \to \iota}(t,(\xi,\eta,\mathbf u)) = q_\eta^{-1}(u_n + J_\eta) = \{y \in E: \|y - u_n + J_\eta\|_{E/J_\eta} = 0\}$$
    Note that $F_n^{\iota \to \iota}(t,(\xi,\eta,\Bu)) \sbq E$ is closed since $q_\eta$ is continuous, and $F_n^{\iota \to \iota}(t,\fu) \ne \es$ as $u_n \in F_n^{\iota \to \iota}(t,\fu)$. Moreover, the function
    $$F_n^{\iota \to \iota}:\Hom_{\iota}^T \to \F(E)$$
    is Borel. Indeed, fix a dense sequence $(e_j)_{j \ge 0}$ in $E$. Then for any $(t,\fu) \in \Hom^T_\iota$, one has
    \begin{equation*}
        d(e_j,F_n^{\iota \to \iota}(t,\fu)) = \|e_j - u_n + J_\eta\|_{E/J_\eta}.
    \end{equation*}
    The function $(t,\fu) \mapsto \|e_j - u_n + J_\eta\|_{E/J_\eta}$ is Borel by Lemma \ref{lemma distance Borel}, and hence by Lemma \ref{Lemma Effros-Borel criteria} we conclude that $F_n^{\iota \to \iota}$ is Borel. Lastly, by definition of $\Te_{(t,\fu)}$ we have 
    $$\Te_{(t,\fu)}(\iota_n(t) + I_\xi) = u_n + J_\eta \quad \FORAL (t,\fu) = (t,(\xi,\eta,\Bu)) \in \Hom_\iota^T, n\ge 0.$$
    Hence
    $$F_n^{\iota \to \iota}(t,\fu) = q_\eta^{-1}(u_n + J_\eta) = q_\eta^{-1}(\Te_{(t,\fu)}(\iota_n(t) + I_\xi)) = C_n^{\iota \to \iota}(t,\fu),$$
    which proves the claim.\\

    {\bf Claim 2:} For all $n \ge 0$, the map
     $$C_n^{\iota \to \iota'}: \Hom_\iota^T \to \F(E)\setminus \{\emptyset\} \quad\text{given by}\quad (t,(\xi,\eta,\Bu)) \mapsto q_\eta^{-1}(\Te_{(t,(\xi,\eta,\Bu))}(\iota_n'(t) + I_\xi)) $$
     is Borel.\\
    
     {\it Proof of claim 2.} Given $n,k \ge 0$ and $\xi \in X$, define
     \[m_{n,k}(t,\xi) = \min \bigl\{m \ge 0: \|p_m(\iota(t)) - \iota_n'(t) + I_\xi\|_{D/I_\xi} < 2^{-k}\bigr\}\]
    which is Borel by an application of Lemma \ref{lemma distance Borel}. Moreover, $m_{n,k}(t,\xi)$ always exists as $\{p_m(\iota(t)): m \ge 0\}$ is dense in $D$, hence its image is dense in $D/I_\xi$. Then define 
    $$r_{n,k}(t,\xi) = p_{m_{n,k}(t,\xi)}(\iota(t)) \in D$$
    so that 
    \begin{equation}\label{eqn Change of Basis 1}
        \|r_{n,k}(t,\xi) - \iota_n'(t) + I_\xi\|_{D/I_\xi} < 2^{-k} \quad \FORAL n,k \ge0.
    \end{equation}
    Also, for $(t,\fu) = (t,(\xi,\eta,\Bu)) \in \Hom_\iota^T$, define
    \[
        a_{n,k}(t,\fu) = p_{m_{n,k}(t,\xi)}(\Bu) \in E.
    \]
    We now prove directly that $C_n^{\iota \to \iota'}$ is Borel. Fix a dense sequence $(e_j)_{j \ge 0}$ in $E$. By Lemma \ref{Lemma Effros-Borel criteria}, it suffices to prove
    that, for each $j \ge 0$, the function
    \[
        (t,\fu) \mapsto d(e_j,C_n^{\iota \to \iota'}(t,\fu))
    \]
    is Borel.
    First note that, by definition of $\Te_{(t,\fu)}$ and $r_{n,k}$,
    \[
        a_{n,k}(t,\fu)+J_\eta
        =
        \Te_{(t,\fu)}(r_{n,k}(t,\xi)+I_\xi)
        \quad \FORAL (t,\fu) \in \Hom_\iota^T,\ k\ge 0.
    \]
    Hence
    \begin{align*}
        \|a_{n,k}(t,\fu)+J_\eta
        -\Te_{(t,\fu)}(\iota_n'(t)+I_\xi)\|_{E/J_\eta}
        &=
        \|\Te_{(t,\fu)}(r_{n,k}(t,\xi)-\iota_n'(t)+I_\xi)\|_{E/J_\eta} \\
        &\le
        \|r_{n,k}(t,\xi)-\iota_n'(t)+I_\xi\|_{D/I_\xi} \\
        &< 2^{-k},
    \end{align*}
    where the last inequality follows from \eqref{eqn Change of Basis 1}. Thus
    \[
        \lim_{k \to\infty} a_{n,k}(t,\fu)+J_\eta=
        \Te_{(t,\fu)}(\iota_n'(t)+I_\xi)
        \quad\text{in } E/J_\eta.
    \]
    Therefore, for each $j \ge 0$,
    \begin{align*}
        d(e_j,C_n^{\iota \to \iota'}(t,\fu))
        &=
        d\bigl(e_j,q_\eta^{-1}(\Te_{(t,\fu)}(\iota_n'(t)+I_\xi))\bigr) \\
        &=
        \|e_j+J_\eta-\Te_{(t,\fu)}(\iota_n'(t)+I_\xi)\|_{E/J_\eta} \\
        &=
        \lim_{k\to\infty}
        \|e_j-a_{n,k}(t,\fu)+J_\eta\|_{E/J_\eta}.
    \end{align*}
    For each fixed $k$, the function
    \[
        (t,\fu)\mapsto \|e_j-a_{n,k}(t,\fu)+J_\eta\|_{E/J_\eta}
    \]
    is Borel by Lemma \ref{lemma distance Borel}. Hence
    \[
        (t,\fu)\mapsto d(e_j,C_n^{\iota \to \iota'}(t,\fu))
    \]
    is Borel as a pointwise limit of Borel functions. By Lemma
    \ref{Lemma Effros-Borel criteria}, $C_n^{\iota \to \iota'}$ is Borel, which proves Claim 2.\\

By a completely symmetrical argument, we get Borel maps
$$C_n^{\iota' \to \iota'}: \Hom_{\iota'}^T \to \F(E) \sm \{\emptyset\}\quad\text{given by}\quad (t,(\xi,\eta,\Bv)) \mapsto q_\eta^{-1}(\Te'_{(t,(\xi,\eta,\Bv))}(\iota_n'(t) + I_\xi))$$
and
$$C_n^{\iota' \to \iota}: \Hom_{\iota'}^T \to \F(E) \sm \{\emptyset\}\quad\text{given by}\quad (t,(\xi,\eta,\Bv)) \mapsto q_\eta^{-1}(\Te'_{(t,(\xi,\eta,\Bv))}(\iota_n(t) + I_\xi)).$$
Next, by Castaing's selection theorem (Theorem \ref{Thm Castaing's Selection Theorem}) applied to the inclusion map $j :\F(E)\setminus \{\emptyset\} \to \F(E)$, we get a Borel function
     $$s: \F(E)\setminus \{\emptyset\} \to E$$
     such that $s(F) \in F$ for all non-empty closed subsets $F \sbq E$. For each $n \ge 0$, we define the four maps
$$\la_n^{\iota \to \iota}(t,\fu) = s(C_n^{\iota \to \iota}(t,\fu)), \qquad \la_n^{\iota \to \iota'}(t,\fu) = s(C_n^{\iota \to \iota'}(t,\fu))\qquad ((t,\fu) \in \Hom_\iota^T)$$
and
$$\la_n^{\iota' \to \iota'}(t,\fv) = s(C_n^{\iota' \to \iota'}(t,\fv)), \qquad \la_n^{\iota' \to \iota}(t,\fv) = s(C_n^{\iota' \to \iota}(t,\fv)) \qquad ((t,\fv) \in \Hom_{\iota'}^T).$$
Because $s$ and each $C_n^{\bullet \to \bullet}$ are Borel maps, each $\la_n^{\bullet \to \bullet}$ is a Borel map as well. Furthermore, we have the following properties of the $\la_n^{\bullet \to \bullet}$:
\begin{enumerate}[label=(\arabic*)]
    \item $\la_n^{\iota \to \iota}(t,\fu) + J_\eta = \Te_{(t,\fu)}(\iota_n(t) + I_\xi) = u_n + J_\eta$,
    \item $\la_n^{\iota \to \iota'}(t,\fu) + J_\eta = \Te_{(t,\fu)}(\iota_n'(t) + I_\xi)$,
    \item $\la_n^{\iota' \to \iota'}(t,\fv) + J_\eta = \Te'_{(t,\fv)} (\iota_n'(t) + I_\xi) = v_n + J_\eta$, and
    \item $\la_n^{\iota' \to \iota}(t,\fv) + J_\eta = \Te'_{(t,\fv)} (\iota_n(t) + I_\xi)$
\end{enumerate}
for all $(t,\fu) = (t,(\xi,\eta,\Bu)) \in\Hom^T_\iota, (t,\fv) = (t,(\xi,\eta, \Bv)) \in \Hom^T_{\iota'}$.\\

For each $n\ge0$, define $F_n:\Hom_\iota^T\to E$ by
\begin{equation*}
    F_n(t,\fu)=\la_n^{\iota\to\iota'}(t,\fu)+u_n-\la_n^{\iota\to\iota}(t,\fu).
\end{equation*}
Each \(F_n\) is Borel because the maps $\la_n^{\bullet\to\bullet}$ are Borel. Then define
$$\rho: \Hom_\iota^T \to T \times X \times Y \times E^\bN \quad\text{given by} \quad \rho(t,(\xi,\eta,\Bu)) = (t,(\xi,\eta,(F_n(t,(\xi,\eta,\Bu)))_{n\ge 0}))$$
which is Borel as each $F_n$ is Borel. \\

{\bf Claim 3:} The image of $\rho$ is contained in $\Hom_{\iota'}^T$, and we have
$$ \Te'_{\rho(t,\fu)} = \Te_{(t,\fu)} \quad \FORAL (t,\fu) \in \Hom_\iota^T.$$

{\it Proof of Claim 3.} Given $(t,\fu) = (t,(\xi,\eta,\Bu)) \in \Hom_\iota^T$, note that by property 1 of $\la_n^{\bullet \to \bullet}$, we have $u_n - \la_n^{\iota \to \iota}(t,\fu) \in J_\eta$, and hence
\[F_n(t,\fu) + J_\eta = \la_n^{\iota \to \iota'}(t,\fu) + J_\eta.\]
By property 2 of $\la_n^{\bullet \to \bullet}$, we then have 
\begin{equation}\label{eqn Change of Basis 2}
    F_n(t,\fu) + J_\eta = \Te_{(t,\fu)}(\iota_n'(t) + I_\xi) \quad \FORAL n \ge 0.
\end{equation}
In particular, for any $p \in \P$ we have
	\begin{align*}
	    \|p((F_n(t,\fu))_{n \ge 0}) + J_\eta\|_{E/J_\eta}
	    &=
	    \|p((\Te_{(t,\fu)}(\iota_n'(t) + I_\xi))_{n \ge 0})\|_{E/J_\eta} \\
	    &=
	    \|\Te_{(t,\fu)}(p((\iota_n'(t) + I_\xi)_{n \ge 0}))\|_{E/J_\eta} \\
	    &\le
	    \|p((\iota_n'(t) + I_\xi)_{n \ge 0})\|_{D/I_\xi}\\
	    &=
	    \|p(\iota'(t)) + I_\xi\|_{D/I_\xi}.
	\end{align*} 
and so $\rho(t,\fu)\in \Hom_{\iota'}^T$. Next, by definition of $\Te'$, the map $\Te'_{\rho(t,\fu)}$ is the unique $\ast$-homomorphism $D/I_\xi \to E/J_\eta$ such that
$$\Te'_{\rho(t,\fu)}(\iota_n'(t) + I_\xi) = F_n(t,\fu) + J_\eta \quad \FORAL n \ge 0.$$
But, by (\ref{eqn Change of Basis 2}), we have
$$\Te'_{\rho(t,\fu)}(\iota_n'(t) + I_\xi) = \Te_{(t,\fu)}(\iota_n'(t) + I_\xi) \quad \FORAL n \ge 0.$$
By density of $(\iota_n'(t))_{n \ge 0}$, it follows that
\begin{equation}\label{eqn Change of Basis 3}
    \Te'_{\rho(t,\fu)} = \Te_{(t,\fu)} \quad \FORAL (t,\fu) \in \Hom_\iota^T.
\end{equation}
This proves claim 3.\\

By the symmetric argument, we can define
$$G_n: \Hom_{\iota'}^T \to E \quad\text{given by} \quad G_n(t,\fv) = \la_n^{\iota' \to \iota}(t,\fv) + v_n - \la_n^{\iota' \to \iota'}(t,\fv) \quad (n \ge 0)$$
and 
$$\si: \Hom_{\iota'}^T \to \Hom_\iota^T\quad\text{given by} \quad \si(t,(\xi,\eta,\Bv)) = (t,(\xi, \eta, (G_n(t,(\xi,\eta,\Bv)))_{n\ge 0})).$$
Then $\si$ is Borel and satisfies
\begin{equation}\label{eqn Change of Basis 3'}
    \Te_{\si(t,\fv)} = \Te'_{(t,\fv)} \quad \FORAL (t,\fv) \in \Hom_{\iota'}^T.
\end{equation}

{\bf Claim 4:} $\si = \rho^{-1}$. \\

{\it Proof of Claim 4.} Let $(t,\fu) = (t,(\xi, \eta,\Bu)) \in \Hom^T_\iota$. Let $(t,\fv) = \rho(t,\fu) = (t,(\xi,\eta,\Bv))$ so that, by (\ref{eqn Change of Basis 3}), $\Te'_{\rho(t,\fu)} = \Te_{(t,\fu)}$. Next, let $n \ge 0$ and note that 
\[
    C_n^{\iota' \to \iota}(\rho(t,\fu)) = q_\eta^{-1}(\Te'_{\rho(t,\fu)}(\iota_n(t) + I_\xi)) = q_\eta^{-1}(\Te_{(t,\fu)}(\iota_n(t)+ I_\xi)) = C_n^{\iota \to \iota}(t,\fu).
\]
Similarly,
\[
    C_n^{\iota' \to \iota'}(\rho(t,\fu))= q_\eta^{-1}(\Te'_{\rho(t,\fu)}(\iota_n'(t) + I_\xi)) = q_\eta^{-1}(\Te_{(t,\fu)}(\iota_n'(t) + I_\xi)) = C_n^{\iota \to \iota'}(t,\fu).
\]
Thus we have
\begin{equation}\label{eqn Change of Basis 4}
    \la_n^{\iota' \to \iota}(\rho(t,\fu)) = s(C_n^{\iota' \to \iota}(\rho(t,\fu))) = s(C_n^{\iota \to \iota}(t,\fu)) = \la_n^{\iota \to \iota}(t,\fu),
\end{equation}
and similarly
\begin{equation}\label{eqn Change of Basis 5}
 \la_n^{\iota' \to \iota'}(\rho(t,\fu)) = s(C_n^{\iota' \to \iota'}(\rho(t,\fu))) = s(C_n^{\iota \to \iota'}(t,\fu)) = \la_n^{\iota \to \iota'}(t,\fu).   
\end{equation}
Thus we have
\begin{align*}
    G_n(\rho(t,\fu)) &= \la_n^{\iota' \to \iota}(\rho(t,\fu))+ F_n(t,\fu) - \la_n^{\iota' \to \iota'}(\rho(t,\fu)) \\
    &= \la_n^{\iota' \to \iota}(\rho(t,\fu)) + (\la_n^{\iota \to \iota'} (t,\fu) + u_n - \la_n^{\iota \to \iota}(t,\fu)) - \la_n^{\iota' \to \iota'}(\rho(t,\fu)) \\
    &= \la_n^{\iota \to \iota}(t,\fu) +  \la_n^{\iota \to \iota'}(t,\fu) + u_n - \la_n^{\iota \to \iota}(t,\fu) - \la_n^{\iota \to \iota'}(t,\fu) \quad \text{by (\ref{eqn Change of Basis 4}) and (\ref{eqn Change of Basis 5})}\\
    &=u_n.
\end{align*}

This holds for all $n \ge 0$, hence 
$$\si(\rho(t,\fu)) = (t,(\xi,\eta, (G_n(\rho(t,\fu)))_{n\ge 0})) = (t,(\xi,\eta, (u_n)_{n\ge0})) =(t,\fu).$$
This holds for all $(t,\fu) \in \Hom_\iota^T$, thus $\si \circ \rho = \id_{\Hom_\iota^T}$. By symmetry, we also have $\rho \circ \si = \id_{\Hom_{\iota'}^T}$. This proves claim 4 and hence the proposition.
\end{proof}

\begin{proof}[Proof of Lemma \ref{Lemma Span Ideal Borel}]
    Let $y \in X$ and $r>0$. Then for any $\Bx = (x_n)_{n\ge 0} \in X^\bN$ we have
    \begin{equation*}
    \cl \spn \{x_n:n\ge 0\} \cap B(y,r) \ne \es \iff \exists N \ge 0, \la_0,\dots, \la_N \in \bQ[i], \left\|y - \sum_{i=0}^N\la_i x_i\right\| < r.
    \end{equation*}
    So if $F_{B(y,r)} = \{F \in \F(X): F \cap B(y,r) \ne \es\}$, then we have 
    \begin{equation*}
    \cl {\operatorname{span}}^{-1} (F_{B(y,r)}) = \bigcup_{N \ge 0} \bigcup_{\la_0,\dots,\la_N \in \bQ[i]} \left\{(x_n)_{n \ge 0} \in X^\bN: \left\|y - \sum_{i=0}^N\la_i x_i\right\| < r \right\},
    \end{equation*}
    hence $\cl{\operatorname{span}}$ is Borel. For the operator $\operatorname{Ideal}$, fix a dense sequence $(b_i)_{i\geq0}$ in $A$. For $\Ba=(a_n)_{n\geq0}\in A^\bN$, the ideal $\langle a_n:n\geq0\rangle$ is the closed linear span of
\begin{equation*}
\{b_i a_n b_j:i,j,n\geq0\}.
\end{equation*}
Since $\Ba\mapsto (b_i a_n b_j)_{i,j,n}$ is continuous from $A^\bN$ to $A^\bN$, the Borelness of the operator $\operatorname{Ideal}$ then follows from the Borelness of $\cl{\operatorname{span}}$.
\end{proof}

\newpage 

\bibliographystyle{alphaurl}
\bibliography{DST}

\end{document}